\documentclass[11pt,a4paper,openany,amssymb,psamsfonts]{amsart}

\usepackage[
  left=1.0in,
  right=1.0in,
  top=1.0in,
  bottom=1.0in
]{geometry}

\usepackage[usenames,dvipsnames]{color}
\usepackage[normalem]{ulem}
\usepackage{url}
\usepackage{tikz}
\usepackage{pgfplots}
\pgfplotsset{compat=1.18}
\usepgfplotslibrary{fillbetween}
\usepackage{tikz-cd}
\usepackage[all,arc,2cell]{xy}
\usepackage{setspace}
\usepackage{etoolbox}
\UseAllTwocells
\usepackage{enumerate}
\usepackage{amsmath,amssymb,amsthm,amsfonts,amsopn}
\usepackage{mathtools}
\usepackage{mathrsfs}
\usepackage{bbm}

\usepackage{graphicx}
\usepackage{subcaption}
\usepackage{placeins}

\usepackage{hyperref}
\usepackage{url}
\usepackage{cleveref}
\usepackage{comment}
\usepackage{enumitem}
\usepackage{booktabs}
\usepackage{longtable}
\usepackage[numbers,square,sort]{natbib}

\usepackage{algorithm}
\usepackage{algorithmic}

\usepackage{todonotes}
\usepackage{pifont}
\usepackage{cleveref}

\usepackage{localmacros}

\makeatletter
\let\th@plain\th@definition
\let\th@remark\th@definition
\makeatother

\makeatletter
\renewcommand{\subsubsection}{\@startsection{subsubsection}{3}%
  \z@{.5\linespacing\@plus.7\linespacing}{-.5em}%
  {\normalfont\bfseries}}
\makeatother

\usepackage{etoolbox}
\AtEndPreamble{%
\setlength{\parskip}{0pt}
  \setstretch{1.0}%
}

\hypersetup{%
  bookmarksnumbered=true,%
  bookmarks=true,%
  colorlinks=true,%
  linkcolor=blue,%
  citecolor=blue,%
  filecolor=blue,%
  menucolor=blue,%
  pagecolor=blue,%
  urlcolor=blue,%
  pdfnewwindow=true,%
  pdfstartview=FitBH}  

\newcommand{\refp}[1]{(\ref{#1})}
\newcommand{\inv}{\text{inv}}
\newcommand{\x}{\mathbf{x}}

\newcommand{\M}{\manifold}
\newcommand{\isod}{\nabla^{\iso}}

\title{Iso-Riemannian Newton's Method}

\makeatletter
\expandafter\let\expandafter\amsart@xauthor\csname\string\author\endcsname
\expandafter\def\csname\string\author\endcsname[#1]#2{%
  \amsart@xauthor[#1]{#2}%
  \g@addto@macro\addresses{\titleauthor{#2}}}
\def\@setauthors{%
  \begingroup
  \centering\footnotesize
  \vskip 18\p@
  \def\author##1{}%
  \def\titleauthor##1{\par\addvspace{8\p@}\MakeUppercase{##1}\par\nobreak}%
  \def\address##1##2{{\itshape ##2}\par\nobreak}%
  \def\curraddr##1##2{\@ifnotempty{##2}{%
    {\itshape\curraddrname: ##2}\par\nobreak}}%
  \def\email##1##2{\@ifnotempty{##2}{{\ttfamily ##2}\par\nobreak}}%
  \def\urladdr##1##2{\@ifnotempty{##2}{%
    {\def~{\char`\~}\ttfamily ##2}\par\nobreak}}%
  \addresses\par
  \endgroup}
\def\enddoc@text{}
\makeatother

\date{\today}

\author{Ruiyao Zhou\textsuperscript{$*$}}
\address{Imperial College London, Department of Mathematics, London, UK}
\email{rz1323@ic.ac.uk}
\thanks{\textsuperscript{$*$}Work partially done at MIT}

\author{Willem Diepeveen}
\address{University of California, Los Angeles, Los Angeles, CA}
\email{wdiepeveen@math.ucla.edu}

\author{Melanie Weber}
\address{Harvard University, School of Engineering and Applied Sciences, Cambridge, MA}
\email{mweber@seas.harvard.edu}

\begin{document}
\maketitle

\blfootnote{Code available on GitHub: \url{https://github.com/Weber-GeoML/Iso-Riem-Newton}}

\begin{abstract}
When we minimize a Euclidean convex function $f:\R^d\to\R$ over a learned
Riemannian manifold $(M,g)\subset\R^d$, classical Riemannian optimization
theory and algorithms can fall short.
Recent advances in scalable learning Euclidean pullback structures make manifold mappings needed to implement Riemannian methods practical to compute \citep{diepeveen2024scorebasedpullback,diepeveen2025manifoldlearningnormalizingflows}.
Nevertheless, changing the learned map can impair optimization on the same manifold by altering the search directions and the Euclidean speeds of geodesics.
Furthermore, favorable Euclidean convexity and smoothness need not carry over to geodesic convexity and $L$-smoothness, so standard convergence guarantees may not apply. 
To address these issues in this setting, \citet{diepeveen2025isoriemannianoptimizationlearneddata}
develop an iso-Riemannian optimization framework based on a non-Levi-Civita connection whose geodesics follow the learned paths at constant Euclidean speed. Their iso-Riemannian descent (IRD) combines the tangent-projected Euclidean gradient with the induced manifold mappings. Within this framework, we develop iso-Riemannian Newton's method (IRN) 
to simplify step-size selection near a solution and refine IRD warm starts
to tighter stationarity.
Under local assumptions, we prove that IRN has well-defined steps and converges quadratically in the ambient Euclidean norm to a zero of a tangent vector field.
Next, we apply IRN to minimization over Euclidean pullback submanifolds
using the projected Euclidean gradient field.
When $\dim \M=1$, IRN reduces to Newton’s method in Euclidean arclength. This formulation shows that its iterates are invariant under reparametrization of a fixed curve and identifies when IRN has a smaller local error constant than Riemannian Newton (RN).
Synthetic case studies illustrate these conditional advantages.
MNIST denoising experiments indicate that the IRD supplied warm starts more reliably
than Riemannian descent, and subsequent IRN refinement achieves tighter stationarity than continued IRD.
\end{abstract}

\section{Introduction}
High-dimensional data are central to modern imaging, signal processing, and machine learning \citep{Weber2025GeometricMachineLearning,FeffermanMitterNarayanan2016,PopeEtAl2021,LoaizaGanemEtAl2024}.
The \textit{manifold hypothesis} says that such data often concentrate near a low-dimensional submanifold $\M^m\subset\R^n$ \citep{FeffermanMitterNarayanan2016}.
This hypothesis has motivated methods for estimating intrinsic dimension and constructing nonlinear low-dimensional representations \citep{GilbertONeill2025,TenenbaumDeSilvaLangford2000}.
In downstream tasks such as inverse problems, a learned manifold can serve
as a prior on admissible signals.
For instance, recovering a signal $\x\in\R^n$ from observations $\mathbf{b}\in\R^p$
can be formulated using the least-squares objective $f(\x)=\tfrac12\|A\x-\mathbf{b}\|_2^2$,
where $A\in\R^{p\times n}$ models the measurement process. In general, using $\M$ as a constraint incorporates the manifold structure as prior information and leads to the abstract problem
\begin{equation}\label{eq:rewrite-constrained-minimization}
    \inf_{\x\in\M} f(\x), \qquad f:\R^n\to\R.
\end{equation}

For data such as images or signals, the underlying manifold $\M$ and the associated manifold mappings are rarely known explicitly, making Riemannian methods hard to apply.
Recent developments in pullback geometry \citep{diepeveen2024pullingbacksymmetric,yu2026multichartflows} make implementation accessible by using normalizing flows to learn manifold models that have closed-form manifold mappings in terms of the learned transformations \citetext{\citealp[Section~5]{diepeveen2024scorebasedpullback}; \citealp[Section~4]{diepeveen2025manifoldlearningnormalizingflows}}.
These constructions give a diffeomorphism $\varphi:\R^n\to\R^n$ to approximate the transformed data by an $m$-dimensional affine subspace $L$ of the latent space \citep{brehmer2020manifoldflows}.
Its inverse image $\M=\varphi^{-1}(L)$ models the data manifold and is totally geodesic under the ambient pullback metric, giving explicit geodesic, exponential, and logarithmic maps through latent-space operations
\citep[Section~2.2]{diepeveen2025isoriemannianoptimizationlearneddata}.
These learned geometries support nonlinear interpolation and compression \citep{diepeveen2024scorebasedpullback},
geometric averaging and clustering \citep{diepeveen2025isoriemannianoptimizationlearneddata},
and classification through manifold projections \citep{diepeveen2026riemannianarchetypalanalysis}.

\begin{figure}[h]
\centering
\makebox[\linewidth][c]{\includegraphics[width=1.05\linewidth]{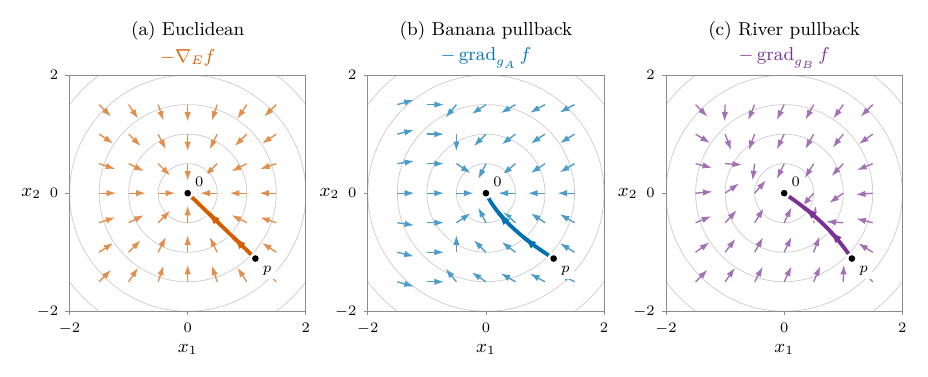}}
\caption{Negative-gradient fields of $f(x)=\tfrac12\|x\|_2^2$ and geodesics
from a common point with initial velocity being the negative Riemannian gradient
(field arrows normalized). The Banana and River maps are defined in the
\protect\hyperref[app:motivation-figure-setup]{figure setup in Appendix~\ref*{app:search-direction-example}}.}
\label{fig:motivation-gradient-fields}
\end{figure}

\begin{figure}[h]
\centering
\includegraphics[width=.64\linewidth]{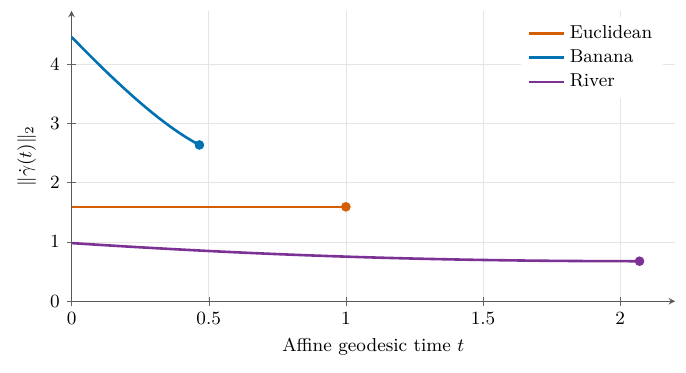}
\caption{Euclidean speeds along the geodesics in
Figure~\ref{fig:motivation-gradient-fields} in geodesic time $t$;
dots mark arrivals at the origin.}
\label{fig:motivation-geodesic-speeds}
\end{figure}

\begin{figure}[h]
\centering
\includegraphics[width=\linewidth]{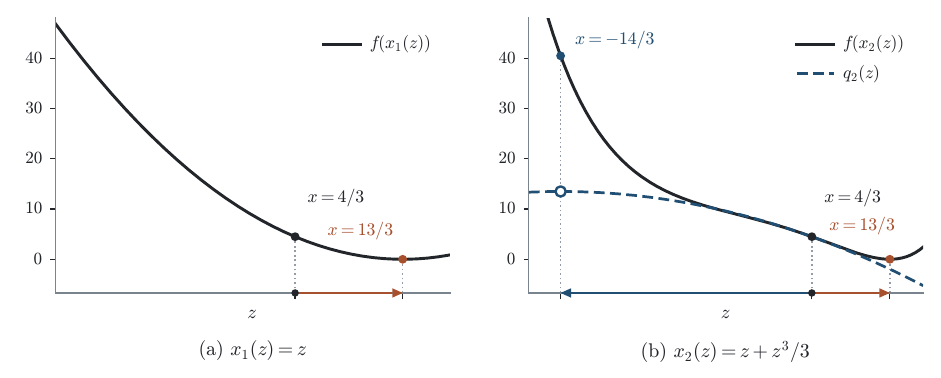}
\caption{Representations of $f$ in different learned coordinates, $f(x(z))$.
Blue: RN with $x_2$. Orange: IRN with either map, and RN with $x_1$ in (a).
The dashed curve in (b) is the Newton quadratic model $q_2$.}
\label{fig:learned-map-newton-example}
\end{figure}

Nevertheless, even with an explicit pullback parametrization, the choice of
learned map can affect the behavior of downstream optimization. The map determines
the pullback metric and can thereby change the Riemannian gradient, the
geodesic paths, and their Euclidean speeds.
Figures~\ref{fig:motivation-gradient-fields}, \ref{fig:motivation-geodesic-speeds},
and~\ref{fig:learned-map-newton-example}\footnote{This example, illustrating a failure mode
of classical Riemannian Newton, will be discussed below}
illustrate these changes on simple geometries.
Three issues arise when minimizing an ambient
convex objective in this setting.
First, the learned Riemannian gradient can be a less suitable search direction
for the ambient objective than the projected Euclidean gradient
$P_{\x}\nabla_E f(\x)$. Figure~\ref{fig:intro-gradient-directions} illustrates
the difference between the two directions on a pullback surface, and
Example~\ref{ex:ineffective-reduction} shows that the learned gradient can yield
arbitrarily slow objective reduction even with exact line search.
Second, nonuniform ambient Euclidean speed along learned geodesics can make
a prescribed ordinary exponential step overshoot the minimizer
(Example~\ref{ex:intro-speed-counterexample}).
Third, although $\M=\varphi^{-1}(L)$ is geodesically convex in the ambient
pullback metric, even an ambient convex quadratic can fail to be geodesically
convex when restricted to $\M$ (Example~\ref{ex:intro-loss-of-convexity}).
Euclidean $L$-smoothness likewise need not transfer to the learned geometry.

\citet{diepeveen2025isoriemannianoptimizationlearneddata} address these issues
by developing an optimization framework based on the iso-connection
of \citet{diepeveen2025manifoldlearningnormalizingflows}.\footnote{The
iso-connection generally differs from the Levi-Civita connection of the learned metric.}
The guiding idea is to use the ambient Euclidean geometry as a fixed reference
for the search direction and step length while retaining the learned geodesic paths.
For the search direction, they use the projected Euclidean gradient, which is
independent of the learned metric for fixed $\M$ and $f$.
To control the distance traveled, they use the iso-exponential map, which follows
the learned Levi-Civita geodesics at constant ambient \(\ell^2\)-speed.
Together, these choices give the iso-Riemannian descent (IRD) iteration
\begin{equation}\label{eq:rewrite-iso-gradient-descent}
\x_{k+1}
=\exp^{\iso}_{\x_k}\!\left(-rP_{\x_k}\nabla_E f(\x_k)\right),
\qquad r>0.
\end{equation}
To analyze convergence, they define iso-convexity and iso-smoothness along these
constant-speed geodesics
\citep[Section~3.1]{diepeveen2025isoriemannianoptimizationlearneddata}.
They then prove linear convergence of the IRD iterates for a sufficiently small fixed
step size under strong iso-convexity and iso-smoothness
\citep[Theorem~3]{diepeveen2025isoriemannianoptimizationlearneddata}.
As an application, they demonstrated IRD on synthetic inverse problems and learned-manifold denoising
\citep[Section~3.3, Figures~2--3]{diepeveen2025isoriemannianoptimizationlearneddata}.

In this paper, we develop a Newton method within the same iso-Riemannian framework. The method can take full steps near a solution and can be used to refine warm starts from IRD.
The fixed step size $r$ in the IRD convergence guarantee depends on an iso-smoothness bound
involving the objective and the learned geometry, which can be difficult to estimate
\citep[Eq.~(33), Corollary~3.1, and Remark~5]{diepeveen2025isoriemannianoptimizationlearneddata}.
During the initial IRD phase, we can use line search to select step sizes.
For local refinement, we seek a method that can take full steps near a solution,
removing the need to choose a step size at each refinement iteration.
Our MNIST denoising experiments in Section~\ref{sec:numerical-experiments} provide
a practical motivation for this approach: IRD with backtracking produces warm starts,
raising the question of whether Newton steps can refine these starts to tighter
stationarity more efficiently.
Motivated by the above, we first develop a theory of iso-Riemannian Newton's
method (IRN) for finding zeros of vector fields and then specialize it to the
constrained minimization problem~\eqref{eq:rewrite-constrained-minimization}.
Using the iso-connection $\isod$, we formulate the iso-Newton equation for the vector field $X$ in terms of the step
$v_k\in T_{\x_k}\M$ as
\begin{equation}\label{eq:rewrite-iso-newton}
    \isod_{v_k} X=-X(\x_k),
    \qquad
    \x_{k+1}=\exp^{\iso}_{\x_k}(v_k).
\end{equation}
For~\eqref{eq:rewrite-constrained-minimization}, we compute the Newton
direction from the projected Euclidean gradient field $X(\x)=P_{\x}\nabla_E f(\x)$.
Equation~\eqref{eq:rewrite-iso-newton} thus carries the two design choices (search direction and step length) of IRD into a second-order
method, using Euclidean gradient information to determine the direction and the iso-exponential
to carry out the update. Under the local hypotheses of Theorem~\ref{thm:irn-local-convergence},
IRN converges quadratically from a sufficiently close start without estimating the iso-smoothness
bound used to select the fixed IRD step size. 

For minimization~\eqref{eq:rewrite-constrained-minimization} constrained to
Euclidean pullback manifolds, a natural question is whether IRN offers
advantages over Riemannian Newton (RN) through reduced sensitivity to the
learned map, smaller local errors, or more reliable convergence from distant
initializations. In this setting, we
investigate the comparison from theoretical and empirical perspectives.\footnote{Recall that we focus on pullback geometry because it currently provides
the most scalable approach to learning low-dimensional Riemannian structures
with computationally inexpensive manifold mappings.}

On the theoretical side, we show that when $\dim \M = 1$, IRN reduces to
Newton's method in the Euclidean arclength coordinate.
This formulation implies that, unlike RN, IRN produces the same sequence of points along a
fixed curve under reparametrization.

We illustrate this with a simple quadratic along a straight line with two
distinct learned maps (Figure~\ref{fig:learned-map-newton-example}).
The maps $x_1(z)=z$ and $x_2(z)=z+z^3/3$ parametrize the same line. For
$f(x)=\tfrac12(x-13/3)^2$ and the same start $x_0=4/3$, RN reaches the
minimizer with $x_1$. With $x_2$, RN steps to the stationary point of the
dashed quadratic model. The model opens downward, so that point is its
maximum (the hollow dot). The filled blue dot shows that the loss
increased after the RN iteration. On the other hand, the IRN iteration
only depends on the reference Euclidean geometry, and
it takes the same step to the minimizer with either map.

\noindent We next compare the local errors of RN and IRN near a solution and
identify when IRN has a smaller leading error coefficient. The Banana and River
examples illustrate this comparison. In the River experiments, we also compare
how often the two methods recover the target from distant initializations.

On the empirical side, we test descent followed by Newton refinement
on a learned image manifold through MNIST denoising.
To obtain warm starts for Newton refinement, we apply IRD with Armijo backtracking
and switch to IRN when the stationarity measure falls below a designated threshold.
For comparison, we perform the same task with the Riemannian counterpart (RD followed by RN) and with IRD.
IRD supplied warm starts more reliably than Riemannian descent (RD), and
switching to IRN brought more runs to the tighter stationarity tolerance than
continuing with IRD.

\subsection{Contributions}

\begin{enumerate}
\item \textbf{Second-order iso-Riemannian optimization.}
We formulate Newton's method based on the iso-connection.
By decomposing the generally nonlinear direction map into
a covariant derivative and an ambient-speed correction, we obtain sufficient conditions for the
iso-Newton equation to have a unique solution
(Proposition~\ref{prop:iso_connection_bilpschitz_criterion}).
Under the local hypotheses, we prove that IRN converges quadratically in $\ell^2$
(Theorem~\ref{thm:irn-local-convergence}).

\item \textbf{Error Analysis in Pullback Geometry.}
For one-dimensional inverse problems on pullback manifolds, we propose using local
quadratic error comparison to analyze one-step error near a solution
(Proposition~\ref{prop:quadratic-error-comparison}) and reparametrization invariance
to explain IRN's behavior from distant starts
(Proposition~\ref{prop:one-dimensional-rn-irn-newton}).
These two principles also motivate our approach to analyzing IRN in higher dimensions
(Subsection~\ref{subsec:higher-dimensional-analysis}).

\item \textbf{Numerical Evidence.}
We show how the two principles above explain IRN's behavior on the River and Banana
diffeomorphisms (Subsection~\ref{subsec:synthetic-data}).
We also demonstrate the benefit of combining IRD warm starts with IRN refinement for
MNIST denoising on a learned image manifold.
IRD supplied warm starts on $30/30$ targets, compared with $6/30$ for Riemannian
descent. From the same IRD warm starts and within a $20$-minute refinement
budget\footnote{This is a designated cap to illustrate 
that IRN refines stationarity more effectively compared to IRD time-wise. Both methods made insignificant progress beyond 20 minutes in our studies.}, IRN reached the tighter
stationarity tolerance on $22/30$ targets, compared with $0/30$ for continued IRD
(Subsection~\ref{sec:mnist-denoising}).
\end{enumerate}

\subsection{Related Work}\leavevmode\par

To the best of our knowledge, we provide the first formulation and local
convergence analysis of Newton's method based on the iso-connection. At the same
time, this method and its underlying iso-Riemannian geometry build on a long tradition of
optimization on manifolds~\citep{Boumal2023,AbsilMahonySepulchre2008}. For minimization over learned manifolds, the iso-Riemannian framework
of \citet{diepeveen2025isoriemannianoptimizationlearneddata} addresses distortions
that can arise when the learned diffeomorphism induces a metric poorly suited
to the ambient objective. Developing a Newton method in this geometry is a
natural extension of their first-order work.

Below, we situate our contribution in the literature on
optimization over learned data manifolds and on Newton methods on Riemannian
manifolds.

\smallskip
\vspace{1pt}
\noindent\textbf{Pullback Geometry for Learned Data Manifolds.}
\citet[Proposition~1 and Sections~5--6]{diepeveen2024scorebasedpullback}
develop a normalizing-flow method for learning Euclidean pullback
models with explicit manifold mappings. They use these models for geodesic
interpolation and low-dimensional image reconstruction. Related pullback
constructions use a warped autoencoder metric for single-cell population
trajectory inference \citep{SunEtAl2025} and a spherical distance pulled back
through a decoder for human-pose interpolation and extrapolation
\citep{HartwigEtAl2026}. In inverse reconstruction, the learned manifold serves
as the feasible set. \emph{Riemannian AmbientFlow} fits measurements by minimizing
an ambient least-squares loss over the range of its learned decoder
\citep[Eq.~(52)]{DiepeveenLeong2026AmbientFlow}. 

\smallskip
\vspace{1pt}
\noindent\textbf{Optimization on Learned Data Manifolds.}
A principal motivation for optimization on manifolds is to turn a constrained
optimization problem on $\R^n$ into an unconstrained problem on $\M$, which can often be solved more efficiently or with stronger optimality guarantees.\footnote{For instance, a problem may be Euclidean nonconvex, but geodesically convex, enabling global convergence analysis in the manifold setting~\citep{cheng2026disciplined,pmlr-v202-weber23a}.} 
In exact principal geodesic
analysis, \citet{SommerLauzeNielsen2014} optimize over geodesics to obtain
low-dimensional representations of manifold-valued data. In matrix completion,
\citet{Vandereycken2013} uses a retraction on the fixed-rank manifold to keep
each iterate at the prescribed rank.

Early theoretical work extended gradient descent and Newton's method to
Riemannian manifolds and developed gradient projection along geodesics
\citep{Smith1994,Luenberger1972,bonnabel2013stochastic}. Subsequent work introduced trust-region methods~\citep{AbsilBakerGallivan2007}
and addressed additional constraints
\citep{AbsilBakerGallivan2007,LiuBoumal2020,HuLiuWenYuan2020,WeberSra2023,weber2021projection}.
As implementing these methods requires access to geometric operations, matrix
manifolds with explicit mappings, such as the Stiefel and Grassmann manifolds,
were prominent early examples \citep{EdelmanAriasSmith1998}. When such mappings
are unavailable, geometric operations on learned manifolds are often
constructed or approximated from data
\citep{robinett2025manifold,bamberger2026riemannian}.
\citet{ShustinAvronSober2022} estimate local geometry by polynomial fitting,
and \citeauthor{bamberger2026riemannian} learn local geometry through neural
metric matching. \citet{KharitenkoEtAl2026} approximate projection using
denoising scores. \citet{AlbertiEtAl2024} construct retractions from
overlapping learned charts, and \citeauthor{robinett2025manifold} use such
charts to approximate logarithms and vector transport.
For optimization directly from samples, \citet{hauptmann2026gradient} use
estimated tangent projections for gradient descent, and
\citet{mcpherson2026computing} approximate geodesic interpolation on graphs
to compute Fr\'echet means.

On smooth Euclidean pullback manifolds, such as the decoder range in
\emph{Riemannian AmbientFlow}, the learned metric determines the Riemannian
Hessian that classical Newton uses to model the ambient loss locally
\citep[Section~6.2]{Boumal2023}. 
Our paper studies how this dependence affects Newton refinement and advocates a Newton analogue within the iso-Riemannian framework of Diepeveen and Weber 
to eliminate this dependence, comparing the performance of RN and IRN.

\smallskip
\vspace{1pt}
\noindent\textbf{Newton Methods on Riemannian Manifolds.}
Classical geometric Newton computes a tangent step by solving a linear equation
defined by the covariant derivative. For minimization, the vector field is
the Riemannian gradient, so its covariant derivative in the Newton equation
is the Riemannian Hessian
\citep{Smith1994,AbsilMahonySepulchre2008,Boumal2023}.
Its convergence has been studied in many ways, including through a
Riemannian Kantorovich theorem, covariant $\alpha$-theory, and local
superlinear convergence analyses for vector-field zeros
\citep{FerreiraSvaiter2002,DedieuPriouretMalajovich2003,FernandesFerreiraYuan2017}.
To accommodate a wider range of starting points, subsequent work developed
damped Newton and Riemannian trust-region methods
\citep{BortolotiEtAl2020,AbsilBakerGallivan2007}. Semismooth extensions broadened
the class of problems to include locally Lipschitz vector fields and
primal--dual systems for total variation denoising
\citep{deOliveiraFerreira2020,DiepeveenLellmann2021}.
\citet{ZhangXiaoHuangJiang2024} later developed Riemannian trust-region methods
for objectives with semismooth gradients.

\subsection{Outline}\leavevmode\par
We first motivate and introduce the iso-Riemannian framework via minimization
problems in Section~\ref{sec:background}. We then
formulate IRN and prove its local quadratic convergence in
Section~\ref{sec:irn}. Next we specialize to Euclidean pullback geometry
in Section~\ref{sec:pullback-geometry} to compare the local errors of RN
and IRN and examine the role of parametrization. These comparisons guide
the synthetic experiments in Section~\ref{sec:numerical-experiments},
where we also evaluate IRN as a refinement step for MNIST denoising.
Section~\ref{sec:conclusions} summarizes the findings, and the appendices
provide supporting proofs and experimental details.

\section{Background}\label{sec:background}

We first review some standard notation from differential and Riemannian
geometry \citep{Lee2013SmoothManifolds,docarmo1992riemannian} and set up Euclidean
pullback manifolds $(\M,g)\subset \R^n$ in Subsection~\ref{subsec:riemannian-geometry}, where $g$ is the restriction to $\mathcal M$ of a Euclidean metric pulled back by
a diffeomorphism of $\R^n$.
In Subsection~\ref{app:motivating-examples}, we motivate iso-Riemannian geometry
and IRN through inverse problems on such learned pullback manifolds $(\mathcal M,g)$.
In Subsection~\ref{subsec:iso-connection}, we outline the key ideas underlying
iso-Riemannian geometry, with additional details in \citep[Section~3.1]{diepeveen2025manifoldlearningnormalizingflows}.

\subsection{Riemannian Geometry}\label{subsec:riemannian-geometry}
 .\\

\vspace{1pt}
\noindent\textbf{Smooth manifolds and tangent spaces.}
Let $\mathcal M$ be an $m$-dimensional smooth manifold, i.e., a topological
manifold of dimension $m$ equipped with a maximal smooth atlas, meaning a
maximal collection of charts whose transition functions are smooth. Thus
$\mathcal M$ is locally diffeomorphic to open subsets of $\R^m$.
We denote the vector space of all derivations at $p\in\mathcal M$ by
$T_p\mathcal M$ and call it the tangent space at $p$. We denote the tangent
bundle by $T\mathcal M$. The spaces of smooth functions and smooth tangent
vector fields are denoted by $C^\infty(\mathcal M)$ and $\Gamma(\mathcal M)$,
respectively. In particular, a smooth tangent vector field $X\in \Gamma(\M)$ assigns to each
$p\in\mathcal M$ a vector $X(p)\in T_p\mathcal M$ that varies smoothly
with $p$.
For a smooth map $F:\mathcal M\to\mathcal N$, its differential at $p$ is
denoted by $D_pF:T_p\mathcal M\to T_{F(p)}\mathcal N$.

\smallskip
\vspace{1pt}
\noindent\textbf{Riemannian manifolds.}
A Riemannian metric assigns a smoothly varying inner product $g_p$ to each
tangent space, giving a tensor field
$g:\Gamma(\mathcal M)\times\Gamma(\mathcal M)\to C^\infty(\mathcal M)$.
The metric $g$ induces the norm $\|v\|_g$, with $\|v\|_g^2=g_p(v,v)$.
It also induces the Riemannian distance $d(p,q)$, the infimum of $g$-lengths
of curves joining points in the same connected component, and the balls
$B_r(p)=\{q:d(p,q)<r\}$.
Most importantly, it also determines the Levi--Civita connection
$\nabla=\nabla^g:\Gamma(\mathcal M)\times\Gamma(\mathcal M)\to\Gamma(\mathcal M)$,
the unique torsion-free affine connection compatible with $g$.
This connection in turn generates the geodesics and the associated manifold mappings.

An affinely parametrized geodesic satisfies the \emph{geodesic equation}
$\nabla_{\dot\gamma}\dot\gamma=0$ and has constant $g$-speed.
In this paper, we work locally on strongly geodesically convex neighborhoods, where any two
points $p,q$ are joined by a unique minimizing geodesic
$\gamma_{p,q}:[0,1]\to\mathcal M$ lying in the neighborhood.
Walking along the geodesic with initial point $p$ and velocity
$v\in T_p\mathcal M$ for time $1$ gives the exponential map
$\exp_p:\mathcal D_p\to\mathcal M$, defined by $\exp_p(v)=\gamma_v(1)$,
where $\gamma_v(0)=p$ and $\dot\gamma_v(0)=v$.
Here $\mathcal D_p\subset T_p\mathcal M$ consists of the initial velocities
for which $\gamma_v$ exists up to time $1$.
In particular, $\gamma_v(t)=\exp_p(tv)$ whenever defined.
The manifold is geodesically complete if $\mathcal D_p=T_p\mathcal M$ for every $p$.
On a chosen domain $\mathcal D'_p\subset\mathcal D_p$ where $\exp_p$
is a diffeomorphism onto its image, its inverse is the logarithmic map
$\log_p:\exp_p(\mathcal D'_p)\to\mathcal D'_p$.
For $p,q$ joined by a minimizing geodesic with initial velocity $\log_p q$,
we have $\|\log_p q\|_g=d(p,q)$.
Parallel transport $\mathcal P_{q\leftarrow p}:T_p\mathcal M\to T_q\mathcal M$,
also written $\mathcal P_{p\to q}$, transports vectors along that geodesic;
it is linear and preserves $g$.

\smallskip
\vspace{1pt}
\noindent\textbf{Gradients and optimization.}
The metric defines the Riemannian gradient of $f\in C^\infty(\mathcal M)$
as the unique field $\operatorname{grad}_g f\in\Gamma(\mathcal M)$
(also written as $\nabla_{\mathcal M}f$) satisfying
\begin{equation}\label{eq:background-riemannian-gradient}
g_p\bigl(\operatorname{grad}_g f(p),v\bigr)=D_pf[v],
\qquad v\in T_p\mathcal M,
\end{equation}
where $D_pf:T_p\mathcal M\to\R$ is the differential of $f$.
Riemannian gradient descent takes $p^+=\exp_p(v)$ with
$v=-\alpha\operatorname{grad}_g f(p)$ for $\alpha>0$,
provided $v\in\mathcal D_p$.

For a tangent field $X$, its covariant derivative defines the linear map
$\nabla X(p):T_p\mathcal M\to T_p\mathcal M$, $v\mapsto\nabla_vX(p)$.
When this map is invertible, the Riemannian Newton (RN) step is
\footnote{Here RN denotes Newton's method for zeros of a tangent vector field;
the optimization case takes $X=\operatorname{grad}_g f$.}
\begin{equation}\label{eq:background-riemannian-newton}
\nabla_vX(p)=-X(p),\qquad p^+=\exp_p(v),
\end{equation}
provided $v\in\mathcal D_p$.
For $X=\operatorname{grad}_g f$, $\nabla X$ is the Riemannian Hessian.
The notion of convexity generalizes to manifolds through geodesics.
A function $f$ is geodesically convex when $f\circ\gamma$ is convex along
every geodesic segment in its domain. For $f\in C^2$, strong geodesic
convexity and smoothness are defined through bounds on $(f\circ\gamma)''$
along unit-$g$-speed geodesics. The bounds
$0<\mu_g\leq(f\circ\gamma)''\leq L_g$ give $\mu_g$-strong geodesic convexity
and $L_g$-smoothness, with condition number $\kappa_g=L_g/\mu_g$.

\smallskip
\vspace{1pt}
\noindent\textbf{Pullback manifolds.}
Given a diffeomorphism $\varphi:\mathcal M\to\mathcal N$ and a Riemannian
metric $\widetilde g$ on $\mathcal N$, the pullback metric is
\begin{equation}\label{eq:background-pullback-metric}
(\varphi^*\widetilde g)_p(u,v)
=\widetilde g_{\varphi(p)}(D_p\varphi[u],D_p\varphi[v]),
\qquad u,v\in T_p\mathcal M.
\end{equation}
The map $\varphi$ is then an isometry and carries geodesics to geodesics.
Consequently, explicit manifold mappings on $\mathcal N$ give corresponding
mappings on $\mathcal M$ through $\varphi$ and its inverse.

\smallskip
\vspace{1pt}
\noindent\textbf{Euclidean pullback manifolds.}
For a global diffeomorphism $\varphi:\R^n\to\R^n$ and an affine plane
$L\subset\R^n$, the manifold $\mathcal M=\varphi^{-1}(L)$ with the restricted
metric $g=\varphi^*\langle\cdot,\cdot\rangle_2$ is isometric to $L$.
For $p,q\in\mathcal M$, $v\in T_p\mathcal M$, and $t\in[0,1]$,
the distance, geodesic, exponential, logarithm, and parallel transport are given by
\[
\begin{aligned}
d(p,q)
&=\|\varphi(p)-\varphi(q)\|_2,\\
\gamma_{p,q}(t)
&=\varphi^{-1}\bigl((1-t)\varphi(p)+t\varphi(q)\bigr),\\
\exp_p(v)
&=\varphi^{-1}\bigl(\varphi(p)+D_p\varphi[v]\bigr),\\
\log_p q
&=D_{\varphi(p)}(\varphi^{-1})\bigl[\varphi(q)-\varphi(p)\bigr],\\
\mathcal P_{q\leftarrow p}v
&=D_{\varphi(q)}(\varphi^{-1})\bigl[D_p\varphi[v]\bigr].
\end{aligned}
\]

\smallskip
\vspace{1pt}
\noindent\textbf{Our setting.}
We work with a manifold $\mathcal M\subset\R^n$ smoothly embedded via the
inclusion $\iota:\mathcal M\hookrightarrow\R^n$. The differential of the
inclusion identifies $T_p\mathcal M$ with a subspace of $\R^n$. The ambient
Euclidean inner product then induces a second metric
$h_p(u,v)=\langle u,v\rangle_2$ on $\mathcal M$, with $\|u\|_h=\|u\|_2$.
For an ambient objective $f:\R^n\to\R$, the gradient of its restriction to
$\mathcal M$ under $h$ is $P_p\nabla_Ef(p)$, where $\nabla_Ef$ is the
Euclidean gradient and $P_p:\R^n\to T_p\mathcal M$ is the Euclidean
orthogonal projection.

\subsection{Motivation for iso-Riemannian geometry} \label{app:motivating-examples}

The prototypical problem motivating this paper is the following inverse problem
\begin{equation}\label{eq:motivation-pullback-inverse}
\min_{x\in\mathcal M}f(x),
\qquad
f(x)=\frac12\|Ax-b\|_2^2,
\qquad
\mathcal M=\varphi^{-1}(L),
\end{equation}
where $\varphi:\R^n\to\R^n$ is a diffeomorphism and $L$ is a lower-dimensional
affine plane.
The manifold carries the restriction of the pullback metric
$g=\varphi^*\langle\cdot,\cdot\rangle_2$.
We focus on this setting because learned pullback models provide readily
evaluable manifold mappings, while quadratic losses model tasks such as image
denoising \citep[Sections~2.2--3.3]{diepeveen2025isoriemannianoptimizationlearneddata}.
The pullback metric gives us geodesics by mapping latent straight lines
back to data space, while the loss is measured in ambient Euclidean space.
\begin{center}
\itshape
Which tangent direction should we follow,\\
and how should we measure the distance traveled along the resulting geodesic?
\end{center}

\begin{figure}[htbp]
\centering
\includegraphics[width=.756\linewidth]{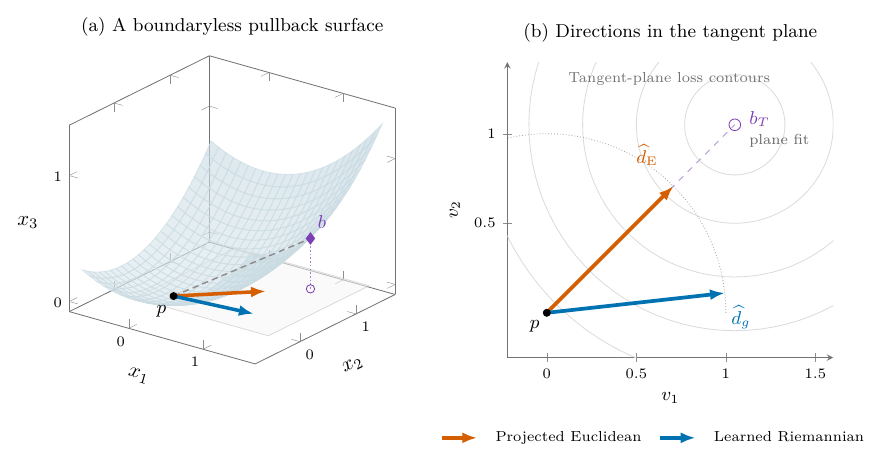}
\caption{Two descent directions on a pullback surface and its tangent plane.}
\label{fig:intro-gradient-directions}
\end{figure}

\vspace{1pt}
\noindent\textbf{(A) Search direction}.
Classical Riemannian descent uses the Riemannian gradient $\operatorname{grad}_g f$
with the exponential map.
Even on a fixed embedded manifold, changing the pullback metric can change the
Riemannian gradient, as Figure~\ref{fig:motivation-gradient-fields} illustrates.
As the introduction explains, this can adversely affect downstream optimization.
This motivates using the projected Euclidean gradient $P_p\nabla_E f(p)$,
which depends only on the manifold and the ambient objective.
For denoising, where $A=I$ and $b$ is the noisy observation, the corresponding
descent step solves the reconstruction problem on the affine tangent plane,
\begin{equation}\label{eq:motivation-tangent-plane-fit}
\underset{v\in T_p\mathcal M}{\arg\min}\,
\frac12\|p+v-b\|_2^2
=P_p(b-p)=-P_p\nabla_Ef(p).
\end{equation}
Thus the projected Euclidean descent direction points toward the closest
tangent-plane reconstruction
$b_T=p-P_p\nabla_Ef(p)$, as illustrated in
Figure~\ref{fig:intro-gradient-directions}.

\vspace{1pt}
\noindent\textbf{(B) Geodesic step length}.
A $g$-geodesic has constant $g$-speed, while its Euclidean speed can vary.
A prescribed exponential step can therefore overshoot the minimizer
(see Example~\ref{ex:intro-speed-counterexample}).
The same principle as in (A) suggests using ambient Euclidean arclength
as a fixed measure of distance along the chosen geodesic.
Reparametrizing the path at constant $\ell^2$-speed makes a tangent step $v$
correspond to travelled ambient arclength $\|v\|_2$.

Combining this convention with the projected Euclidean gradient gives IRD.
In the MNIST denoising experiments of Subsection~\ref{sec:mnist-denoising},
IRD reached the common warm-start stationarity threshold on all $30$ targets,
compared with $6$ for RD.
It is natural to ask whether a second-order Newton method can reach a tighter
stationarity tolerance from an IRD warm start, and whether IRN can improve
on RN for the pullback inverse problem~\eqref{eq:motivation-pullback-inverse}.

\subsection{Iso-Riemannian geometry}\label{subsec:iso-connection} 
For a Riemannian submanifold $(\M,g) \subset \R^n$ embedded by inclusion in $\R^n$,
the iso-connection 
\cite{diepeveen2025manifoldlearningnormalizingflows} $\nabla^{\iso}_{(\cdot)}(\cdot):\Gamma^\infty(\M) \times \Gamma^\infty(\M) \to \Gamma^0(\M)$ is defined as
\begin{equation}
\label{defn:iso-connection-1}
\csname ltx@label\endcsname{defn:iso-connection}
\nabla^{\iso}_v X
:=\frac{1}{\|v\|_2}
\left[\nabla_v\left(\|\mathcal P_{(\cdot)\leftarrow p}v\|_2\,X\right)\right]_p
\end{equation}
For $v=0$, set $\nabla^{\iso}_0 X(p)=0$.
This is $1$-homogeneous but not additive in $v$. 

Similar to how the Levi-Civita connection generates Riemannian geometry, the iso-connection,
despite being nonlinear in $v$, generates iso-Riemannian geometry: it comes with geodesics
$\gamma^{\iso}_{p,q}$, exponential mapping $\exp^{\iso}_p$, logarithmic mapping $\log^{\iso}_{p}$,
and parallel transport $\mathcal P^{\iso}_{q\leftarrow p}$, all of which can be written explicitly
in terms of manifold mappings under the Levi-Civita connection. Assuming that $(\M,g)$ is complete
and $\exp_p$ (under the Levi-Civita connection) is a global diffeomorphism, we have, for $p\ne q$ and $0\ne v\in T_pM$,
\begin{align}
\label{eq:irg-iso-geodesic}
\gamma^{\iso}_{p,q}(t)
&=\gamma_{p,q}\bigl(\tau_{p,q}(t)\bigr),\\
\label{eq:irg-iso-exp}
\exp^{\iso}_p(v)
&=\exp_p\bigl(\lambda_p(v)v\bigr),\\
\label{eq:irg-iso-log}
\log^{\iso}_p q
&=\frac{\int_0^1\|\dot\gamma_{p,q}(s)\|_2\,ds}{\|\log_p q\|_2}\log_p q,\\
\label{eq:irg-iso-parallel-transport}
\mathcal P^{\iso}_{q\leftarrow p}w
&=\frac{\|\log_p q\|_2}{\|\log_q p\|_2}\mathcal P_{q\leftarrow p}w,
\qquad w\in T_pM.
\end{align}
Here $\tau_{p,q}:[0,1]\to[0,1]$ and $\lambda_p(v)>0$, for $v\ne0$, are defined by
\begin{align}
\label{eq:irg-arclength-reparametrization}
\tau_{p,q}(t)
&:=\inf\left\{t'\in[0,1]\;\middle|\;
t\int_0^1\|\dot\gamma_{p,q}(s)\|_2\,ds
=\int_0^{t'}\|\dot\gamma_{p,q}(s)\|_2\,ds\right\},\\
\label{eq:irg-iso-exp-scaling}
\lambda_p(v)
&:=\inf\left\{t'\ge0\;\middle|\;
\int_0^{t'}\|\dot\gamma_v(s)\|_2\,ds=\|v\|_2\right\}.
\end{align}

The ambient Euclidean length of the selected $g$-geodesic defines the
iso-distance,
\begin{equation}\label{eq:irg-iso-distance}
d^{\iso}(p,q):=\int_0^1\|\dot\gamma_{p,q}(s)\|_2\,ds,
\qquad d^{\iso}(p,p)=0.
\end{equation}
In general, $d^{\iso}$ can fail the triangle inequality
\citep[Section~3.1, before Theorem~4]{diepeveen2025manifoldlearningnormalizingflows}.
On a domain $U$ where the selected geodesics are defined, for $p_*\in U$ and
$\rho>0$, write
$B^{\iso}_\rho(p_*):=\{p\in U:d^{\iso}(p,p_*)<\rho\}$.

The following properties summarizes the results of 
\citep[Section~3.1, Theorems~1--5 and Remark~2]{diepeveen2025manifoldlearningnormalizingflows};
see also \citep[Section~2.3]{diepeveen2025isoriemannianoptimizationlearneddata}.

\begin{proposition}[Properties of the iso-Riemannian mappings]
\label{prop:iso-manifold-mappings}
Use the mappings above on a common geodesic branch. The domain of
$\exp_p^{\iso}$ on this branch consists of $0$ and the vectors $v$
for which the arclength in \eqref{eq:irg-iso-exp-scaling} is attained on
the branch. At coincident endpoints set $\gamma^{\iso}_{p,p}(t)=p$,
$\exp_p^{\iso}(0)=p$, $\log_p^{\iso}p=0$, and
$\mathcal P^{\iso}_{p\leftarrow p}=\mathrm{id}_{T_p\mathcal M}$.
\begin{enumerate}
\item \textit{Exponential and logarithm.}
The maps are inverses on their corresponding domains,
\begin{equation*}
\log_p^{\iso}\bigl(\exp_p^{\iso}(v)\bigr)=v,
\qquad
\exp_p^{\iso}\bigl(\log_p^{\iso}q\bigr)=q.
\end{equation*}
Moreover, $\|\log_p^{\iso}q\|_2=d^{\iso}(p,q)$ and
$d^{\iso}(p,\exp_p^{\iso}(v))=\|v\|_2$.

\item \textit{Geodesic velocity.}
For $p\ne q$, writing $s=\tau_{p,q}(t)$ gives
\begin{equation*}
\dot\gamma^{\iso}_{p,q}(t)
=\frac{d^{\iso}(p,q)}{\|\dot\gamma_{p,q}(s)\|_2}\dot\gamma_{p,q}(s).
\end{equation*}
In particular, $\dot\gamma^{\iso}_{p,q}(0)=\log_p^{\iso}q$ and
the iso-geodesic has constant $\ell^2$-speed $d^{\iso}(p,q)$.

\item \textit{Parallel transport.}
The map $\mathcal P^{\iso}_{q\leftarrow p}:T_p\mathcal M\to T_q\mathcal M$
is linear. It transports the geodesic velocity and preserves its $\ell^2$ norm,
\begin{align*}
\mathcal P^{\iso}_{q\leftarrow p}\dot\gamma^{\iso}_{p,q}(0)
&=\dot\gamma^{\iso}_{p,q}(1),\\
\bigl\|\mathcal P^{\iso}_{q\leftarrow p}\dot\gamma^{\iso}_{p,q}(0)\bigr\|_2
&=\|\dot\gamma^{\iso}_{p,q}(0)\|_2.
\end{align*}
It can distort $\ell^2$ norms in other directions. Reversing the path gives
\begin{equation*}
\bigl(\mathcal P^{\iso}_{q\leftarrow p}\bigr)^{-1}
=\mathcal P^{\iso}_{p\leftarrow q},
\qquad
\mathcal P^{\iso}_{q\leftarrow p}\log_p^{\iso}q=-\log_q^{\iso}p.
\end{equation*}
For $p,q,r$ along the same selected geodesic, with all transports taken along
it, we have
\begin{equation*}
\mathcal P^{\iso}_{r\leftarrow q}\mathcal P^{\iso}_{q\leftarrow p}
=\mathcal P^{\iso}_{r\leftarrow p}.
\end{equation*}
\end{enumerate}
\end{proposition}

Why is the iso-connection constructed as in \eqref{defn:iso-connection}?
We can construct the mappings above independently of the iso-connection
\citep[Section~3.1]{diepeveen2025manifoldlearningnormalizingflows}.
The choice in \eqref{defn:iso-connection} makes the reparametrized curves
satisfy the iso-geodesic equation and makes $\nabla^{\iso}$ agree with
differentiation by iso-parallel transport. Proposition~\ref{prop:equiv-defn-iso-connection}
in Appendix~\ref{app:iso-connection-formulations} gives both formulations.

\subsubsection{Properties of the Iso-Connection}\label{subsubsec:iso-connection-properties} We summarize properties and representations of the iso-connection
for later use in  Section \ref{sec:irn}.

\vspace{1pt}
\noindent\textbf{Homogeneity of $\nabla^{\iso}X$}\label{subsec:homogeneity} 
It's clear from (\ref{defn:iso-connection}) that $v\mapsto \nabla^{\iso}_v X$ is a homogeneous map of degree $1$ from $T_pM$ to $T_pM$. 
Additivity in $v$ can fail, as illustrated by the shear example in
Section~\ref{sec:pullback-geometry}.
For every continuous degree-one homogeneous map $\mathcal{H}:T_pM\to T_pM$ we have
\[
\mathcal{H}(0)=0,\qquad
\|\mathcal{H}(v)\|_2\leq\|\mathcal{H}\|_2\|v\|_2,\qquad
\|\mathcal{H}\|_2:=\sup_{\|u\|_2=1}\|\mathcal{H}(u)\|_2<\infty,
\]
Linear combinations and compositions of such maps remain continuous and homogeneous, while any bijective $\mathcal{H}$ satisfies $\mathcal{H}^{-1}(\lambda v)=\lambda \mathcal{H}^{-1}(v)$ for all $\lambda\in\R$ and $v\in T_pM$.

\vspace{1pt}
\noindent\textbf{Perturbation Decomposition}
Writing $T_p(v):=\nabla_v X(p)$ and $\gamma_v(t)=\exp_p(tv)$, the first part of \cref{prop:equiv-defn-iso-connection} gives
\begin{equation}
\label{eq:purt_decomp}
    \nabla^{\iso}_v X(p)=T_p(v)+c_p(v)X(p),\qquad
    c_p(v):=
    \begin{cases}
      \left.\dfrac{d}{dt}\log\|\dot\gamma_v(t)\|_2\right|_{t=0}, & v\ne0,\\
      0, & v=0.
    \end{cases}
\end{equation}

\vspace{1pt}
\noindent\textbf{Implicit Form}
For fixed $p$, assume that $T_p$ and the map $v\mapsto\nabla^{\iso}_vX(p)$ are bijective, and write $S(z):=[\nabla^{\iso}X(p)]^{-1}(z)$ for $z\in T_pM$.
Substituting $v=S(z)$ into \eqref{eq:purt_decomp} and applying $T_p^{-1}$ gives
\begin{equation}
\label{eq:implicit_decomp}
    S(z)=T_p^{-1}(z)-c_p(S(z))T_p^{-1}(X(p)).
\end{equation}

\section{Iso-Riemannian Newton's Method}\label{sec:irn}
For a vector field $X\in\Gamma(\M)$, the iso-Riemannian Newton update is defined by 
\begin{equation}\label{eq:irn-iteration}
    Np^{(k)}=\exp^{\iso}_{p^{(k)}}(v),
\end{equation}
where $v\in T_{p^{(k)}}\M$ solves the iso-Newton equation at $p=p^{(k)}$,
\begin{equation}\label{eq:background-iso-newton}
    \nabla^{\iso}_v X(p)=-X(p).
\end{equation}
If the direction map $\nabla^{\iso}X(p)\colon v\mapsto\nabla^{\iso}_v X(p)$
is invertible, equation~\eqref{eq:background-iso-newton} has a unique solution.
If this step lies in the domain of $\exp_p^{\iso}$, the Newton
update~\eqref{eq:irn-iteration} is well defined, with
\[
    v=\bigl[\nabla^{\iso}X(p)\bigr]^{-1}\!\bigl(-X(p)\bigr).
\]

Under~\hyperref[cond:iso_invertibility]{\textbf{(C1)}}, we first show that the iso-Newton equation has a unique solution at every point sufficiently close to the zero $p_*$ (Proposition~\ref{consequences_of_C1}).
Under the additional bound $K_{p_*}<\infty$, Theorem~\ref{thm:irn-local-convergence} shows that the iterates starting sufficiently close to $p_*$ are well defined and converge quadratically to $p_*$ in $\ell^2$.

\subsection{Preliminaries}\label{subsec:irn-preliminaries}

The residual measures how far the exact step $\log_p^{\iso}p_*$ is from satisfying the iso-Newton equation~\eqref{eq:background-iso-newton}.
Our proof follows the residual-decomposition strategy of \citet{FernandesFerreiraYuan2017} and adapts the condition on the covariant derivative in \href{https://doi.org/10.1007/s10898-020-00885-0}{Bortoloti et al.\ (2020, Theorem~2)}.
To turn a bound on the residual into a bound on the distance from the next iterate to $p_*$, we need two ingredients.
\begin{enumerate}
    \item \textbf{Local geometry.} We need a common neighborhood in which the iso-exponential, iso-logarithm, and iso-parallel transport are well defined as the base point varies. We also need to control how the iso-exponential separates endpoints and how iso-parallel transport changes ambient norms.
    \item \textbf{Solvability and stability of the Newton direction.} To bound the difference between the computed step and the exact step by the residual, we need the direction map $v\mapsto\nabla^{\iso}_vX(p)$ to be invertible near $p_*$, with a Lipschitz constant for its inverse that is uniform in $p$. Since the direction map can be nonlinear, we establish these properties by controlling its nonlinear correction.
\end{enumerate}

\par\smallskip
\vspace{1pt}
\noindent\textbf{(A) Iso-Injectivity Radius $\hat{r}_{p_*}$.} We first establish a common local domain for the iso-ex\-ponential, iso-logarithm, and iso-parallel transport.
\begin{lemma}[Uniform Iso-Injectivity Radius]\label{lem:iso-exp-inj-local}
There exist $\hat r_{p_*}>0$ and a neighborhood $U$ of $p_*$ such that, for every $p\in B^{\iso}_{\hat r_{p_*}/2}(p_*)$, the map $\exp^{\iso}_p$ is well defined and injective on
\[
B^{\iso}_{\hat r_{p_*}}(0_p):=\{v\in T_p\mathcal{M}:\|v\|_2<\hat r_{p_*}\},
\]
and its image lies in $U$. Any two points in $U$ are joined by a unique minimizing $g$-geodesic contained in $U$, so the corresponding iso-logarithms and iso-parallel transports are unambiguously defined.
In particular, this applies to $p=\exp^{\iso}_{p_*}(u)$ and $q=\exp^{\iso}_{p_*}(v)$ whenever $\|u\|_2,\|v\|_2<\hat r_{p_*}$.
\end{lemma}

    \begin{remark}
    Integrating the uniform norm comparison between $\|\cdot\|_g$ and $\|\cdot\|_{\ell^2}$ \eqref{eq:bilipschitz} (established in Appendix~\ref{app:uniform-iso-injectivity}) along $g$-geodesics in $U$ gives the distance comparison \eqref{eq:bilipschitz_d}:
    \[
    C^{-1}d(x,y)\leq d^{\iso}_{\R^d}(x,y)\leq C\,d(x,y) \quad \forall x,y\in U
    \]
    Near $p_*$, there exists $C_E\geq 1$ such that
    \begin{equation}\label{eq:local-chord-comparison}
    \|p-p_*\|_2 \leq d^{\iso}_{\R^d}(p,p_*) \leq C_E\|p-p_*\|_2.
    \end{equation}
    The lower bound holds because the ambient chord from $p$ to $p_*$ is no longer than the geodesic  on $\M$ joining them.
    Writing $p=\exp_{p_*}(w)$ in normal coordinates, we have $p-p_*=w+O(\|w\|_2^2)$,
    which gives $\|w\|_2\leq 2\|p-p_*\|_2$ for $p$ sufficiently close to $p_*$.
    Since $d(p,p_*)=\|w\|_{g_{p_*}}$, the upper bound in \eqref{eq:local-chord-comparison} follows from
    \[
    d^{\iso}_{\R^d}(p,p_*)
    \overset{\eqref{eq:bilipschitz_d}}{\leq} C\,d(p,p_*)
    = C\|w\|_{g_{p_*}}
    \overset{\eqref{eq:bilipschitz}}{\leq} C^2\|w\|_2
    \leq 2C^2\|p-p_*\|_2.
    \]
    \end{remark}
Henceforth, we restrict the convergence analysis to $B^{\iso}_{\hat r_{p_*}/2}(p_*)$, shrinking subsequent neighborhoods when necessary.

\par\smallskip
\vspace{1pt}
\noindent\textbf{(B) Iso-Geodesic Spread Constant $K_{p_*}$}  The constant $K_{p_*}$ bounds the distance between two iso-exponential endpoints in terms of the difference between their tangent steps.
\begin{equation}
\label{eq:Kp}
K_{p_*}
=
\sup\left\{
\frac{d^{\iso}_{\R^d}\bigl(\exp^{\iso}_p(u),\exp^{\iso}_p(v)\bigr)}{\|u-v\|_2}
\ \middle|\ 
\begin{gathered}
p\in B^{\iso}_{\hat r_{p_*}/2}(p_*),\quad u,v\in T_pM,\\
\|u\|_2<\hat r_{p_*}/2,\quad 0<\|u-v\|_2<\hat r_{p_*}/2
\end{gathered}
\right\}.
\end{equation}
In particular, taking $u=cv,c>1$, let $a = \exp_{p}^{\iso}(u),b = \exp_p^{\iso}(v)$
\begin{equation}
\label{eq:addtive_iso_distance}
\|cv\|_2 = \|u\|_2 = \int_0^1 \| \dot{\gamma}_{p,a}(t)\|_2 \,dt = \int_0^1 \| \dot{\gamma}_{p,b}(t)\|_2 \,dt + \int_0^1 \| \dot{\gamma}_{b,a}(t)\|_2 \,dt = \|v\|_2 + d^{\iso}_{\R^d}(a,b)
\end{equation}
We have that
\begin{equation}
\label{K_p_lower_bound}
 K_{p^*} \geq \frac{d^{\iso}_{\R^d}\bigl(\exp^{\iso}_p(u),\exp^{\iso}_p(v)\bigr)}{\|u-v\|_2} = \frac{\|cv\|_2 - \|v\|_2}{\|(c-1)v\|} \overset{c>1}{=}  1   
\end{equation}
In the case of $\dim \manifold = 1$, for any $u,v\in T_pM,u\neq v$, there exist $c\in \R\backslash \{0\}$ such that $u= cv$. Similar calculations as (\ref{eq:addtive_iso_distance}) and (\ref{K_p_lower_bound}) for $c<0$ and $0<c<1$ yields that $K_{p*} = 1$.

\begin{remark}
    For the case $\dim \manifold >1$, we need to assume $K_{p*}<\infty$ for proving theorems. 
\end{remark}

We use $\kappa$ to compare ambient norms before and after ordinary or iso-parallel transport.
\begin{equation}
\label{kappa}
\kappa
=
\sup_{p\in B^{\iso}_{\hat r_{p_*}/2}(p_*)}
\max\!\left\{
\bigl\|\partransport^{\iso}_{p_*\leftarrow p}\bigr\|_{2},
\;
\bigl\|\partransport^{\iso}_{p\leftarrow p_*}\bigr\|_{2},
\;
\bigl\|\partransport_{p_*\leftarrow p}\bigr\|_{2},
\;
\bigl\|\partransport_{p\leftarrow p_*}\bigr\|_{2} 
\right\} <\infty
\end{equation}
Note that $\kappa < \infty$ since the uniform norm comparison \eqref{eq:bilipschitz} on $U$, established in the proof of Lemma~\ref{lem:iso-exp-inj-local}, implies that
\[
\|\partransport^{\iso}_{p_* \leftarrow p}\|_2 \overset{\text{defn}}{=} \frac{\|\log_p p_*\|_2}{\|\log_{p_*} p\|_2} \|\ \partransport_{p_* \leftarrow p}\|_2 \overset{(\ref{eq:bilipschitz})}{\leq} \left( C^2  \frac{\|\log_p p_*\|_{g_p}}{\| \log_{p_*} p\|_{g_{p_*}}} \| \right) \left( C^2\right)  =C^4
\]
Where in the inequality we used that
\[
\|\partransport_{p_* \leftarrow p}\|_2 = \sup_{\|v\|_2 = 1} \| \partransport_{p_* \leftarrow p } v \|_2  \leq C \sup_{\|v\|_2 = 1} \| \partransport_{p_* \leftarrow p } v \|_g = C  \sup_{\|v\|_2 = 1} \| v \|_g \leq C^2 
\]
And other two in (\ref{kappa}) follows similarly.

\par\smallskip
\vspace{1pt}
\noindent\textbf{(C) Invertibility of $v \mapsto \nabla^{\iso}_v X$} At a fixed point $p$ where $\nabla X(p)$ is invertible, a sufficiently small nonlinear correction preserves invertibility and gives a Lipschitz bound for the inverse.
\begin{proposition}[Solvability of the iso-Newton equation at a point]
\label{prop:iso_connection_bilpschitz_criterion}
    Let $p\in M$ such that the linear map $v\mapsto\nabla_vX(p)$ is invertible. Assume that $c_p$ is $L$-Lipschitz on $T_pM$ and
\[
L\|[\nabla X(p)]^{-1}(X(p))\|_2<1.
\]
Then the map $v\mapsto\nabla^{\iso}_vX(p)$ is a bi-Lipschitz homeomorphism of $T_pM$ onto itself.
\end{proposition}
\begin{proof}
 For notation clarity let $T(v):=\nabla_vX(p)$ and $T^{\iso}(v):=\nabla^{\iso}_vX(p)$, and write $c=c_p$. By \eqref{eq:purt_decomp}, $T^{\iso}(v)=T(v)+c(v)X(p)$. Observe that $T^{\iso}(v) = T(v+c(v)a)$, where $a:=T^{-1}(X(p))$. Write $G(v) = v+c(v)a$ and estimate that
\[
(1-L\|a\|) \|v-w\| \leq \underbrace{\|(v-w) + (c(v) - c(w))a\|}_{\|G(v) - G(w)\|} \leq (1+L\|a\|) \|v-w\|
\]
It's clear from the bi-Lipschitz relation that $G$ is injective and continuous. For any $w\in T_pM$, the mapping $v_{n+1} = w-c(v_n)a$ is contractive, so $G$ is surjective, and thus $T^{\iso}=T\circ G$ is surjective.
\end{proof}

For the convergence estimate, we also need to control how the direction map varies with the base point.
\begin{definition}[iso-$L_X$-Lipschitz continuity]
$\nabla^{\iso}X$ is iso-$L_X$-Lipschitz continuous at $p_\ast$ if there exists $\rho >0$ such that 
  \[
  \Bigl\| \partransport^{\iso}_{p_*\leftarrow p}  \nabla^{\iso}X(p) 
\partransport^{\iso}_{p \leftarrow p_*}
- \nabla^{\iso}X(p_*)
\Bigr\|_{2} \leq L_X d^{\iso}_{\R^d}(p,p_*), \qquad \forall p\in B^{\iso}_\rho (p_*).
  \]
\end{definition}

Let $p_*\in M$ satisfy $X(p_*)=0$. To obtain local invertibility near $p_*$, Proposition~\ref{prop:iso_connection_bilpschitz_criterion} implies it is sufficient to ensure that
\begin{equation}
\rho(p):=L(p)\,\|[\nabla X(p)]^{-1}(X(p))\|_2<1
\label{cond:iso_connection_invertible}
\end{equation}
holds throughout a neighborhood of $p_*$. At $p_*$, the correction
$c_{p_*}(v)X(p_*)$ vanishes. The second and third assumptions in~\hyperref[cond:iso_invertibility]{\textbf{(C1)}} ensure that $T_p^{-1}$ and the Lipschitz constants of $c_p$ remain bounded near $p_*$. Since $X(p)\to 0$ as $p\to p_*$, the smallness criterion of Proposition~\ref{prop:iso_connection_bilpschitz_criterion} then holds throughout a neighborhood of $p_*$. The first assumption controls how the derivative varies with $p$ and gives the quadratic Taylor remainder in Subsection~\ref{subsec:irn-local-convergence}.
\begin{condition}[\textbf{C1}: Smallness of Nonlinearity]
\label{cond:iso_invertibility}
A vector field $X\in \Gamma(M)$ satisfies condition~\hyperref[cond:iso_invertibility]{\textbf{(C1)}} if
\begin{enumerate}[beginpenalty=10000]
    \item  $\nabla^{\iso} X(p)$ is locally iso-$L_X$-Lipschitz continuous at $p_*$ 
    \item $\nabla X(p_*)$ is invertible (equivalently, $\nabla^{\iso}X(p_*)$ is invertible). 
    \item There exist Lipschitz constants $L(p)$ of $c_p(v)$, with $L:B_l(p_*)\to[0,L_c]$ for some $l,L_c>0$.
\end{enumerate}
\end{condition}

\begin{proposition}[Solvability in a neighborhood]
\label{consequences_of_C1}
If $X\in \Gamma(\manifold)$ satisfies condition~\hyperref[cond:iso_invertibility]{\textbf{(C1)}}, then

 \begin{enumerate}
     \item $\nabla X(p)^{-1}$ is locally bounded near $p_*$.
     \item There exists $\delta_{\inv}>0$ ,$\exists \rho <1$ such that 
\begin{equation}
\label{C1:smallness_of_non_linearity}
           \rho(p) \leq L_c \|\nabla X(p)^{-1}X(p)\|_2 <\rho < 1 ,\quad \forall p\in B_{\delta_{\inv}}(p_*). 
\end{equation}
    \item $\nabla^{\iso}X(p)$ is invertible for all $p\in B_{\delta_{\inv}}(p_*)$.
 \end{enumerate}
\end{proposition}

\begin{proof}
Continuity of $\nabla X(p)$ gives that for $p\in B_\delta(p_*)$, chosen sufficiently small that $B_\delta(p_*)\subset B^{\iso}_{\hat r_{p_*}/2}(p_*)$,
\[
\left\|
\partransport^{\iso}_{p_*\leftarrow p}\circ \nabla X(p)\circ \partransport^{\iso}_{p\leftarrow p_*}
-\nabla X(p_*)
\right\|_2
\leq
\frac{1}{2\|\nabla X(p_*)^{-1}\|_2}.
\]
By Banach's lemma, $\partransport^{\iso}_{p_*\leftarrow p}\circ \nabla X(p)\circ \partransport^{\iso}_{p\leftarrow p_*}$ is invertible for $p\in B_\delta(p_*)$, hence $\nabla X(p)$ is invertible. Moreover,
\[
\|\nabla X(p)^{-1}\|_2
\leq
\kappa^2
\frac{\|\nabla X(p_*)^{-1}\|_2}
{1-\|\nabla X(p_*)^{-1}\|_2
\left\|
\partransport^{\iso}_{p_*\leftarrow p}\circ \nabla X(p)\circ \partransport^{\iso}_{p\leftarrow p_*}
-\nabla X(p_*)
\right\|_2}
\leq
2\kappa^2\|\nabla X(p_*)^{-1}\|_2 .
\]
the RHS is locally bounded, hence item 1 follows.

By continuity of $X$, $\|X(p)\|_2\to 0$ as $p \to p_*$. Combining this with item 1 and choosing $\delta_{\inv}\leq\delta$ gives item 2. Item 2 and Proposition \refp{prop:iso_connection_bilpschitz_criterion} gives  item 3.
\end{proof}

To bound the difference between the Newton step and $\log_p^{\iso}p_*$ by the residual, we need a Lipschitz constant for the inverse direction map that is independent of $p$ in a neighborhood of $p_*$.
\begin{proposition}[Uniform inverse Lipschitz bound]
\label{prop:uniform-inverse-lipschitz}
Assume condition~\hyperref[cond:iso_invertibility]{\textbf{(C1)}} and $X(p_*)=0$. After shrinking $\delta_{\inv}$ if necessary, the inverse maps $S_p:T_p\mathcal M\to T_p\mathcal M$, defined by
\[
S_p(z):=[\nabla^{\iso}X(p)]^{-1}(z),
\qquad z\in T_p\mathcal M,\quad p\in B_{\delta_{\inv}}(p_*),
\]
satisfy
\[
\|S_p(z)-S_p(z')\|_2\leq L_S\|z-z'\|_2,
\qquad z,z'\in T_p\mathcal M,
\]
for a constant $L_S>0$ independent of $p$.
\end{proposition}
\begin{proof}
By Proposition~\ref{consequences_of_C1}, the inverse maps are well defined near $p_*$. Put $T_p(v):=\nabla_vX(p)$. For fixed $p$, subtracting \eqref{eq:implicit_decomp} gives, for $z,z'\in T_pM$,
\begin{align*}
\label{eq:lip_est_for_S}
    \|S_p(z) - S_p(z')\|_2 &\leq \|T_p^{-1}(z) - T_p^{-1}(z')\|_2 + \big|c_p(S_p(z)) - c_p(S_p(z'))\big| \|T_p^{-1}(X(p))\|_2 \\
    &\leq \|T_p^{-1}\|_2 \|z-z'\|_2 + L_c \|T_p^{-1}(X(p))\|_2\|S_p(z) - S_p(z')\|_2.
\end{align*}
By \eqref{C1:smallness_of_non_linearity}, the coefficient $L_c\|T_p^{-1}(X(p))\|_2$ is bounded by a fixed $\rho<1$. Moving this term to the left gives
\begin{equation}
\label{S_estimate}
    \|S_p(z) - S_p(z')\|_2 \leq \frac{\|T_p^{-1}\|_2}{1-\rho} \|z-z'\|_2.
\end{equation}
By Proposition~\ref{consequences_of_C1}, $\|T_p^{-1}\|_2\leq C_A$ for a fixed $C_A>0$ near $p_*$. Thus \eqref{S_estimate} gives the uniform Lipschitz constant $L_S=C_A/(1-\rho)$.
\end{proof}

\subsection{Local quadratic convergence}\label{subsec:irn-local-convergence}
We now state the IRN local convergence theorem under condition~\hyperref[cond:iso_invertibility]{\textbf{(C1)}} and $K_{p_*}<\infty$, and give a sketch of the proof.
The uniform Lipschitz bound for the inverse direction maps, obtained under \hyperref[cond:iso_invertibility]{\textbf{(C1)}}, reduces the main convergence estimate to estimating the residual at each iterate, adapting the residual decomposition of \citet{FernandesFerreiraYuan2017}.
\begin{theorem}[IRN Local Convergence]
\label{thm:irn-local-convergence}
Let $X\in\Gamma(\M)$ and $X(p_*)=0$. Assume condition
\hyperref[cond:iso_invertibility]{\textbf{(C1)}} and $K_{p_*}<\infty$.
There exist $C,\delta>0$ with $C\delta<1$ such that, for every
$p_0\in B^{\iso}_\delta(p_*)$, the IRN iterates
\begin{equation}\label{alg:iso_newton}
p_{k+1}\coloneqq Np_k\coloneqq
\exp^{\iso}_{p_k}\!\Bigl(-\bigl[\nabla^{\iso}X(p_k)\bigr]^{-1}X(p_k)\Bigr)
\end{equation}
are well defined, remain in $B^{\iso}_\delta(p_*)$, and converge
quadratically to $p_*$ in $\ell^2$. More precisely, for every $k\geq0$,
\begin{equation}\label{eq:irn-euclidean-step}
\|p_{k+1}-p_*\|_2\leq C\|p_k-p_*\|_2^2.
\end{equation}
Consequently,
\begin{equation}\label{eq:irn-euclidean-iterates}
\|p_k-p_*\|_2\leq \frac{1}{C}\bigl(C\|p_0-p_*\|_2\bigr)^{2^k},
\qquad k\geq0.
\end{equation}
\end{theorem}

\vspace{1pt}
\noindent\textbf{Sketch of Proof for Theorem \refp{thm:irn-local-convergence}}. We aim to obtain an estimate of the form
\[
\|Np_k-p_*\|_2\leq C\|p_k-p_*\|_2^2.
\]
Once we show that the iterates remain in the ball where this estimate holds,
\eqref{eq:irn-euclidean-iterates} follows by induction.
Note that, for $p$ sufficiently close to $p_*$, \eqref{eq:Kp} gives
\begin{align}
    \|Np-p_*\|_2
&\le d^{\iso}_{\R^d}(Np,p_*)\nonumber\\
&= d^{\iso}_{\R^d}\!\Bigl(\exp^{\iso}_p\bigl(-\nabla^{\iso}X(p)^{-1}X(p)\bigr),\ \exp^{\iso}_p\bigl(\log^{\iso}_p p_*\bigr)\Bigr)\nonumber\\
&\le K_{p_*}\|[\nabla^{\iso}X(p)]^{-1}X(p)+\log^{\iso}_p p_*\|_2.
\end{align}
Let $S(z):=[\nabla^{\iso}X(p)]^{-1}(z)$, $a = X(p)$, $b = \bigl[\nabla^{\iso}X(p) \bigr] \log^{\iso}_{p}p^\ast$, using the Lipschitz continuity and homogeneity of $S$,
\begin{align}
\| [\nabla^{\iso} X(p)]^{-1} X(p) + \log^{\iso}_p p^*\|_2
&=\|S(-a)-S(b)\|_2
\leq L_S\|a+b\|_2,
\end{align}
It remains to show that $\|a+b\|_2=O(d^{\iso}_{\R^d}(p,p_*)^2)$, which then gives quadratic convergence in $\ell^2$ by the chord comparison \eqref{eq:local-chord-comparison}.

\subsubsection{Preparatory Estimates}\label{subsec:irn-estimates}
Write
\[
a=X(p),\qquad b=\bigl[\nabla^{\iso}X(p)\bigr]\log^{\iso}_p p_*.
\]

\vspace{1pt}
\noindent\textbf{Estimating $\|a+b\|_2$}\label{subsec:a+b}
In \eqref{eq:split-triangle}, we break $a+b$ into a transported Taylor remainder at $p_*$ and a derivative comparison term. Both are $O(d^{\iso}_{\R^d}(p,p_*)^2)$: Corollary~\ref{cor:r_goes_to_0} and the transport bound $\kappa$ control the first term, while condition~\hyperref[cond:iso_invertibility]{\textbf{(C1)}} and the transport bound control the second, as shown in Proposition~\ref{prop:a+b} below.

The following lemma from (\cite{diepeveen2025isoriemannianoptimizationlearneddata}, Lemma 2, arXiv v3) implies \ref{cor:r_goes_to_0}. 
\begin{lemma}[FTC]
\label{lem:ftc}
Let $\gamma$ be a nonconstant iso-geodesic and $X\in\Gamma(\mathcal{M})$. Then
\[
\partransport^{\iso}_{\gamma(0)\leftarrow \gamma(t)}X(\gamma(t)) - X(\gamma(0))
=
\int_{0}^{t}\partransport^{\iso}_{\gamma(0)\leftarrow \gamma(s)}\bigl(\nabla^{\iso}_{\dot\gamma(s)}X\bigr)\,ds
\]
\end{lemma}
By~\hyperref[cond:iso_invertibility]{\textbf{(C1)}}, the change in the derivative along the iso-geodesic from $p_*$ is bounded by $L_X$ times the distance traveled.
Integrating this bound from $0$ to $d^{\iso}(p,p_*)$ gives the quadratic remainder below.
\begin{corollary} 
\label{cor:r_goes_to_0}
Let $X\in\Gamma(\mathcal{M})$, $\nabla^{\iso} X(p)$ locally $L_X$ iso-Lipschitz continuous in $B_{\rho}^{\iso}(p_*)$. For $\delta =  \min (\rho,\hat{r}_{p_*}/2)$ such that
\[
r_1(p):=
\frac{
\bigl\|
\partransport^{\iso}_{p_*\leftarrow p}X(p)
-
\bigl[\nabla^{\iso}X(p_*)\log^{\iso}_{p_*}p+X(p_*)\bigr]
\bigr\|_2
}{
d^{\iso}_{\R^d}(p,p_*)^2
} \leq L_X \text{ on } B^{\iso}_{\delta}(p_*)\setminus\{p_*\}
\]
\end{corollary}
\proof Let $\gamma$ be an iso-geodesic with $\gamma(0)=p_*$ and put $v=\dot\gamma(0)$. By Lemma~\ref{lem:ftc},
\begin{align*}
R(t)&:=\partransport^{\iso}_{p_*\leftarrow\gamma(t)}X(\gamma(t))
-X(p_*)-t\,\nabla^{\iso}X(p_*)\,v\\
&=\int_0^t\!\left[
\partransport^{\iso}_{p_*\leftarrow\gamma(s)}
\Bigl(\nabla^{\iso}_{\dot\gamma(s)}X\Bigr)
-\nabla^{\iso}X(p_*)\,v
\right]\,ds.
\end{align*}
For any $p$ such that $d^{\iso}_{\R^d}(p,p_*) <\delta$, consider $\gamma(t) = \exp^{\iso}_{p_*}(tv), v=\log^{\iso}_{p_*}p$ and estimate that
\begin{align}
\|R(1)\|_{2}
&\le \int_{0}^{1}
\Bigl\|
\partransport^{\iso}_{p_*\leftarrow \gamma(s)}  \nabla^{\iso}X(\gamma(s)) 
\partransport^{\iso}_{\gamma(s)\leftarrow p_*}
- \nabla^{\iso}X(p_*)
\Bigr\|_{2}\,\|v\|_{2}\,ds \nonumber\\
&\leq \sup_{q\in\gamma([0,1])} \Bigl\|
\partransport^{\iso}_{p_*\leftarrow q}  \nabla^{\iso}X(q) 
\partransport^{\iso}_{q \leftarrow p_*}
- \nabla^{\iso}X(p_*)
\Bigr\|_{2} \, d^{\iso}_{\R^d}(p,p_*) \\
& \leq L_X \sup_{q\in\gamma([0,1])}d^{\iso}(q,p_*)  \cdot d^{\iso}(p,p_*) \\
& \leq L_X  d^{\iso}(p,p_*)^2  \qedhere
\label{eq:R1-sup-bound}
\end{align}

\begin{proposition}
\label{prop:a+b}
Let $X$ be a differentiable vector field satisfying \textbf{(C1)} and $X(p_*)=0$. Then
    \[\|a+b\|_2 = \|X(p) + \nabla^{\iso} X(p) \log^{\iso}_p p_*\|_2 \leq 2\kappa L_X d^{\iso}_{\R^d}(p,p_*)^2 \text{ for }p\in B^{\iso}_{\min(\rho,\hat{r}_{p_*}/2)}(p_*)
    \]
\end{proposition}

\begin{proof}
Breaking $a+b$ into a Taylor expansion term and a derivative comparison term
\begin{align} 
\label{eq:split-triangle}
a+b = 
X(p)+\nabla^{\iso}X(p)\log^{\iso}_{p}p_\ast
&=
\left[ X(p)-\partransport^{\iso}_{p\leftarrow p_\ast}\!\Bigl(X(p_\ast)+\nabla^{\iso}X(p_\ast)\log^{\iso}_{p_\ast}p\Bigr) \right] \quad  \nonumber\\
&\quad 
+ \left[ \partransport^{\iso}_{p\leftarrow p_\ast}\!\Bigl(X(p_\ast)+\nabla^{\iso}X(p_\ast)\log^{\iso}_{p_\ast}p\Bigr)
+ \nabla^{\iso}X(p)\log^{\iso}_{p}p_\ast \right]  
\end{align}
By the triangle inequality, 
\begin{align}
\bigl\|X(p)+\nabla^{\iso}X(p)\log^{\iso}_{p}p_\ast\bigr\|_2
&\le
\Bigl\|X(p)-\partransport^{\iso}_{p\leftarrow p_\ast}\!\Bigl(X(p_\ast)+\nabla^{\iso}X(p_\ast)\log^{\iso}_{p_\ast}p\Bigr)\Bigr\|_2 \nonumber\\
&\quad
+\Bigl\|\partransport^{\iso}_{p\leftarrow p_\ast}\!\Bigl(X(p_\ast)+\nabla^{\iso}X(p_\ast)\log^{\iso}_{p_\ast}p\Bigr)
+ \nabla^{\iso}X(p)\log^{\iso}_{p}p_\ast\Bigr\|_2 \nonumber\\
&\overset{(\ref{kappa})}{\le}
\kappa\Bigl\|\partransport^{\iso}_{p_\ast\leftarrow p}X(p)-X(p_\ast)-\nabla^{\iso}X(p_\ast)\log^{\iso}_{p_\ast}p\Bigr\|_2 \nonumber \\
&\quad
+\kappa\Bigl\|\Bigl(\nabla^{\iso}X(p_\ast)-\partransport^{\iso}_{p_\ast\leftarrow p}\circ \nabla^{\iso}X(p)\circ \partransport^{\iso}_{p\leftarrow p_\ast}\Bigr)\log^{\iso}_{p_\ast}p\Bigr\|_2 \nonumber \\
&\le \kappa r_1(p) d^{\iso}_{\R^d}(p,p_*)^2 \nonumber\\
&\quad +\kappa\Bigl\|\Bigl(\nabla^{\iso}X(p_\ast)-\partransport^{\iso}_{p_\ast\leftarrow p}\circ \nabla^{\iso}X(p)\circ \partransport^{\iso}_{p\leftarrow p_\ast}\Bigr)\Bigr\|_2 d^{\iso}_{\R^d}(p,p_*) \nonumber \\
&\leq 2\kappa L_X d^{\iso}_{\R^d}(p,p_*)^2
\end{align}
Therefore $\|a+b\|_2$ is $O(d^{\iso}_{\R^d}(p,p_*)^2)$, as desired. \qedhere
\end{proof}

We now finish the proof of Theorem~\ref{thm:irn-local-convergence}
\begin{proof}
    By Proposition~\ref{consequences_of_C1} we may assume that $\nabla^{\iso}X(p)$ is invertible in $B_{\delta_{\textrm{inv}}}(p_*)$.
Put $S(z):=[\nabla^{\iso}X(p)]^{-1}(z)$, $a=X(p)$, and $b=[\nabla^{\iso}X(p)]\log^{\iso}_p p_*$.
Since $S(-a)=-S(a)$ and $S(b)=\log^{\iso}_p p_*$, the uniform bound \eqref{S_estimate} and Proposition~\ref{prop:a+b} give
\begin{align*}
\|[\nabla^{\iso}X(p)]^{-1}X(p)+\log^{\iso}_p p_*\|_2 =\|S(-a)-S(b)\|_2 \leq L_S\|a+b\|_2
\leq 2\kappa L_XL_S\,d^{\iso}_{\R^d}(p,p_*)^2.
\end{align*}
Hence
\begin{equation}
\label{eq:quadratic_conv}
\|[\nabla^{\iso}X(p)]^{-1} X(p) + \log^{\iso}_p p_*\|_2 \leq M d^{\iso}_{\R^d} (p,p_*)^2,
\end{equation}
where $M>0$ is fixed with $M\geq2\kappa L_XL_S$.
Keeping $M$ fixed, shrink $\delta$ further if necessary so that $B^{\iso}_{\delta}(p_*)$ lies in the neighborhood supporting these bounds and $\delta<\min(\hat r_{p_*}/2,(2K_{p_*}M)^{-1})$. For $p\in B^{\iso}_{\delta}(p_*)$, put $u=\log^{\iso}_p p_*$ and $v=-[\nabla^{\iso}X(p)]^{-1}X(p)$. By \eqref{eq:quadratic_conv} and $K_{p_*}\geq1$,
\[
\begin{aligned}
\|u\|_2&=d^{\iso}_{\R^d}(p,p_*)<\hat r_{p_*}/2,\\
\|u-v\|_2&\leq M d^{\iso}_{\R^d}(p,p_*)^2\leq\tfrac12 d^{\iso}_{\R^d}(p,p_*)<\hat r_{p_*}/4.
\end{aligned}
\]
Hence $\|v\|_2\leq\|u\|_2+\|u-v\|_2<3\hat r_{p_*}/4$, so both exponential endpoints are well defined by Lemma~\ref{lem:iso-exp-inj-local}. If $u=v$, then $Np=p_*$ already. Otherwise, we can apply definition (\ref{eq:Kp}) of $K_{p_*}$ and bound
\begin{align}
d^{\iso}_{\R^d}(Np,p_*) &= d^{\iso}_{\R^d}\!\Bigl(\exp^{\iso}_p\bigl(-\nabla^{\iso}X(p)^{-1}X(p)\bigr),\ \exp^{\iso}_p\bigl(\log^{\iso}_p p_*\bigr)\Bigr) \\
&\overset{\eqref{eq:Kp}}{\leq}
K_{p^*}\,\bigl\| [\nabla^{\iso} X(p)]^{-1} X(p) + \log^{\iso}_p p^*\bigr\|_2 \\
&\overset{(\ref{eq:quadratic_conv})}{\leq} K_{p_*} Md^{\iso}_{\R^d}(p,p_*)^2 \label{Np_basic_iterate}
\end{align}   
Set $C=K_{p_*}M C_E^2$ and shrink $\delta$ further if necessary so that
\eqref{eq:local-chord-comparison} holds on $B^{\iso}_\delta(p_*)$ and $C\delta<1$.
For every $p\in B^{\iso}_\delta(p_*)$, \eqref{Np_basic_iterate} gives
\[
d^{\iso}_{\R^d}(Np,p_*) \leq K_{p_*}M\delta^2 \leq C\delta^2 < \delta.
\]
Thus, given $p_0\in B^{\iso}_\delta(p_*)$, all iterates are well defined and remain in this ball.
By \eqref{Np_basic_iterate} and the chord comparison \eqref{eq:local-chord-comparison},
\[
\|Np_k-p_*\|_2
\leq d^{\iso}_{\R^d}(Np_k,p_*)
\leq K_{p_*}M\,d^{\iso}_{\R^d}(p_k,p_*)^2
\leq C\|p_k-p_*\|_2^2.
\]
This proves \eqref{eq:irn-euclidean-step}. Induction gives
\[
\|p_k-p_*\|_2\leq \frac{1}{C}\bigl(C\|p_0-p_*\|_2\bigr)^{2^k},
\qquad k\geq0.
\]
Since $C\|p_0-p_*\|_2<C\delta<1$, the iterates converge in $\ell^2$
to $p_*$ at a quadratic rate by \eqref{eq:irn-euclidean-step}.
    \end{proof}

\section{Pullback Geometry}\label{sec:pullback-geometry}
The key question is whether IRN can improve for minimizing 
objectives $f$ in Euclidean pullback geometry. In this section, we take a closer look into
this question by considering the least square objectives.
We first make the
iso-connection explicit and illustrate condition~\hyperref[cond:iso_invertibility]{\textbf{(C1)}}.
We then express both methods in a common pullback frame to compare their
Newton iterates and local errors. In one dimension, IRN reduces to ordinary Newton's method in the
Euclidean arclength coordinate. We identify conditions under which IRN has
a smaller local error than RN. Finally, we use examples and a local error
expansion to examine how these mechanisms extend to higher dimensions.

We begin by recording the explicit formula for the iso-connection in
Euclidean pullback geometry.

\begin{proposition}[Iso-connection for a pullback geometry]
\label{prop:iso_connection_for_pullback}
Let $\varphi:\R^n \to \R^n$ be a diffeomorphism, and equip $\R^n$ with the pullback of the $\ell^2$ metric on $\R^n$ to obtain $\M=(\R^n,\varphi^*g_{\ell^2})$.
For $p\in \M$, $0\neq v\in T_p\M$, and $X\in \Gamma(\M)$, one has
\begin{equation}
\label{eq:iso-connection-pullback}
\nabla^{\iso}_v X
=
\nabla_v X
+
\frac{\big\langle \big(\partial_v J^{-1}\big)_p J_p[v],v\big\rangle_2}
{\|v\|^2_2}\,X(p)
\end{equation}
where $J_p:=d\varphi_p$ and $J_x^{-1}:=(d\varphi_x)^{-1}$.
\end{proposition}

\begin{example}[Shear pullback in $\R^2$]\label{ex:shear-pullback}
Fix $\alpha\in\R$ and consider the global diffeomorphism
\[
\varphi(x_1,x_2)=(x_1,x_2+\alpha x_1^2),
\qquad
\psi(y_1,y_2)=(y_1,y_2-\alpha y_1^2).
\]
The preceding proposition gives the speed correction
\begin{equation}\label{eq:shear-c-explicit}
c_p(v)= -2\alpha\,\frac{v_1^2v_2}{\|v\|_2^2},
\qquad v=(v_1,v_2)\in T_p\R^2\simeq \R^2,\quad v\ne0.
\end{equation}
with $c_p(0)=0$. This correction is homogeneous of degree one and globally
Lipschitz with constant $L_c=2|\alpha|$, uniformly in $p$, verifying item~(3)
of condition~\hyperref[cond:iso_invertibility]{\textbf{(C1)}}.
Wherever $\nabla X(p)$ is invertible, the sufficient smallness condition becomes
\[
2|\alpha|\bigl\|[\nabla X(p)]^{-1}X(p)\bigr\|_2<1.
\]
\end{example}

\subsection{Coordinate gradient fields and Newton updates}\label{subsec:pullback-newton-updates}
We write the gradient fields, Newton directions, and updates in a common
pullback frame. These formulas provide the notation for the one-dimensional
and higher-dimensional comparisons below.

\subsubsection{Inverse Problems}~\label{subsubsec:inverse-problems}
Consider the inverse problem
\begin{equation}
    \inf_{x\in\M} f(x),\qquad f:\R^n\to\R,\qquad f(x):=\frac12\|Ax-b\|_2^2,
    \label{inv_prob}
\end{equation}
where $A\in\R^{r\times n}$ and $b\in\R^r$. We give the pullback coordinates
for \eqref{inv_prob} below.

\vspace{1pt}
\noindent\textbf{Manifold and metric.}
Let $\varphi:\R_x^n\to\R_y^n$ be a data-to-latent diffeomorphism with inverse
$\psi$. Fix $y_0\in\R_y^n$ and $B=(b_1,\ldots,b_m)\in\R^{n\times m}$,
with $B^TB=I_m$. Consider the latent plane $L=y_0+\operatorname{range}(B)$,
and let the data manifold $\mathcal M=\psi(L)$ carry the restricted Euclidean
pullback metric ($g=(\varphi|_{\mathcal M})^*\langle\cdot,\cdot\rangle_2$).
We parametrize $L$ and $\mathcal M$ by
\begin{equation}
\label{eq:pullback-parametrization}
y(z)=y_0+Bz,
\qquad
x(z)=\psi(y(z)),
\qquad z\in\R^m.
\end{equation}
Since $\varphi|_{\mathcal{M}}:(\mathcal{M},g)\to L$ is an isometry, the curves $s\mapsto x(z+sa)$ ($a\in\R^m$) are $g$-geodesics.

\vspace{1pt}
\noindent\textbf{Tangent Frame}
The tangent frame on $\M$ induced by the constant frame $(b_1,\ldots,b_m)$ on $L$ is
\begin{equation}
\label{eq:pullback-tangent-frame}
U(z)
:=
(e_1,\ldots,e_m)_{x(z)}
=
\big(D\psi_{y(z)}[b_1],\ldots,D\psi_{y(z)}[b_m]\big)
\in\R^{n\times m}.
\end{equation}
A tangent vector $v\in T_{x(z)}\M$ is represented in this frame by
\begin{equation}
\label{eq:pullback-tangent-coordinates}
a=(a^1,\ldots,a^m),
\qquad
v=\sum_{i=1}^m a^ie_i=U(z)a.
\end{equation}
We also write the Gram matrix
\begin{equation}
\label{eq:pullback-gram-matrix}
G(z):=U(z)^TU(z).
\end{equation}
For $v=U(z)a$ and $w=U(z)c$, we have
\[
g_{x(z)}\big(U(z)a,U(z)c\big)=a^Tc,\qquad
h_{x(z)}\big(U(z)a,U(z)c\big)=a^TG(z)c.
\]
Since $\psi$ is a diffeomorphism and $B$ has full column rank, $G(z)$ is positive definite.

\subsubsection{RN/IRN Gradient Fields}\label{subsubsec:rn-irn-gradient-fields}
RN uses the Riemannian gradient field $X_{\mathrm{RN}}(x)=\nabla_{\M}f(x)$, while IRN uses the projected Euclidean gradient field $X_{\mathrm{IRN}}(x)=P_x\nabla_{\R^n}f(x)$.
Let $q(z)$ and $\xi(z)$ be the coefficients of $X_{\mathrm{RN}}$ and $X_{\mathrm{IRN}}$ with respect to the pullback frame $U(z)$ in \eqref{eq:pullback-tangent-frame}, using the coordinate representation \eqref{eq:pullback-tangent-coordinates}.
The Euclidean gradient of $f$ is 

\begin{equation}
\label{eq:inverse-euclidean-gradient}
\nabla_{\R^n}f(x)=A^T(Ax-b).
\end{equation}
With $x(z)$ and $G(z)$ from \eqref{eq:pullback-parametrization} and \eqref{eq:pullback-gram-matrix}, the coefficient maps and fields are
\begin{align}
\label{X_RN}
q(z)&=U(z)^TA^T\big(Ax(z)-b\big),
&X_{\mathrm{RN}}(x(z))&=U(z)q(z),\\
\label{X_IRN}
\xi(z)&=G(z)^{-1}q(z),
&X_{\mathrm{IRN}}(x(z))&=U(z)\xi(z).
\end{align}
The associated field norms are
\begin{equation}\label{eq:rn-irn-field-norms}
\|X_{\mathrm{RN}}(x(z))\|_g=\|q(z)\|_2,
\qquad
\|X_{\mathrm{IRN}}(x(z))\|_2
=
\|U(z)\xi(z)\|_2
=
\sqrt{\xi(z)^TG(z)\xi(z)}.
\end{equation}

\subsubsection{Newton Directions and Updates}
At $x(z)$, write a tangent step as $v=U(z)a$, as in
\eqref{eq:pullback-tangent-coordinates}. The $g$-geodesic with this initial
velocity is $\gamma_a(s)=x(z+sa)$, with $\gamma_a'(0)=U(z)a$.
Its change in ambient speed determines the correction
$c_z(a):=c_{x(z)}(U(z)a)$, which by
Proposition~\ref{prop:iso_connection_for_pullback} is
\begin{equation}
\label{eq:cz-coordinate}
c_z(a)
=
\frac{
\left\langle
\gamma_a''(0),
U(z)a
\right\rangle_2
}{
\|U(z)a\|_2^2
},
\qquad a\neq0,
\end{equation}
with $c_z(0):=0$.

Since the pullback frame \eqref{eq:pullback-tangent-frame} is parallel for
the Levi-Civita connection, covariant differentiation reduces to
differentiation of the coefficient maps. Writing $J_q(z):=Dq(z)$ and
$J_\xi(z):=D\xi(z)$, the RN and IRN direction coefficients satisfy
\begin{align}
\label{eq:RN-coordinate-equation}
J_q(z)a_{\mathrm{RN}}&=-q(z),\\
\label{eq:IRN_newton_equation}
J_\xi(z)a_{\mathrm{IRN}}+c_z(a_{\mathrm{IRN}})\xi(z)&=-\xi(z).
\end{align}
These are the coordinate forms of the RN equation
\eqref{eq:background-riemannian-newton} and the iso-Newton equation
\eqref{eq:background-iso-newton}, respectively.

Once the directions are computed, the exponential and iso-exponential
maps give the coordinate updates
\begin{align}
\label{eq:RN-z-update}
z_{k+1}&=z_k+a_{\mathrm{RN}},\\
\label{eq:IRN-z-update}
z_{k+1}&=z_k+\lambda_{z_k}(a_{\mathrm{IRN}})a_{\mathrm{IRN}},
\end{align}
respectively. For $a\ne0$, the scale $\lambda_z(a)\geq0$ is determined by
matching the travelled Euclidean arclength to the initial tangent length:
\begin{equation}
\label{eq:iso-exp-coordinate-scaling}
\int_0^{\lambda_z(a)}
\|U(z+sa)a\|_2\,ds
=
\|U(z)a\|_2.
\end{equation}

These formulas express both methods in the same coordinates: IRN uses the
projected-gradient coefficients together with the speed correction and
arclength rescaling. We next examine their effect on the one-dimensional
iteration and its local error.

\subsection{One-dimensional Pullback Geometry Comparison}\label{subsec:one-dimensional-comparison}

In one dimension, RN is Newton's method in the latent coordinate \(z\),
whereas IRN applies Newton's method to the derivative of the objective
expressed in Euclidean arclength \(\rho\)
(Proposition~\ref{prop:one-dimensional-rn-irn-newton}). With these coordinate
interpretations, we can compare their local quadratic errors and identify
when the ambient-speed correction reduces the leading error.

We begin by specializing the inverse-problem setup in
Subsubsection~\ref{subsubsec:inverse-problems} to \(m=1\), so that
\(\mathcal M\) is the immersed curve
\[
x(z)=\psi(y_0+Bz),
\qquad
U(z)=x'(z),
\qquad
z\in I\subset\R,
\]
where \(B\in\R^n\) is a unit latent vector. For the coordinate objective
\(f(z):=f(x(z))=\frac12\|Ax(z)-b\|_2^2\), the one-dimensional quantities are
\begin{equation}
\label{eq:one-dimensional-S}
\csname ltx@label\endcsname{eq:one-dimensional-f-F}
\begin{aligned}
G(z)=S(z)&:=\|x'(z)\|_2^2>0,\qquad F(z):=f'(z),\\
q(z)&=F(z),\qquad \xi(z)=\frac{F(z)}{S(z)}.
\end{aligned}
\end{equation}
Since $S(z)>0$, $q$ and $\xi$ have the same zeros.

\subsubsection{One-dimensional interpretation}\label{subsec:one-dim-interpretation}
Euclidean arclength supplies the fixed reference geometry in this
one-dimensional setting. The following proposition shows that, for a
fixed curve and objective, IRN produces the same iterates from the same
initial point independently of the parametrization.

\begin{proposition}[One-dimensional interpretation of RN and IRN]
\label{prop:one-dimensional-rn-irn-newton}
Assume that \(x\) is an immersion on an open interval \(I\subset \mathbb{R}\) containing \(z_*\), so that \(S(z)>0\) on \(I\). Let \(F(z)=f'(z)\), where
\[
f(z)=\frac12\|Ax(z)-b\|_2^2.
\]
Then the following hold.
\begin{enumerate}
\item RN in \(z\)-coordinates is standard Newton's method applied to \(F(z)=0\), with update
\begin{equation}
\label{eq:one-dimensional-rn-update}
\csname ltx@label\endcsname{eq:rn-iteration}
z^{\mathrm{RN}}
=
z-\frac{F(z)}{F'(z)},
\end{equation}
whenever \(F'(z_k)\neq0\) and \(z_k-F(z_k)/F'(z_k)\in I\).

\item Define the Euclidean arclength coordinate
\begin{equation}
\label{eq:rho-arclength-coordinate}
\rho(z) := \int_{z_*}^{z}\sqrt{S(t)}\,dt,
\end{equation}
and, writing the objective in this coordinate, set
\begin{equation}
\label{eq:Y-arclength-field}
Y(\rho(z)) := \frac{df}{d\rho} = \frac{f'(z)}{\rho'(z)} = \frac{F(z)}{\sqrt{S(z)}}.
\end{equation}
IRN is standard Newton's method applied to \(Y(\rho)=0\). More precisely, whenever
\[
F'(z_k)-\frac12F(z_k)\frac{S'(z_k)}{S(z_k)}
\neq0
\]
and \(\rho_k-Y(\rho_k)/Y'(\rho_k)\in\rho(I)\), the IRN update is well defined and can be written as
\[
\rho_{k+1}
=
\rho_k-\frac{Y(\rho_k)}{Y'(\rho_k)},
\qquad \rho_k=\rho(z_k).
\]
\end{enumerate}
\end{proposition}

\begin{example}[Nonlinearly Parametrized Straight Line]
\label{ex:nonlinear_line}
Let $p,w\in\R^n$ with $\|w\|_2=1$, and let $\phi:I\to\R$ be smooth
with $\phi'(z)>0$. Consider
\[
x(z)=p+\phi(z)w,
\]
and assume $Aw\ne0$ and $F(z_*)=0$ for some $z_*\in I$.
The Euclidean arclength coordinate is $\rho(z)=\phi(z)-\phi(z_*)$.
Stationarity at $z_*$ gives
\[
f(z)=f(z_*)+\frac12\|Aw\|_2^2\rho(z)^2,
\qquad
Y(\rho)=\|Aw\|_2^2\rho.
\]
Thus IRN reaches $z_*$ in one step from any initial point in $I$,
while RN in the nonlinear coordinate $z$ need not do so.
\end{example}

\subsubsection{Quadratic error}
We now compare the local quadratic errors of RN and IRN.
Proposition~\ref{prop:quadratic-error-comparison} identifies when the
ambient-speed correction reduces the leading error by cancelling part
of the RN coefficient.
For the comparison below, write
\[
\epsilon=z-z_*.
\]

\begin{proposition}[Quadratic error comparison, $\dim\M=1$]
\label{prop:quadratic-error-comparison}
Assume that \(F(z_*)=0\), \(F'(z_*)\neq0\), and \(S(z_*)>0\). Then the RN
error satisfies
\begin{equation}
\label{eq:rn-quadratic-error}
z^{\mathrm{RN}}-z_*
=
\frac{F''(z_*)}{2F'(z_*)}\epsilon^2
+
O(\epsilon^3)
=
C_{\mathrm{RN}}\epsilon^2+O(\epsilon^3).
\end{equation}
The IRN error satisfies
\begin{equation}
\label{eq:irn-quadratic-error}
z^{\mathrm{IRN}}-z_*
=
\left(
\frac{F''(z_*)}{2F'(z_*)}
-
\frac{3S'(z_*)}{4S(z_*)}
\right)\epsilon^2
+
O(\epsilon^3)
=
C_{\mathrm{IRN}}\epsilon^2+O(\epsilon^3).
\end{equation}
Consequently, IRN has a smaller local quadratic error constant than RN
whenever
\[
\left|
\frac{F''(z_*)}{2F'(z_*)}
-
\frac{3S'(z_*)}{4S(z_*)}
\right|
<
\left|
\frac{F''(z_*)}{2F'(z_*)}
\right|.
\]
\end{proposition}
\begin{proof}
Taylor expanding \(F\) around \(z_*\) with \(\epsilon=z-z_*\) gives the error comparison. 
\end{proof}
For the straight line in Example~\ref{ex:nonlinear_line}, the coefficients
reduce to
\[
C_{\mathrm{RN}}=\frac32\frac{\phi''(z_*)}{\phi'(z_*)},
\qquad C_{\mathrm{IRN}}=0.
\]
For instance, $\phi(z)=e^{5z}$ gives $C_{\mathrm{RN}}=15/2$.

\noindent\textbf{Geometric interpretation.}
To interpret the coefficients for a general curve, suppose that the
ambient least-squares gradient also vanishes at $z_*$, so
$A^T(Ax(z_*)-b)=0$.
Define $T(z)=\|Ax'(z)\|_2^2$ and the unit tangent
$u(z)=x'(z)/\|x'(z)\|_2$. The error coefficients separate as
\[
C_{\mathrm{RN}}=\frac34(\log S)'(z_*)+C_{\mathrm{IRN}},
\qquad
C_{\mathrm{IRN}}=\frac34(\log(T/S))'(z_*)
=\frac34(\log\|Au(z)\|_2^2)'(z_*).
\]
Thus $C_{\mathrm{RN}}$ contains variation in tangent length and in how
$A$ stretches the unit tangent, while $C_{\mathrm{IRN}}$ singles out the
second effect. The IRN coefficient is small when the ambient-speed
correction nearly cancels $C_{\mathrm{RN}}$. The correction can also
increase the coefficient magnitude, as we will illustrate in the negative
Banana case in Case Study A of Section~\ref{sec:numerical-experiments}.

In particular, suppose $A^TAu(z_*)=\lambda u(z_*)$.
Since $\langle u'(z_*),u(z_*)\rangle=0$, the derivative of
$\|Au(z)\|_2^2$ vanishes at $z_*$. Hence $C_{\mathrm{IRN}}=0$, while
$C_{\mathrm{RN}}=\frac34(\log S)'(z_*)$.
This cancellation can occur on a curved manifold, for instance when
$A^TA=cI$ with $c>0$, in which case the condition holds for every
tangent direction.

\subsection{Higher-dimensional analysis}\label{subsec:higher-dimensional-analysis}
We examine three ways in which the one-dimensional analysis extends to higher
dimensions. The first example has an objective that is quadratic in
iso-distance. The second transfers the arclength interpretation to an
invariant line. We then derive a local expansion that permits
direction-dependent comparisons of RN and IRN errors.

\subsubsection{Example: objective well represented in arclength distance}\label{subsubsec:enneper-example}
For $z=(u,v)$ and $r=\|z\|_2<1$, consider Enneper's surface
\[
x(u,v)=\left(u-\frac{u^3}{3}+uv^2,\;
v-\frac{v^3}{3}+u^2v,\;u^2-v^2\right).
\]
Take $g=I_2$ in the $(u,v)$ coordinates and $A=\diag(1,1,2/\sqrt3)$. The Gram matrix is $G=(1+r^2)^2I$, and the radial $g$-geodesic has iso-distance $d^{\iso}(x(0),x(z))=r+r^3/3$. Thus
\[
f(z)=\frac12\|Ax(z)\|_2^2
=\frac12(r+r^3/3)^2
=\frac12\bigl[d^{\iso}(x(0),x(z))\bigr]^2.
\]
Both Newton directions are radial. Along each radial geodesic, the
objective is quadratic in Euclidean arclength, so its arclength derivative
is linear.
\begin{proposition}\label{prop:enneper-one-step}
    In this example, IRN reaches the origin in one step starting from any point of the disk, while RN leaves a nonzero error for any non-zero initialization.
\end{proposition}

\subsubsection{Example: Parametrization on an invariant line}\label{subsubsec:common-line-example}
The mechanism in Example~\ref{ex:nonlinear_line} generalizes to higher dimensions when Newton iterates enter the same straight line in ambient space after finitely many steps and remain on it. Once the iterations are trapped on such a line, IRN ignores its parametrization.

For $R>0$, consider the quadratic objective
\[
f(x)=\frac12\bigl[(x_1+x_2)^2+x_2^2+2x_3^2+x_4^2\bigr],
\]
with unique minimizer $x_R(0,0)=0$ on the manifold parametrized in the latent plane by
\[
x_R(u,v)=\bigl(\sinh u,\,R(1-\cos v),\,R\sin v,\,v\bigr),
\qquad (u,v)\in\R^2.
\]
Initialize both methods at $z_0=(u_0,\pi)$, where $u_0=-\operatorname{arsinh}(2R)$.
Their first endpoints coincide at
\[
z_1^{\mathrm{RN}}=z_1^{\mathrm{IRN}}=(u_0,0).
\]
The line $v=0$ is invariant under both methods along the subsequent
trajectory. In ambient coordinates, this is the nonlinearly parametrized
line $x_R(u,0)=(\sinh u,0,0,0)$. On this line, the restricted objective is
$f=\rho^2/2$ in Euclidean arclength $\rho=\sinh u$. The respective updates are
\begin{equation}
\label{eq:common-line-newton-updates}
u_{\mathrm{RN}}^+=u-\frac12\tanh(2u),
\qquad u_{\mathrm{IRN}}^+=0.
\end{equation}
Thus IRN reaches the minimizer in two steps, while RN retains a nonzero error after each iteration.
Moreover, for fixed $\tau>0$, the number of RN refinements required to attain $|\sinh u|\leq\tau$ is unbounded as $R\to\infty$, while IRN always needs one refinement.

\subsubsection{Local Error Analysis}
In higher dimensions, the leading error is a vector-valued term homogeneous
of degree two, so the comparison can depend on the direction of approach.
We extend the local expansion in Proposition~\ref{prop:quadratic-error-comparison}.
\begin{proposition}[Higher-dimensional local error expansion]
\label{prop:higher-dimensional-local-error}
In the pullback setup above, assume that $x$ is a $C^4$ immersion near $z_*$, that $q(z_*)=0$, and that $Dq(z_*)$ is invertible. For $e=z-z_*$, the RN and IRN updates satisfy
\begin{align}
\label{eq:RN-higher-dimensional-error}
z^{\mathrm{RN}}-z_*
&=\mathcal R(e)+O(\|e\|_2^3),\\
\label{eq:IRN-higher-dimensional-error}
z^{\mathrm{IRN}}-z_*
&=\mathcal I(e)+O(\|e\|_2^3),
\end{align}
where the IRN update includes the iso-exponential and
\begin{align}
\label{eq:RN-higher-dimensional-coefficient}
\mathcal R(e)&=\frac12\bigl(Dq(z_*)\bigr)^{-1}
\bigl(D^2q(z_*)[e,e]\bigr),\\
\label{eq:IRN-higher-dimensional-coefficient}
\mathcal I(e)&=\mathcal R(e)-\bigl(Dq(z_*)\bigr)^{-1}DG_*[e]G_*^{-1}
\bigl(Dq(z_*)[e]\bigr)+\frac12c_*(e)e.
\end{align}
Here $G_*=G(z_*)$, $DG_*[e]:=DG(z_*)[e]$, and $c_*(e)=c_{z_*}(e)$. 
The maps $\mathcal R$ and $\mathcal I$ are homogeneous of degree two.
\end{proposition}

The expansion is most informative along a fixed direction $v$.
For starts $z_*+tv$, a strict inequality between
$\|U(z_*)\mathcal R(v)\|_2$ and $\|U(z_*)\mathcal I(v)\|_2$
determines which method has the smaller one-step $\ell^2$ error
for all sufficiently small $t>0$.
The ordering may depend on $v$, and equality of these leading
norms leaves the comparison to higher-order terms.

\section{Numerical Experiments}\label{sec:numerical-experiments}

We apply RN and IRN to inverse problems on pullback submanifolds.
We compare their performance across three numerical experiments, centering around three questions:
\begin{enumerate}[label=(\Roman*),ref={(\Roman*)},widest=III]
    \item\label{itm:experiment-question-one-step} \textbf{One-step error.} When does IRN give a smaller one-step error
    than RN on a curve?
    \item\label{itm:experiment-question-initialization-map} \textbf{Initialization and choice of pullback map.} How does the comparison
    change when we initialize farther from the target or use a different
    pullback map for the same curve?
    \item\label{itm:experiment-question-refinement} \textbf{Refinement after descent.} After initial IRD, does switching to IRN help reach
    tighter stationarity and at what rate?
\end{enumerate}

We will address questions~\ref{itm:experiment-question-one-step} and~\ref{itm:experiment-question-initialization-map}
on the Banana and River pullback geometries (Section~\ref{subsec:synthetic-data})
and question~\ref{itm:experiment-question-refinement} in the MNIST denoising experiment (Section~\ref{sec:mnist-denoising}).

\subsection{Synthetic Data}\label{subsec:synthetic-data}

In the following case studies, we illustrate two principles:
\begin{enumerate}
    \item \textbf{Local coefficient comparison.} We compare local one-step
    coordinate errors using $|C_{\mathrm{RN}}|$ and $|C_{\mathrm{IRN}}|$
    from Proposition~\ref{prop:quadratic-error-comparison}.
    \item \textbf{Parametrization invariance.} For a fixed objective on a
    pullback curve, Proposition~\ref{prop:one-dimensional-rn-irn-newton}
    implies that reparametrization preserves the set of starting points
    from which exact IRN converges to a given stationary point, and hence
    the maximum convergence radius about that point in Euclidean arclength.
\end{enumerate}

 \vspace{1pt}
 \textbf{Setup.} Using the one dimensional case of coordinate representation in Subsection~\ref{subsec:pullback-newton-updates}, both synthetic case studies below use
\[
x(z)=\psi(Bz),\qquad
\M=\{x(z):z\in\mathbb R\},\qquad \psi=\varphi^{-1},
\]
where $B\in\mathbb R^2$ is a unit latent direction and $A\in\mathbb R^{2\times2}$ is the observation matrix.
The parameter $z_\star$ denotes the designated target, corresponding to the point $x(z_\star)\in \M$.
Unless otherwise specified, we set $B=e_2=(0,1)^T$ and $b=Ax(z_\star)$, and consider
\begin{equation}\label{eq:synthetic-inverse-problem}
\min_{z\in\mathbb R} f(z),\qquad
f(z)=\frac12\|Ax(z)-b\|_2^2,\qquad F(z)=f'(z).
\end{equation}
Thus $f(z_\star)=0$.
We compute the Newton updates using \eqref{eq:RN-coordinate-equation}--\eqref{eq:IRN-z-update}.

\subsubsection{Case Study A: Banana Diffeomorphism}
The Banana studies address question~\ref{itm:experiment-question-one-step}
and the distant-initialization part of question~\ref{itm:experiment-question-initialization-map}.
On the same Banana curve, we vary the observation operator $A$ to compare one-step errors near the target.
The choice $A =I_2$ and $A = \diag(0,1)$ favor different methods. 
We also compare the first updates from large positive starts.

\textbf{Setup.} The Banana diffeomorphism \(\varphi:\mathbb{R}^2_x\to\mathbb{R}^2_y\) with bending strength \(a\in\mathbb{R}\) is defined by a quadratic shift in the first component,
\begin{equation}
\label{eq:banana-diffeomorphism}
\varphi(x_1,x_2)
=
(x_1-a x_2^2,x_2).
\end{equation}
Its inverse is
\begin{equation}
\label{eq:banana-inverse}
\psi(y_1,y_2)
=
(y_1+a y_2^2,y_2).
\end{equation}
For the study below, we use the vertical latent line \(y=(0,z)\).
The corresponding pullback curve and squared ambient speed are
\begin{equation}
\label{eq:banana-vertical-x-S}
x(z)=\psi(0,z)=(az^2,z),
\qquad
S(z)=\|x'(z)\|_2^2=1+4a^2z^2.
\end{equation}

The choice of observation operator determines which method has the smaller
local error. We first compare the two local cases, then examine the first
update from large positive starts.

\begin{proposition}[Local comparison in the Banana geometry]
\label{prop:banana-local-comparison}
For the curve \(x(z)=(az^2,z)\), the quadratic error coefficients in
Proposition~\ref{prop:quadratic-error-comparison} satisfy the following.
\begin{enumerate}
\item \textbf{Positive case, \(A=I_2\).} The IRN correction cancels the
quadratic term, giving a local one-step error of \(O(|z-z_\star|^3)\).
The coefficients are
\[
C_{\mathrm{RN}}=\frac{6a^2z_\star}{1+4a^2z_\star^2},
\qquad C_{\mathrm{IRN}}=0.
\]
\item \textbf{Negative case, \(A=\operatorname{diag}(0,1)\).} RN reaches
\(z_\star\) in one step, while IRN has a nonzero quadratic error term
whenever \(az_\star\ne0\). The coefficients are
\[
C_{\mathrm{RN}}=0,\qquad
C_{\mathrm{IRN}}=-\frac{6a^2z_\star}{1+4a^2z_\star^2}.
\]
\end{enumerate}
\end{proposition}

\begin{proposition}[First update from distant starts]
\label{prop:banana-distant-start-comparison}
Assume \(A=I_2\), \(a>0\), and \(z_\star>0\). As \(z_0\to+\infty\), the
updates satisfy
\[
z_1^{\mathrm{RN}}\sim \frac23 z_0,\qquad
z_1^{\mathrm{IRN}}=O\!\left(\sqrt{\log z_0}\right).
\]
Thus a single IRN update brings a large positive initialization much
closer to the target than a single RN update.
\end{proposition}

\begin{figure}[!htbp]
    \centering
    \begin{subfigure}[t]{0.44\linewidth}
        \centering        \includegraphics[width=\linewidth]{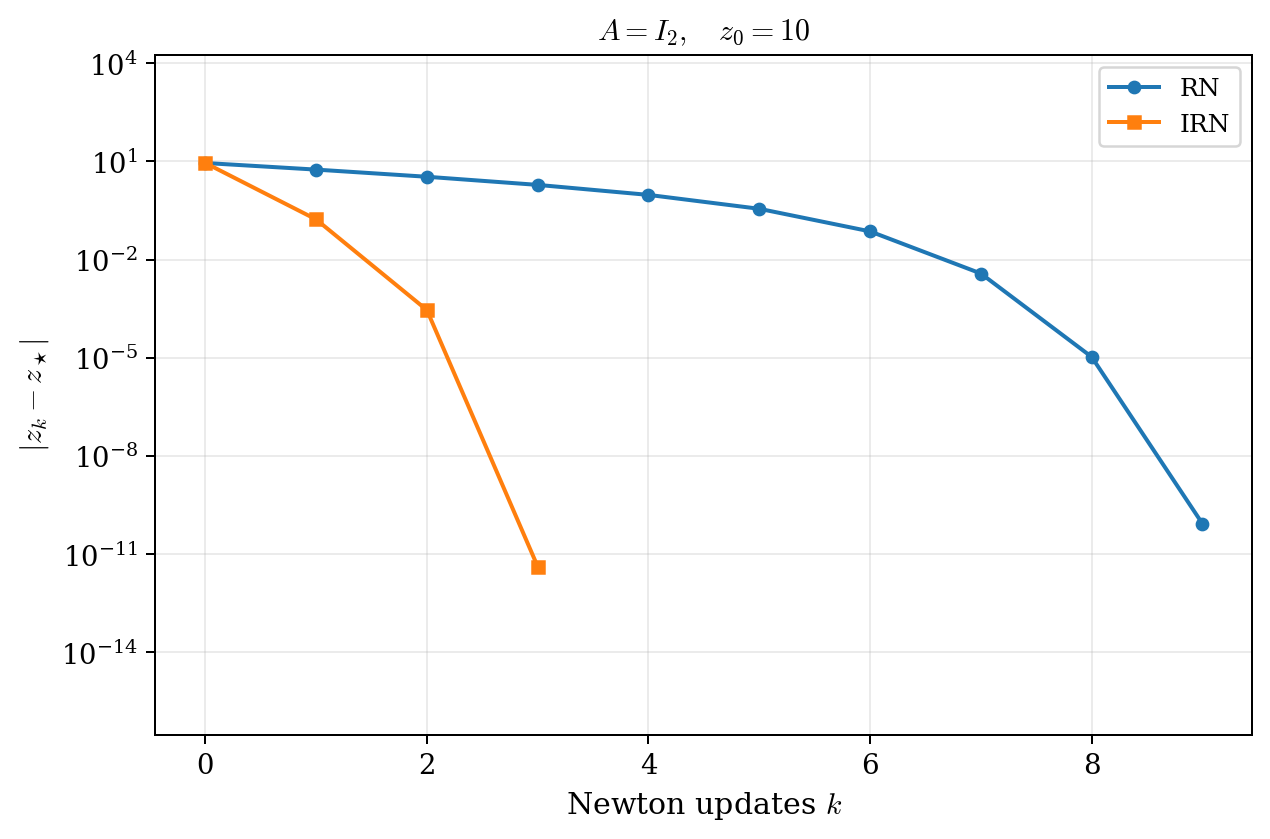}
        \caption{$z_0=10$}
    \end{subfigure}\hfill
    \begin{subfigure}[t]{0.44\linewidth}
        \centering
        \includegraphics[width=\linewidth]{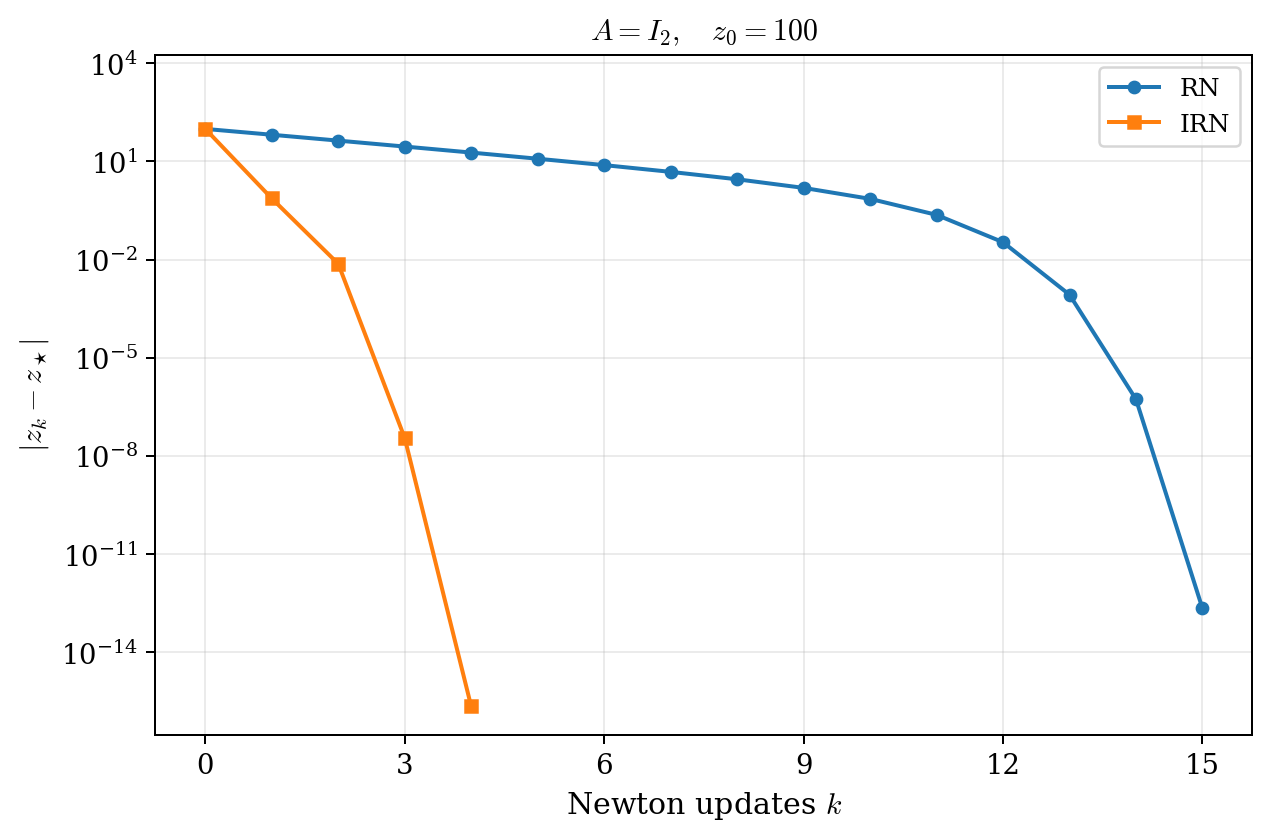}
        \caption{$z_0=100$}
    \end{subfigure}

    \medskip
    \begin{subfigure}[t]{0.44\linewidth}
        \centering
        \includegraphics[width=\linewidth]{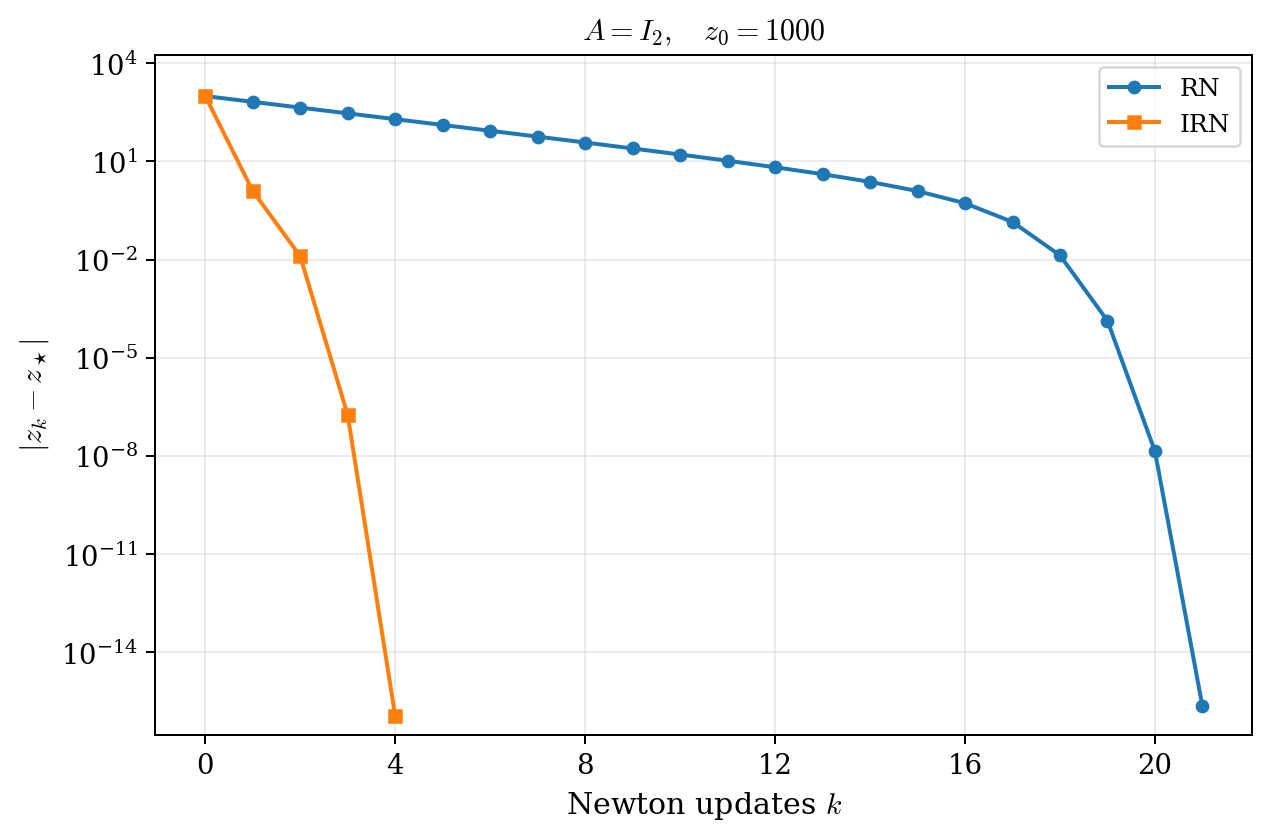}
        \caption{$z_0=10^3$}
    \end{subfigure}\hfill
    \begin{subfigure}[t]{0.44\linewidth}
        \centering
        \includegraphics[width=\linewidth]{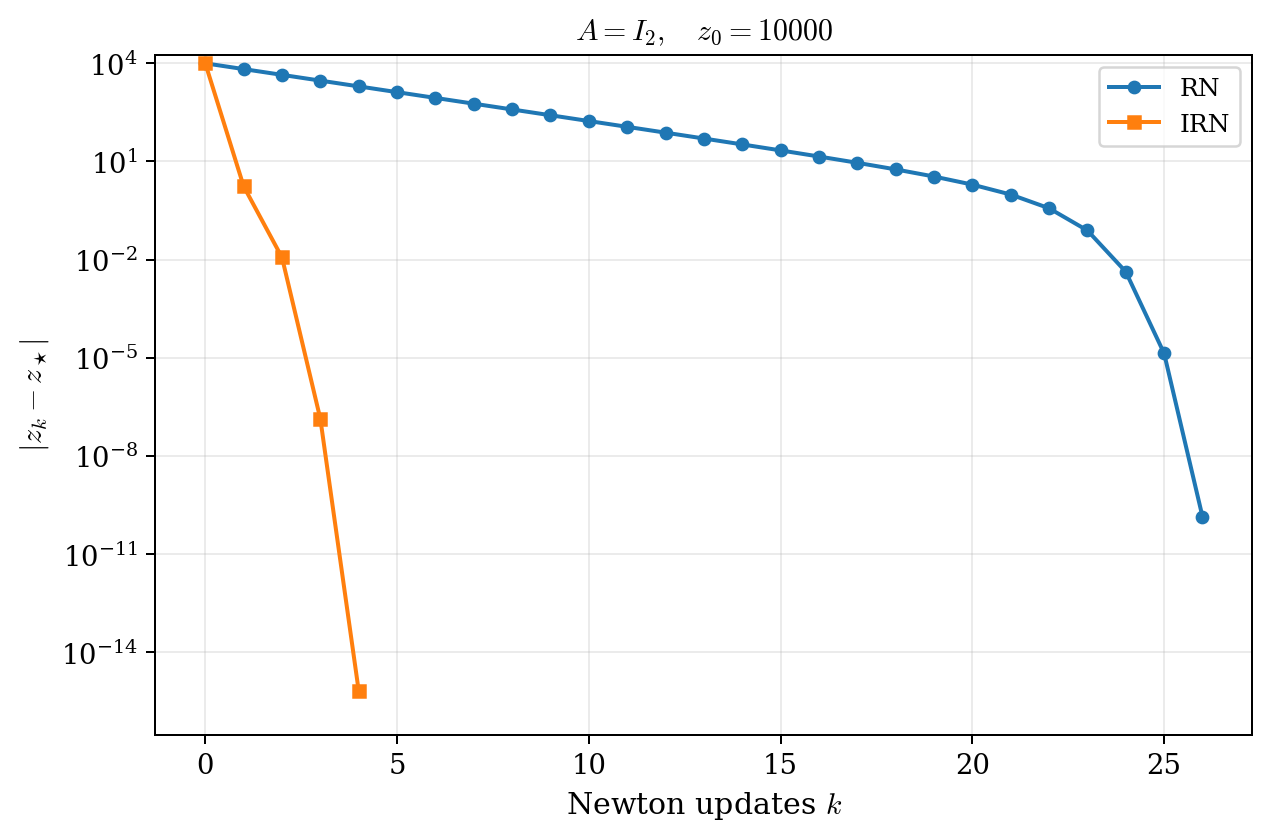}
        \caption{$z_0=10^4$}
        \label{subfig:banana-positive-target-large}
    \end{subfigure}
    \caption{Target-error convergence in the Banana geometry for $A=I_2$. Both curves show the coordinate target error \(|z_k-z_*|\).}
    \label{fig:banana-positive-target-error}
\end{figure}

\begin{figure}[!htbp]
    \centering
    \begin{subfigure}[t]{0.44\linewidth}
        \centering
        \includegraphics[width=\linewidth]{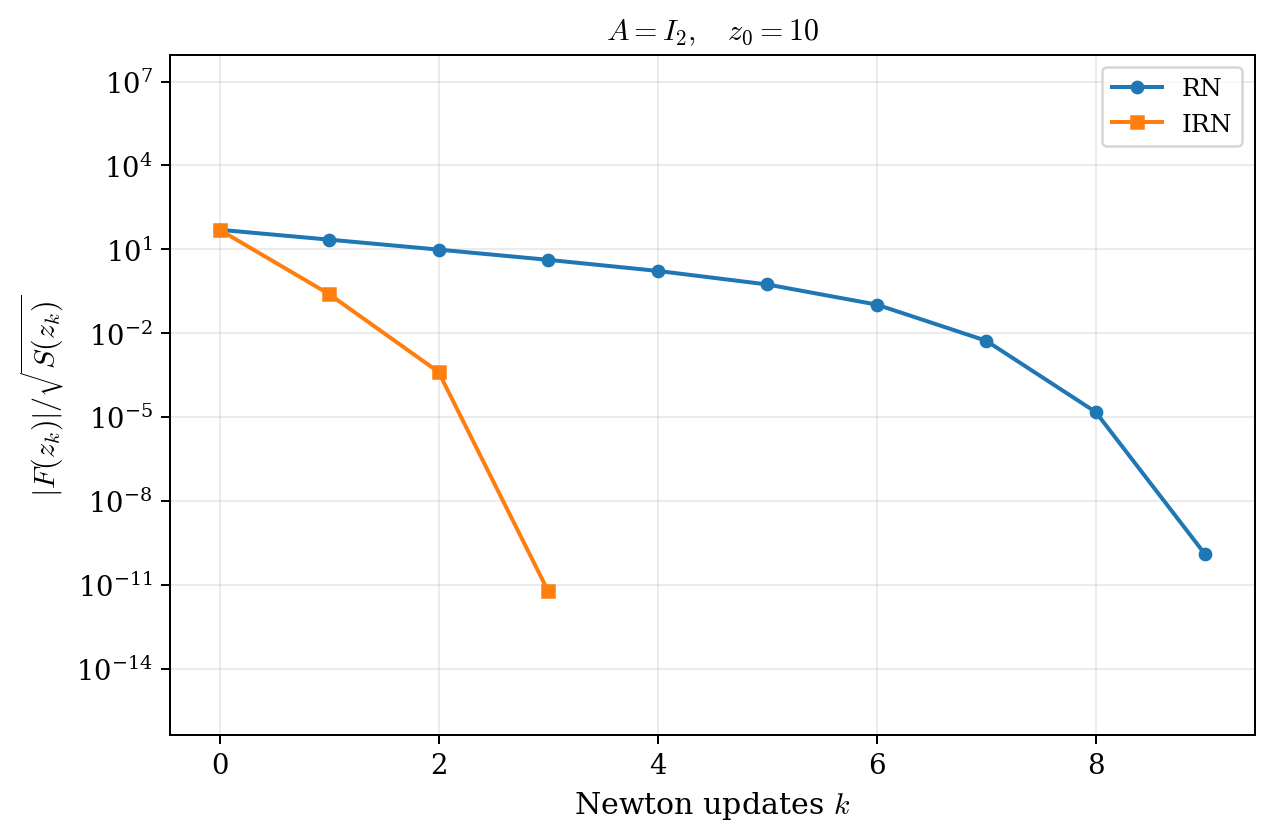}
        \caption{$z_0=10$}
    \end{subfigure}\hfill
    \begin{subfigure}[t]{0.44\linewidth}
        \centering
        \includegraphics[width=\linewidth]{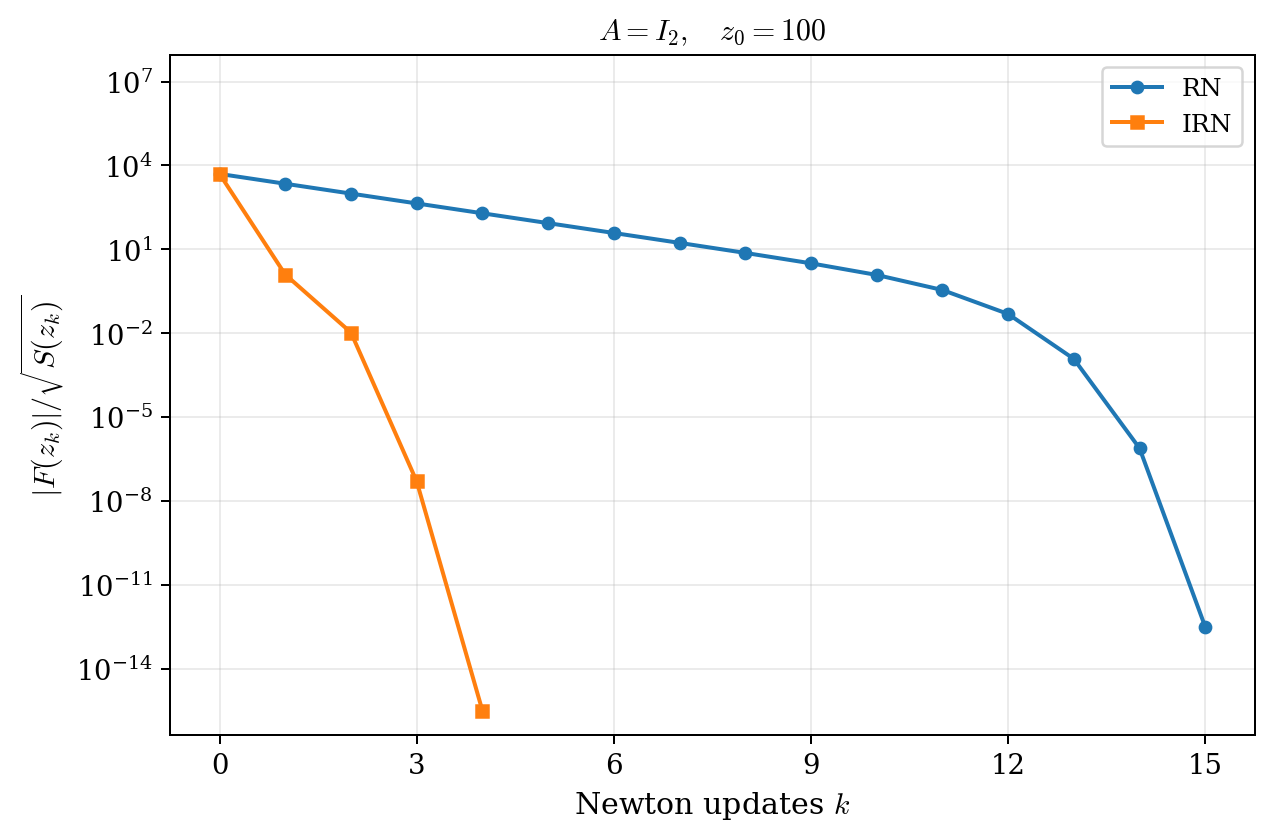}
        \caption{$z_0=100$}
    \end{subfigure}

    \medskip
    \begin{subfigure}[t]{0.44\linewidth}
        \centering
        \includegraphics[width=\linewidth]{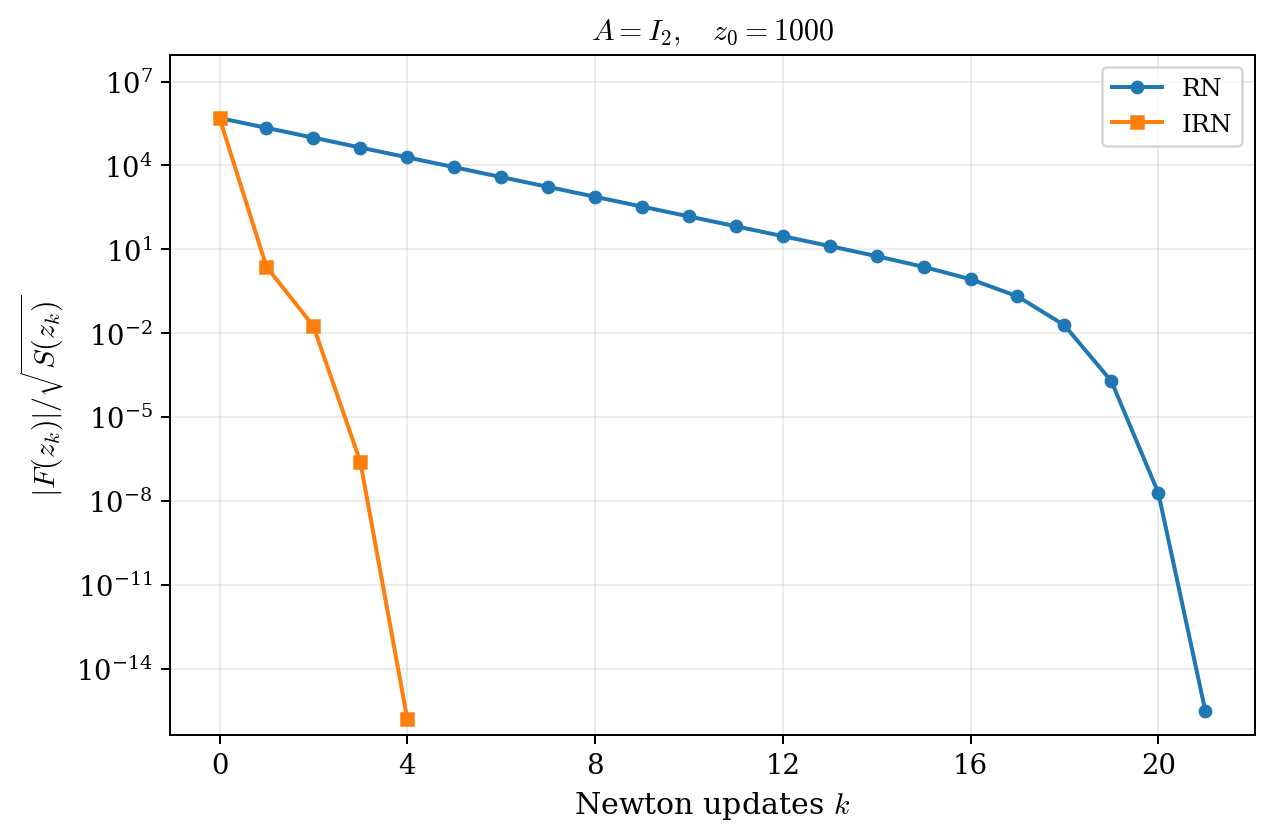}
        \caption{$z_0=10^3$}
    \end{subfigure}\hfill
    \begin{subfigure}[t]{0.44\linewidth}
        \centering
        \includegraphics[width=\linewidth]{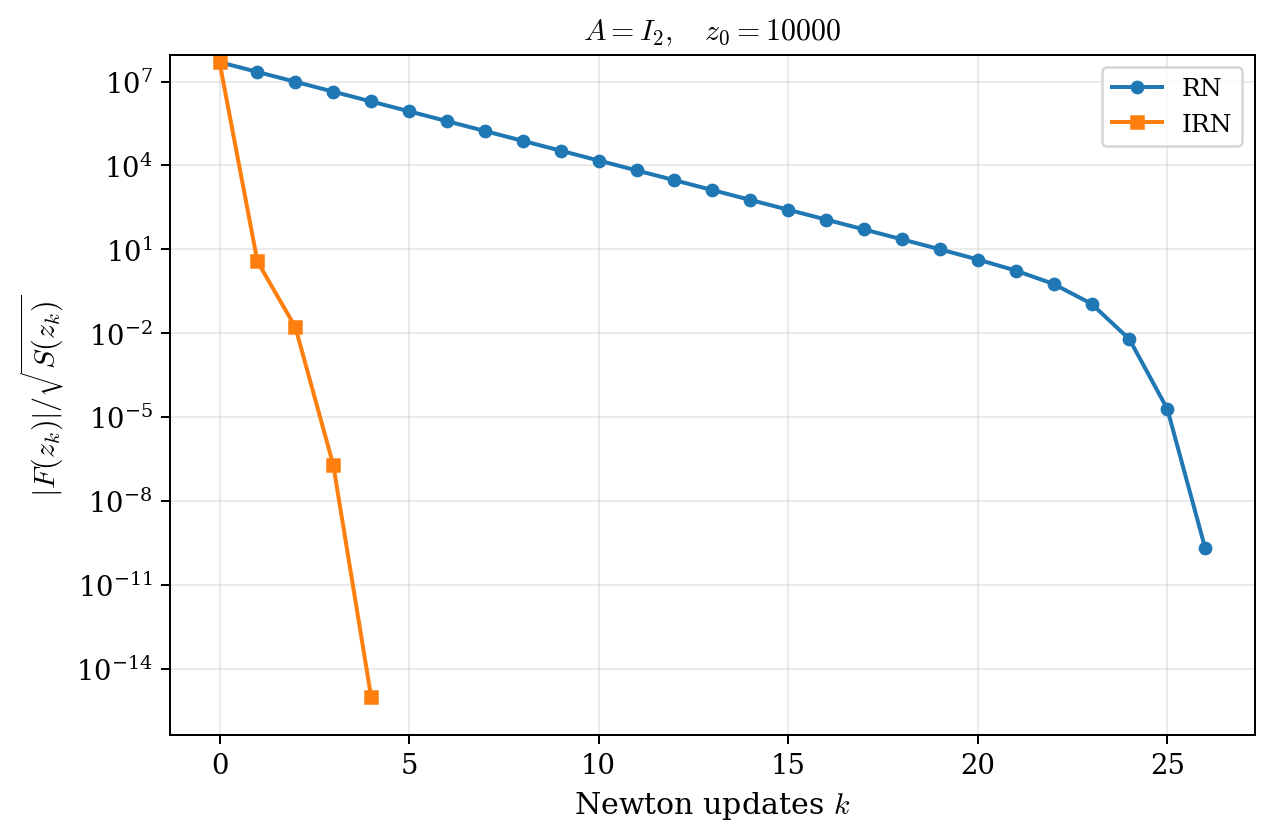}
        \caption{$z_0=10^4$}
    \end{subfigure}
    \caption{Projected Euclidean gradient norm \(|F(z_k)|/\sqrt{S(z_k)}\) along both RN and IRN trajectories in the Banana geometry for $A=I_2$.}
    \label{fig:banana-positive-field-norm}
\end{figure}

\begin{figure}[!htbp]
    \centering
    \begin{subfigure}[t]{0.44\linewidth}
        \centering
        \includegraphics[width=\linewidth]{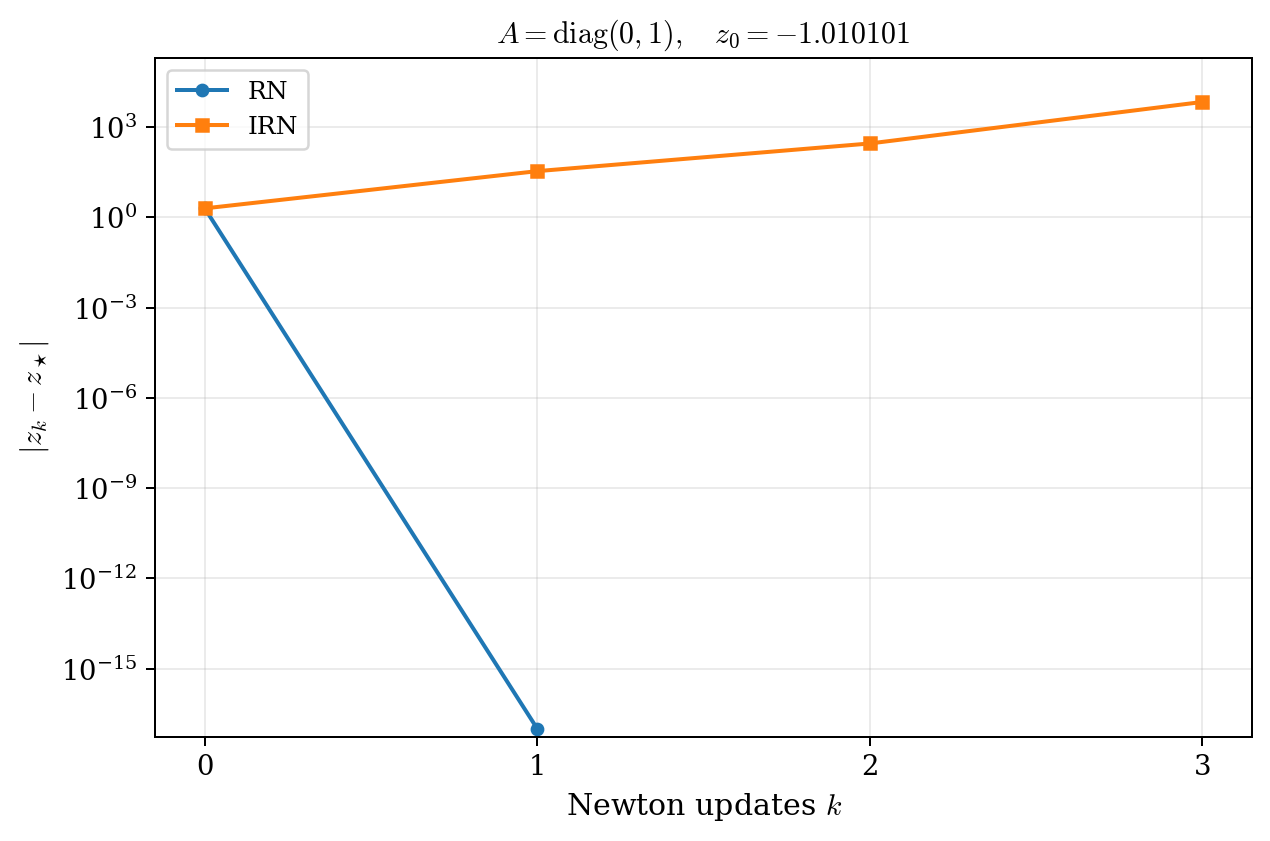}
        \caption{$z_0=-1.010101$}
    \end{subfigure}\hfill
    \begin{subfigure}[t]{0.44\linewidth}
        \centering
        \includegraphics[width=\linewidth]{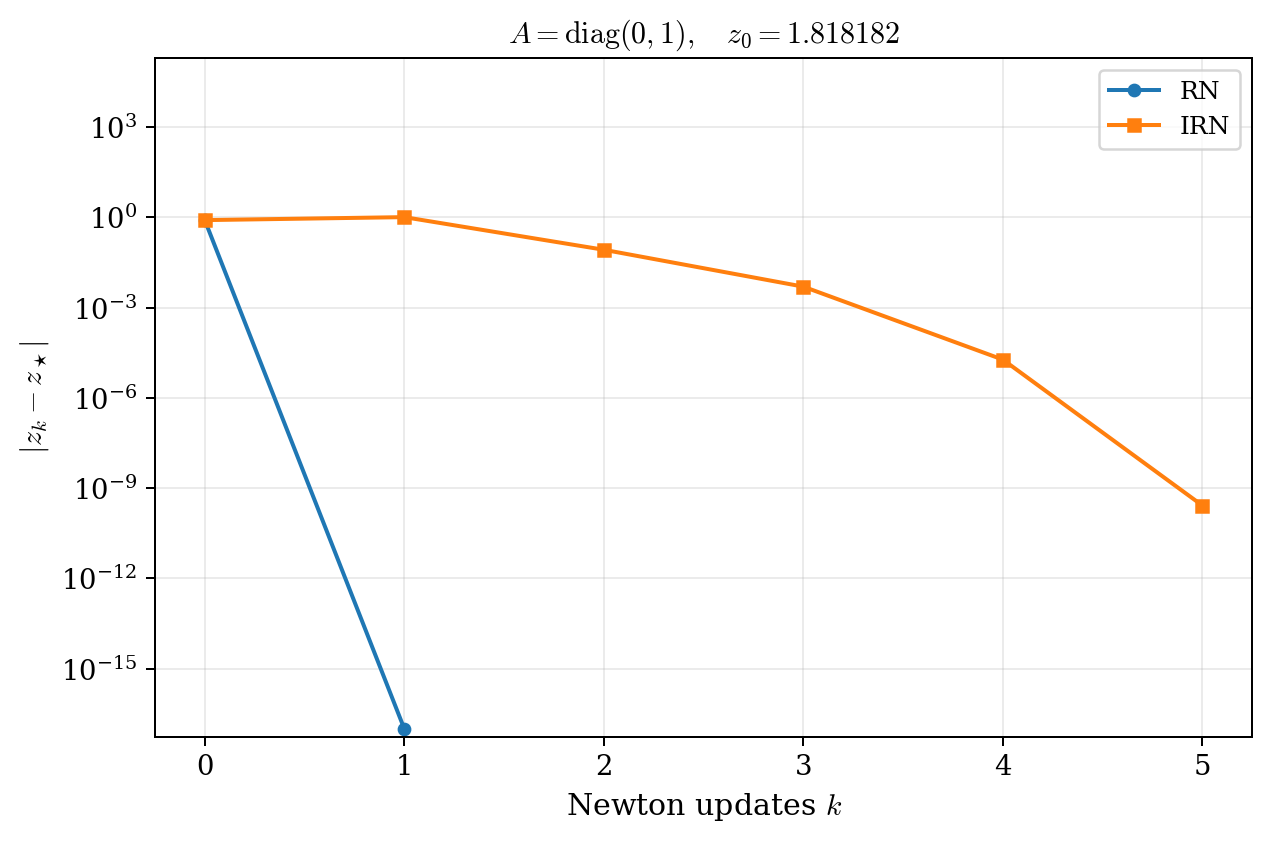}
        \caption{$z_0=1.818182$}
    \end{subfigure}

    \medskip
    \begin{subfigure}[t]{0.44\linewidth}
        \centering
        \includegraphics[width=\linewidth]{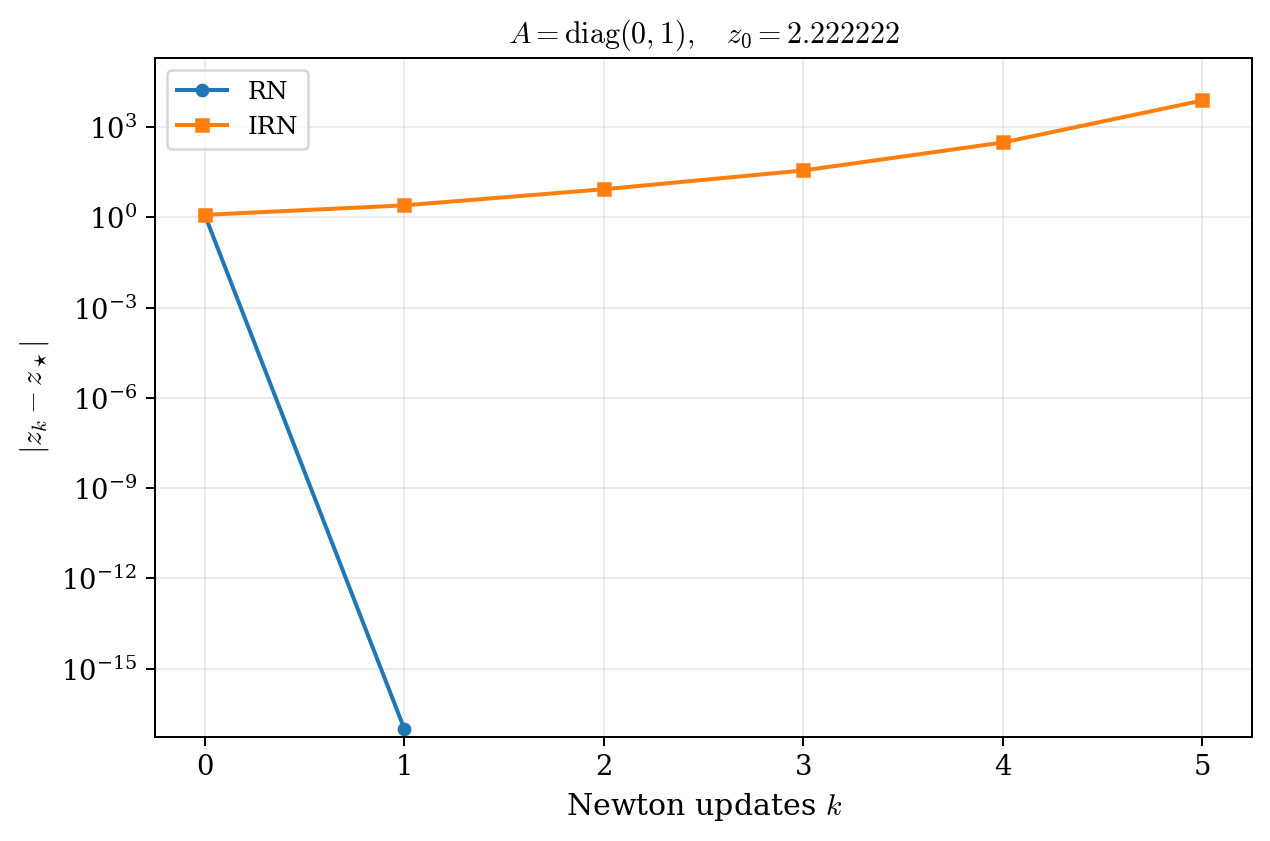}
        \caption{$z_0=2.222222$}
    \end{subfigure}\hfill
    \begin{subfigure}[t]{0.44\linewidth}
        \centering
        \includegraphics[width=\linewidth]{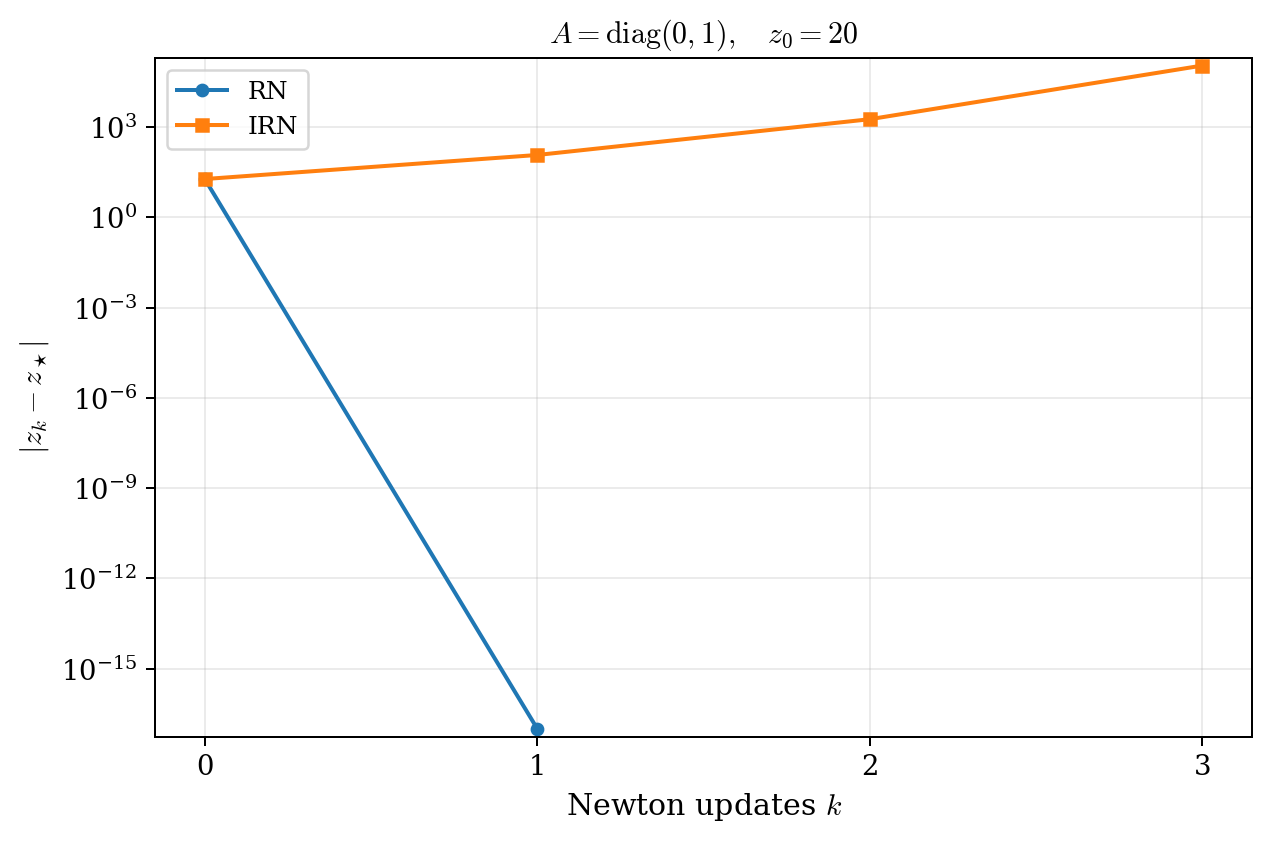}
        \caption{$z_0=20$}
        \label{subfig:banana-negative-target-large}
    \end{subfigure}
    \caption{Target-error histories in the Banana geometry for $A=\operatorname{diag}(0,1)$. Both curves show the coordinate target error \(|z_k-z_*|\).}
    \label{fig:banana-negative-target-error}
\end{figure}

\begin{figure}[!htbp]
    \centering
    \begin{subfigure}[t]{0.44\linewidth}
        \centering
        \includegraphics[width=\linewidth]{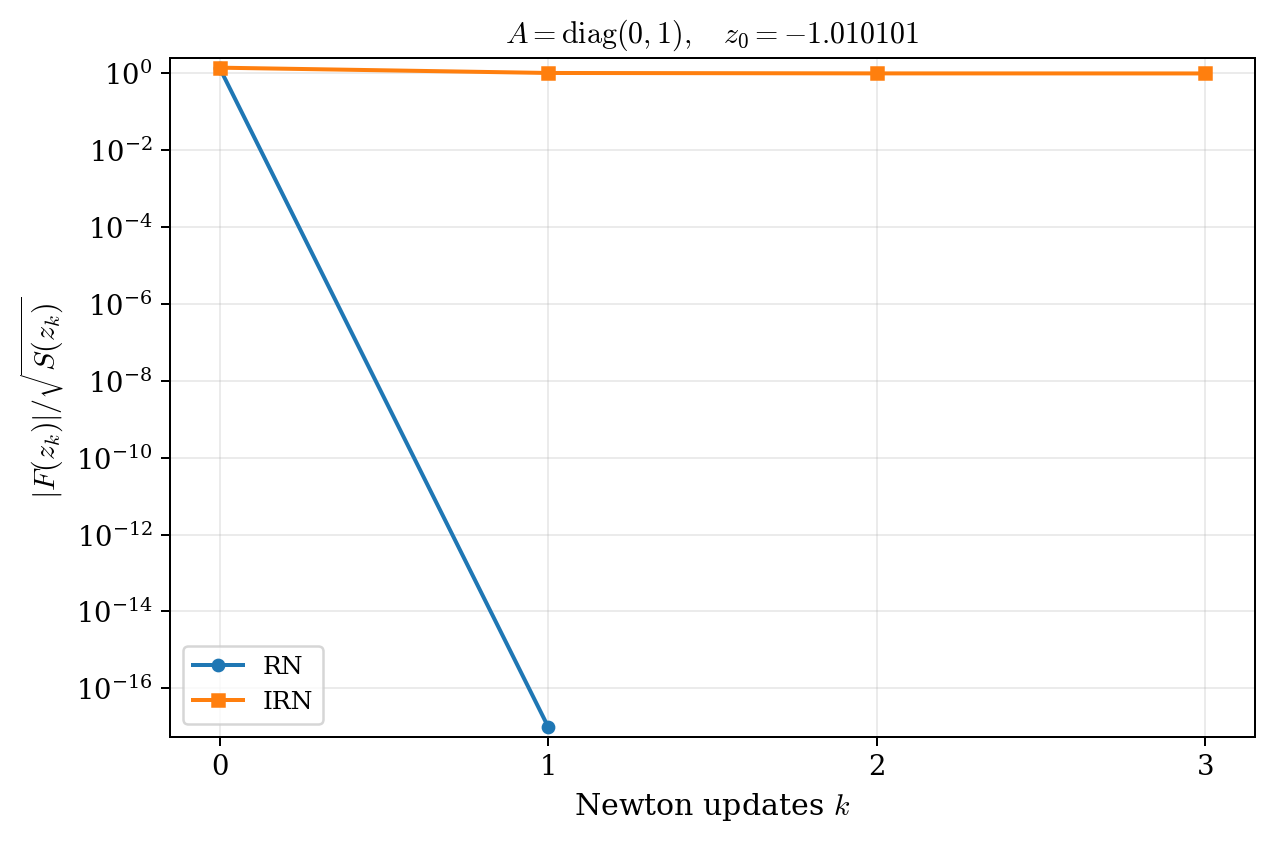}
        \caption{$z_0=-1.010101$}
    \end{subfigure}\hfill
    \begin{subfigure}[t]{0.44\linewidth}
        \centering
        \includegraphics[width=\linewidth]{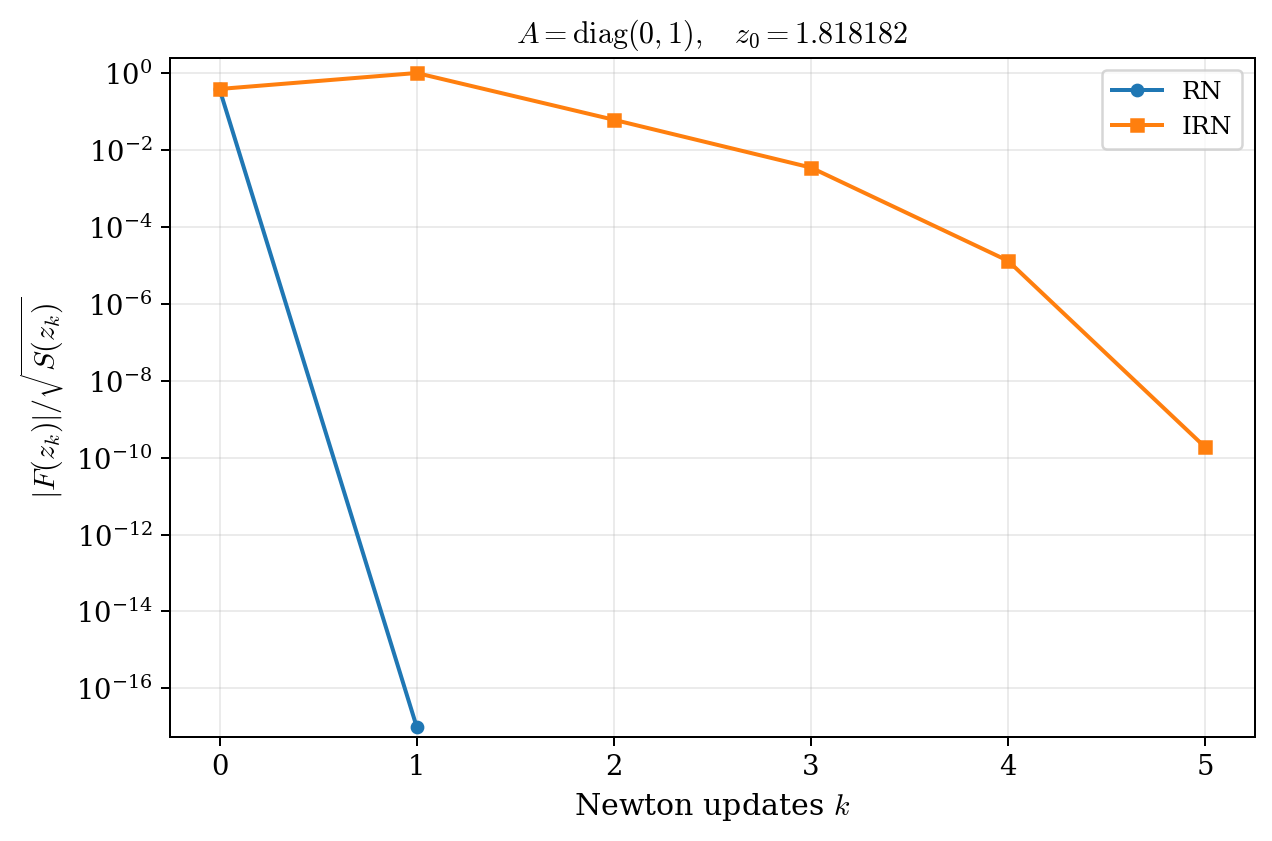}
        \caption{$z_0=1.818182$}
    \end{subfigure}

    \medskip
    \begin{subfigure}[t]{0.44\linewidth}
        \centering
        \includegraphics[width=\linewidth]{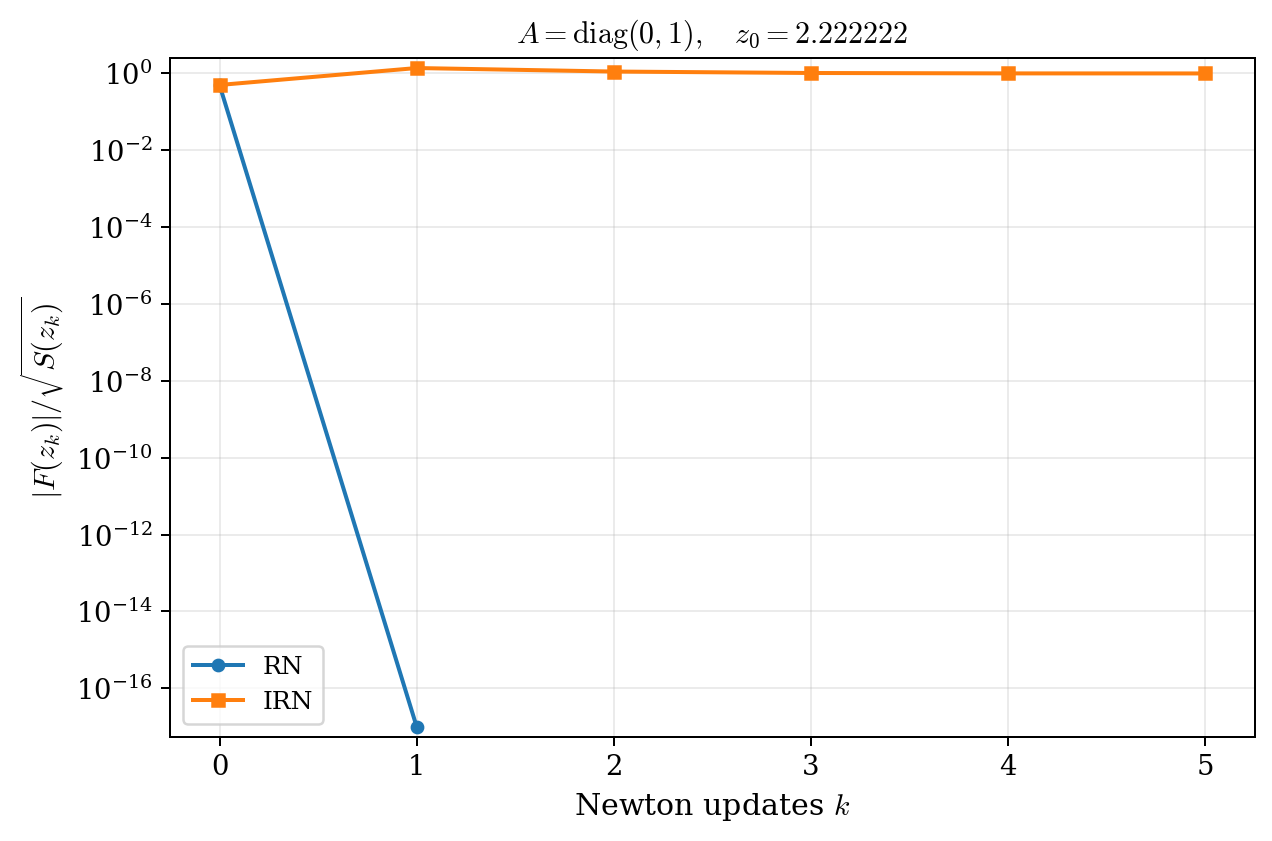}
        \caption{$z_0=2.222222$}
    \end{subfigure}\hfill
    \begin{subfigure}[t]{0.44\linewidth}
        \centering
        \includegraphics[width=\linewidth]{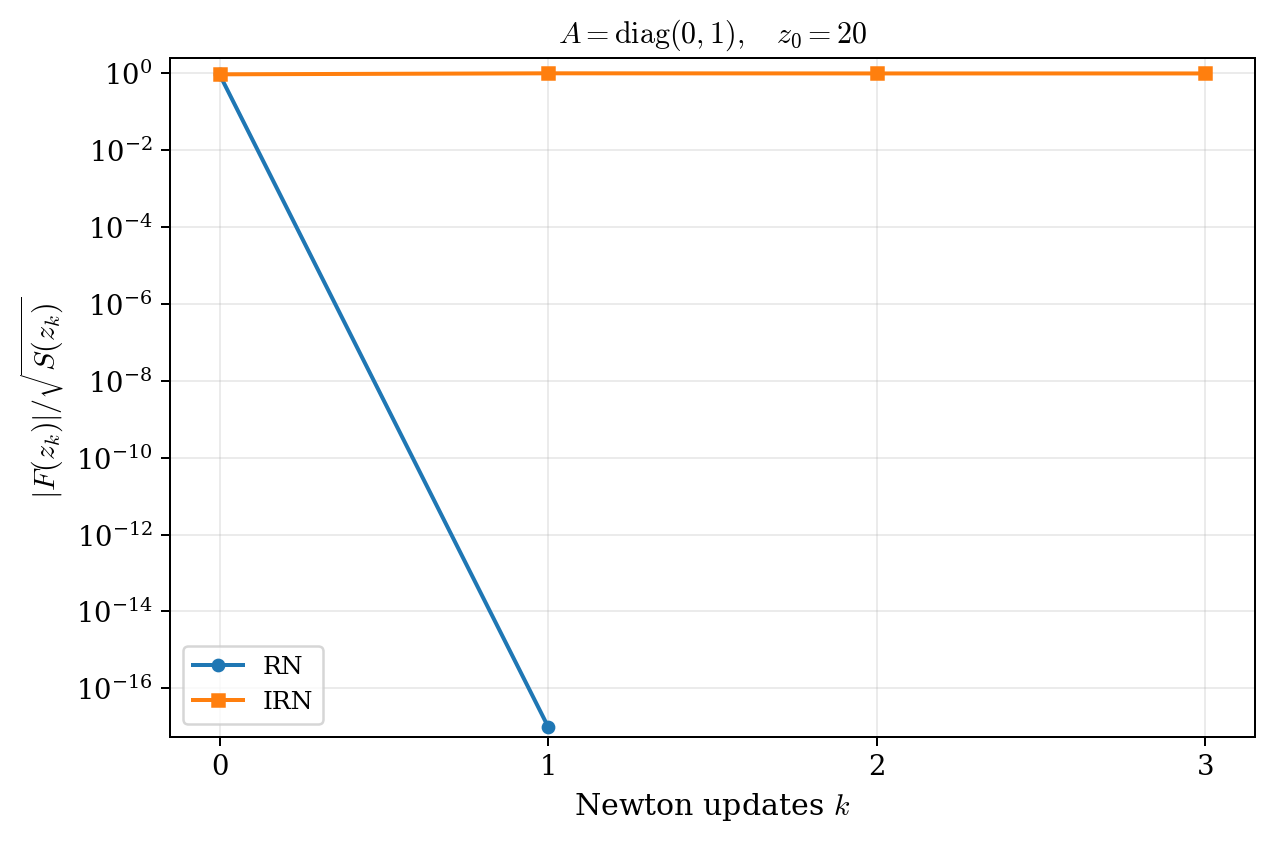}
        \caption{$z_0=20$}
    \end{subfigure}
    \caption{Projected Euclidean gradient norm \(|F(z_k)|/\sqrt{S(z_k)}\) along both RN and IRN trajectories in the Banana geometry for $A=\operatorname{diag}(0,1)$.}
    \label{fig:banana-negative-field-norm}
\end{figure}

\textbf{Numerical illustration.} Fix \(a=0.5\) and \(z_\star=1\).
With \(A=I_2\), RN and IRN both converge to the target from the four tested
initializations. IRN converges sooner, especially from the larger starts
(Figure~\ref{fig:banana-positive-target-error}).
In particular, the sharp drop in target error on the first IRN update
illustrates Proposition~\ref{prop:banana-distant-start-comparison}
(Figure~\ref{fig:banana-positive-target-error}(\subref{subfig:banana-positive-target-large})).
The comparison reverses when \(A=\operatorname{diag}(0,1)\). In this case,
RN converges to the target in one step from every tested initialization
(Figure~\ref{fig:banana-negative-target-error}). From \(z_0=20\), IRN overshoots
the target on its first update, producing the increase in target error shown
in Figure~\ref{fig:banana-negative-target-error}(\subref{subfig:banana-negative-target-large}).
Figures~\ref{fig:banana-positive-field-norm} and~\ref{fig:banana-negative-field-norm}
show the corresponding projected Euclidean gradient norms along the same runs.
\footnote{Appendix~\ref{app:banana-experiments} gives the derivations, solver settings,
stopping rules, and saved outcomes.}

\newpage
\subsubsection{Case Analysis B: River Diffeomorphism}\label{subsec:river-revised}
We consider the River diffeomorphism for two reasons.
First, the quadratic objective on its sinusoidal pullback curve can have several stationary points,
so we can extend the comparison from recovery of the designated target to convergence to any stationary point.
Second, varying the latent stretch leaves the curve fixed, allowing us to test how the choice of pullback map affects RN and IRN.

The River experiments address questions~\ref{itm:experiment-question-one-step} and~\ref{itm:experiment-question-initialization-map}.
In \textbf{(A)}, we address question~\ref{itm:experiment-question-one-step} by extending Banana’s local comparison.
We vary the observation weight or the target and compare the quadratic error coefficients with the number of updates to convergence from nearby starts.
In \textbf{(B)}, we address the initialization part of question~\ref{itm:experiment-question-initialization-map}
by comparing how often each method recovers the target from distant starts.
For the pullback-map part of question~\ref{itm:experiment-question-initialization-map}, we vary the latent stretch in \textbf{(C)}
and compare the outcomes from the same starting points on the curve.

\vspace{1pt}
\textbf{Setup.} For \(\beta,\eta>0\), define the River diffeomorphism by
\[
\varphi_{\mathrm{river}}(x_1,x_2)
=\bigl(x_1-\beta\sin x_2,\ \sinh(\eta x_2)\bigr).
\]
We again consider the vertical latent line \(y=(0,z)\). Its pullback curve is
\begin{equation}\label{eq:river-revised-curve}
x(z)=\psi_{\mathrm{river}}(0,z)=(\beta\sin t,t),
\qquad t=\operatorname{arsinh}(z)/\eta,
\end{equation}
where \(t\) is the second coordinate of the point on the curve and
\(\psi_{\mathrm{river}}=\varphi_{\mathrm{river}}^{-1}\).
We vary \(\eta\) to change the pullback parametrization, which changes the
assignment \(z=\sinh(\eta t)\) of latent coordinates to points on the curve.

To vary the relative importance of the two coordinate observations, we use
\[
A_\lambda=\frac{\operatorname{diag}(\sqrt{\lambda},1)}{\sqrt{1+\lambda}},
\qquad \lambda\geq0.
\]
We compare RN and IRN from a set of near-target starts \(\mathcal{N}\) and
a separate set of distant starts \(\mathcal F\). We group the experiments
into five sets, R1--R5. The full numerical settings are given in
Appendix~\ref{app:river-protocol}.

\vspace{1pt}
\textbf{(A) Local coefficient comparison.}
Table~\ref{tab:river-local-coefficients} pairs the coefficient magnitudes
from Proposition~\ref{prop:quadratic-error-comparison} with the mean updates
from nearby starts. For each target, both methods use the same starts in
\(\mathcal{N}\). In R1, we fix the target and use full observation \(A=I_2\),
varying only the initialization. Here IRN's quadratic coefficient vanishes
and converges sooner (row~1). In R2, with
\(A=A_0=\operatorname{diag}(0,1)\) fixed, changing the target reverses the
coefficient ordering and which method converges sooner (rows~2--3).
R3 fixes the target and uses representative values of \(\lambda\) to show
how the local advantage shifts between RN and IRN as the observation weight
changes. The table highlights one of these weights (row~4).\footnote{The selected
weight is \(\lambda\approx0.506805\). Appendix~\ref{app:river-protocol}
gives the full R3 design, and Tables~\ref{tab:river-local-coefficients-full}
and~\ref{tab:river-supplementary-recovery} give the local comparisons and
the per-weight recovery results, respectively.}
We will use this weight below to compare recovery from distant starts.

\begin{table}[htbp]
\centering
\small
\begin{tabular}{@{}lrrrr@{}}
\toprule
Case & \multicolumn{2}{c}{Coefficient magnitude} & \multicolumn{2}{c}{Mean updates} \\
\cmidrule(lr){2-3}\cmidrule(l){4-5}
& \(\lvert C_{\mathrm{RN}}\rvert\) & \(\lvert C_{\mathrm{IRN}}\rvert\) & RN & IRN \\
\midrule
R1, \(A=I_2\) & 0.637 & \textbf{0} & 2.750 & \textbf{2.125} \\
R2, first target & 0.743 & \textbf{0} & 2.750 & \textbf{2.500} \\
R2, second target & \textbf{0.600} & 2.182 & \textbf{2.750} & 3.375 \\
R3, RN coefficient vanishes & \textbf{0} & 0.637 & \textbf{2.250} & 2.750 \\
\bottomrule
\end{tabular}
\caption{Local quadratic error coefficient magnitudes and mean Newton updates
to convergence\protect\textsuperscript{\ensuremath{\dagger}}, meaning \(|z_k-z_\star|\le10^{-8}\). In each case
shown, the method with the smaller coefficient magnitude converges in fewer
updates on average.}
\label{tab:river-local-coefficients}
\end{table}

\vspace{1pt}
\textbf{(B) Recovery from distant starts.}
Does the method that converges sooner near the target also recover it more
often from distant starts? To test this, we keep the R3 weight in row~4 of
Table~\ref{tab:river-local-coefficients} and run both methods from \(\mathcal F\).
At this weight, RN converges sooner near the target. From the distant starts,
IRN recovers the target in all nine trials, compared with five for RN.
We then broaden the comparison in R4 by sampling a denser grid of starts at
several observation weights. Across this grid, IRN recovers the target in
471 of 560 trials, compared with 241 for RN. The per-weight results are
given in Appendix Table~\ref{tab:river-supplementary-recovery}. Thus RN can
converge sooner near the target while IRN recovers it more often from
distant starts.

These recovery results motivate comparing convergence domains as the
pullback map changes. In R5, we make this comparison at two observation
weights. For the designated target, \(\lambda=0\) gives a unique
stationary point, while \(\lambda=1\) gives multiple stationary points.

\vspace{1pt}
\textbf{(C) Parametrization invariance.}
To see whether changing the pullback map changes the outcome from the
same start, we vary \(\eta\) while keeping the curve, objective, target,
and starting points on the curve fixed within each case. IRN takes the
same steps in Euclidean arclength wherever they are defined
(Proposition~\ref{prop:one-dimensional-rn-irn-newton}), as illustrated on
a line in Figure~\ref{fig:learned-map-newton-example}.

For each method, starting point, and value of \(\eta\), the outcome maps
record target recovery [\textcolor[RGB]{27,158,119}{green}], convergence
to another stationary point [\textcolor[RGB]{230,171,2}{yellow}], or
failure to meet either convergence criterion [\textcolor[RGB]{178,24,43}{red}].

\begin{figure}[!htbp]
\centering
\includegraphics[width=0.96\linewidth]{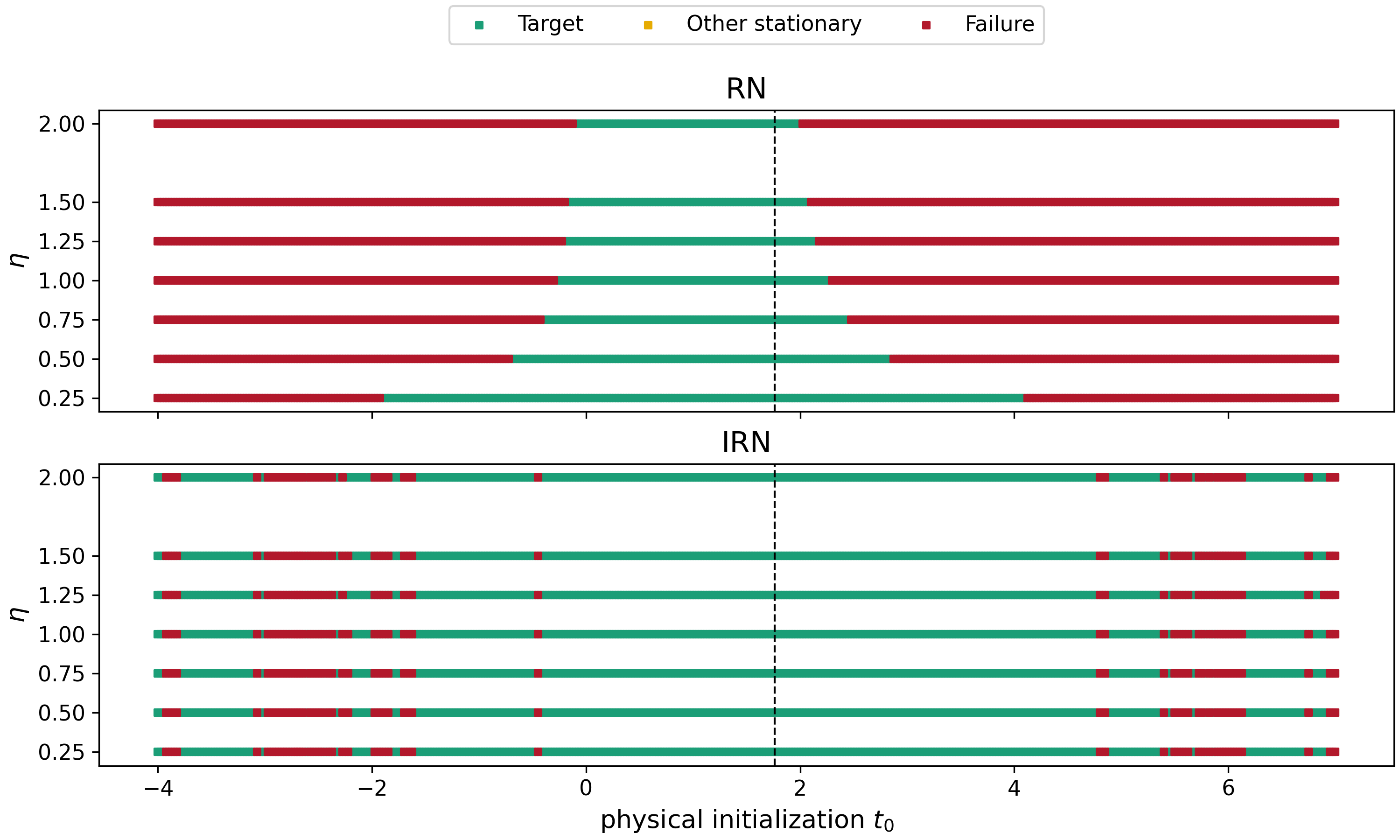}
\caption{R5a with \(\lambda=0\). The outcome maps compare the same starting points
on the curve across the tested values of \(\eta\). The target is the unique
stationary point.}
\label{fig:river-r5a}
\label{fig:river-r5a-outcomes}
\end{figure}

\textbf{R5a, \(\lambda=0\).} The target is the only stationary point.
RN's target-recovery region contracts as \(\eta\) increases, while IRN
gives the same outcome across the tested values of \(\eta\) for nearly
every start, with a few exceptions involving unsuccessful runs.\footnote{The
two starts with differing IRN outcomes are \(t_0=-2.225\) and \(t_0=6.9\).
At both starts, the unsuccessful runs reached the $80$-update cap.}
Across the full grid, IRN recovers the target in \(86.4\%\) of trials,
compared with \(28.3\%\) for RN (Figure~\ref{fig:river-r5a-outcomes}).

\begin{figure}[!htbp]
\centering
\includegraphics[width=0.96\linewidth]{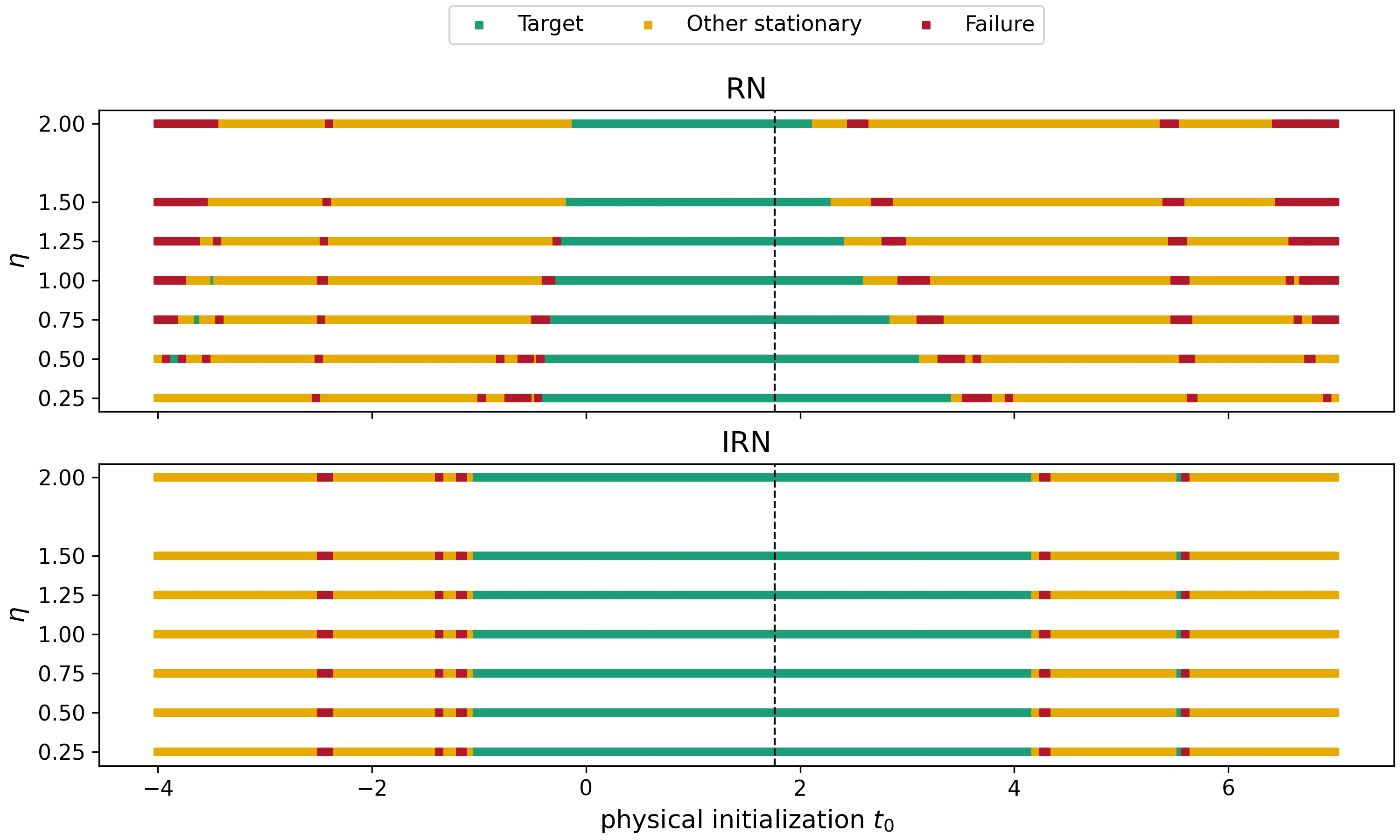}
\caption{R5b with \(\lambda=1\). The outcome maps distinguish recovery of the
designated target from convergence to another stationary point.}
\label{fig:river-r5b}
\label{fig:river-r5b-outcomes}
\end{figure}

\textbf{R5b, \(\lambda=1\).} With several stationary points, RN's central
target-recovery region again narrows as \(\eta\) increases. For IRN, the
regions leading to the target and to other stationary points stay in the
same places on the sampled grid across all seven values of \(\eta\)
(Figure~\ref{fig:river-r5b-outcomes}). Across the full grid, target recovery
is \(50.1\%\) for IRN and \(28.6\%\) for RN. Convergence to any stationary
point is \(98.2\%\) for IRN and \(91.1\%\) for RN.

\subsection{Denoising}\label{sec:mnist-denoising}

\begin{algorithm}[tbp]
\caption{MNIST denoising by descent and Newton refinement}
\label{alg:mnist-matched-arms}
\begin{algorithmic}
\REQUIRE Noisy image $b$, descent method $D\in\{\mathrm{RD},\mathrm{IRD}\}$
\STATE $\x_0\leftarrow\bar \x$ (iso-Riemannian barycentre), $k\leftarrow0$
\WHILE{$\rho(\x_k)\geq0.3$ and $k<100$}
  \STATE $v_k\leftarrow\begin{cases}-\nabla_{\M} f(\x_k),&D=\mathrm{RD},\\
  -P_{x_k} \nabla_E f(\x_k),&D=\mathrm{IRD}\end{cases}$
  \STATE Backtrack from $\alpha_k=1$ with trial point
  \STATE $\x_{\mathrm{trial}}\leftarrow\begin{cases}\exp_{\x_k}(\alpha_kv_k),&D=\mathrm{RD},\\\exp^{\iso}_{\x_k}(\alpha_kv_k),&D=\mathrm{IRD}\end{cases}$
  \STATE Find the first valid trial satisfying
  \STATE $f(\x_{\mathrm{trial}})\leq f(\x_k)+c_1\alpha_k\langle\nabla_{\R^n} f(\x_k),v_k\rangle_2$
  \STATE \textbf{break} if no such trial is found
  \STATE $\x_{k+1}\leftarrow\x_{\mathrm{trial}}$, $k\leftarrow k+1$
\ENDWHILE
\IF{$\rho(\x_k)\geq0.3$}
  \STATE \textbf{return} $\x_k$ (Newton threshold not reached)
\ENDIF
\STATE Save $\x_s\leftarrow \x_k$
\FOR{each Newton method $N$ (RN for RD; both IRN variants for IRD)}
  \STATE $\x_0\leftarrow \x_s$, $k\leftarrow0$
  \WHILE{$\rho(\x_k)>0.002$ and $k<20$}
    \STATE Solve for $v_k\in T_{\x_k}\M$:
    \STATE $\begin{cases}\nabla^g_{v_k}\nabla_{\M} f=-\nabla_{\M} f(\x_k),&N=\mathrm{RN},\\\nabla^{\iso}_{v_k}(P_{\cdot}\nabla_E f)=-P_{\x_k}\nabla_E f(\x_k),&N\ne\mathrm{RN}\end{cases}$
    \STATE \textbf{break} if the direction solve fails
    \STATE $\x_{\mathrm{trial}}\leftarrow\begin{cases}\exp_{\x_k}(v_k),&N=\mathrm{RN}\text{ or Exp-IRN},\\\exp^{\iso}_{\x_k}(v_k),&N=\text{Iso-Exp IRN}\end{cases}$
    \STATE \textbf{break} if the trial update fails or is invalid
    \STATE $\x_{k+1}\leftarrow\x_{\mathrm{trial}}$, $k\leftarrow k+1$
  \ENDWHILE
  \STATE Record $\x_k$; converged if and only if $\rho(\x_k)\leq0.002$
\ENDFOR
\end{algorithmic}
\end{algorithm}
We now consider MNIST denoising via constrained minimization of a least-squares objective.
Following \citet{diepeveen2025isoriemannianoptimizationlearneddata}, we model MNIST images by a manifold $\M^{20}\subset\R^{784}$ constructed from a pretrained normalizing flow.
Given a noisy observation $b\in\R^{784}$, we solve
\begin{equation}\label{eq:mnist-denoising-objective}
    \min_{\x\in \M} f(\x), \qquad f(\x)=\frac12\|\x-b\|_2^2.
\end{equation}

Standard Riemannian methods for~\eqref{eq:mnist-denoising-objective} include gradient descent with line search and Newton refinement \citep[Sections~4.3,~4.5, and~6.2]{Boumal2023}.
An initial descent phase can supply a starting point for Newton's method, combining objective decrease with fast local convergence near a nondegenerate solution.
Here, we implement Armijo backtracking based IRD followed by IRN.

We investigate question~\ref{itm:experiment-question-refinement} here. In this setting, we also ask how reliably descent supplies a Newton warm start and what tighter stationarity yields for reconstruction. This leads to three questions specific to the denoising experiment.
\begin{enumerate}
    \item \textbf{Warm Starts.} How do RD and IRD compare in supplying warm starts?
    \item\label{itm:denoising-question-refinement} \textbf{Refinement.} From the same IRD warm starts, does switching to IRN reach the tighter stationarity tolerance on more targets within the measured time budget than continuing IRD? In other words, does IRN improve stationarity effectively at a reasonable cost relative to IRD?
    \item \textbf{Denoising Outcomes.} How do the endpoint variants affect stationarity, objective value and reconstruction?
\end{enumerate}

\subsubsection{Experimental Design}\label{subsec:algorithmic-variants}

We use three images per digit ($30$ total) from the seed-$31$ reference batch used to construct the manifold, with $\sigma=0.5$.
From the iso-Riemannian barycentre, we compare 
\[ \text{RD + RN, IRD + Iso-Exp IRN, IRD + Exp-IRN} \]
with Armijo backtracking for the descent phase.
Exp-IRN means the update replace $\exp^{\iso}$ in~\eqref{eq:rewrite-iso-newton} by $\exp$ while retaining the same direction,
while Iso-Exp IRN follows~\eqref{eq:rewrite-iso-newton} directly.

\vspace{1pt}
\noindent\textbf{Armijo Backtracking} For a descent direction $v_k\in T_{\x_k}\M$, we start with $\alpha_k=1$ and reduce it by a factor $\beta\in(0,1)$ until the trial point $\x_{k+1}$ satisfies
\begin{equation}
\label{eq:mnist-armijo}
\begin{aligned}
 f(\x_{k+1})
 &\leq f(\x_k)+c_1\alpha_k\langle\nabla_{\R^n} f(\x_k),v_k\rangle_2\\
 &=f(\x_k)+c_1\alpha_k\langle \x_k-b,v_k\rangle_2,
 \qquad 0<c_1<1.
\end{aligned}
\end{equation}

\vspace{1pt}
\noindent\textbf{Switch to Local Phase} After each descent step, we measure stationarity by the same projected-gradient residual for every method,
\begin{equation}
\label{eq:mnist-common-residual}
 \rho(\x)=\|P_\x\nabla_{\R^n} f(\x)\|_2=\|P_\x(\x-b)\|_2,
\end{equation}
We switch to Newton when $\rho(\x)<0.3$ and use $\rho(\x)\leq0.002$ as the convergence tolerance.

\subsubsection{Results}\label{subsubsec:denoising-results}
The main findings to the above three questions are
\begin{enumerate}
    \item \textbf{IRD - Reliable Warm Starts.} IRD supplied Newton starts on $30/30$ targets, compared with $6/30$ for RD.
    \item \textbf{IRN - Effective Stationarity Refinement.} From the same
    30 saved IRD starts, Iso-Exp IRN returned a point meeting the stationarity
    tolerance within 20 measured minutes on $22/30$ targets, compared with
    $0/30$ for continued IRD.
    \item \textbf{Variable reconstruction gains.} Tighter stationarity did not consistently yield lower objective values or reconstruction error.
\end{enumerate}

Table~\ref{tab:mnist-overview} summarizes the original three-pipeline experiment, the continued IRD was
a separate scheme which shows that line search does not provide the same level of stationarity refinement
as Newton do.

\begin{table}[htbp]
\centering
\caption{MNIST denoising outcomes under the original iteration budgets. Medians are computed over each pipeline's own converged cases.}
\label{tab:mnist-overview}
\small
\begin{tabular}{@{}lrrrr@{}}
\toprule
Pipeline & Converged & Median $\rho$ & Median $f$ & Median RMSE \\
\midrule
RD + RN & $6/30$ & $2.49\times10^{-4}$ & $146.23$ & $0.3775$ \\
IRD + Iso-Exp IRN & $23/30$ & $5.56\times10^{-4}$ & $133.72$ & $0.3371$ \\
IRD + Exp-IRN & $25/30$ & $3.87\times10^{-4}$ & $133.41$ & $0.3187$ \\
\bottomrule
\end{tabular}

\smallskip
\begin{minipage}{\linewidth}
\small
The successful cohorts differ across rows, so these medians are descriptive rather than paired comparisons.
\end{minipage}
\end{table}

\begin{figure}[htbp]
\centering
\captionsetup{font=small,skip=6pt}
\begin{minipage}{0.74\linewidth}
\begin{minipage}[t]{0.18\linewidth}
\centering
{\footnotesize\strut Clean}\par
\includegraphics[width=\linewidth]{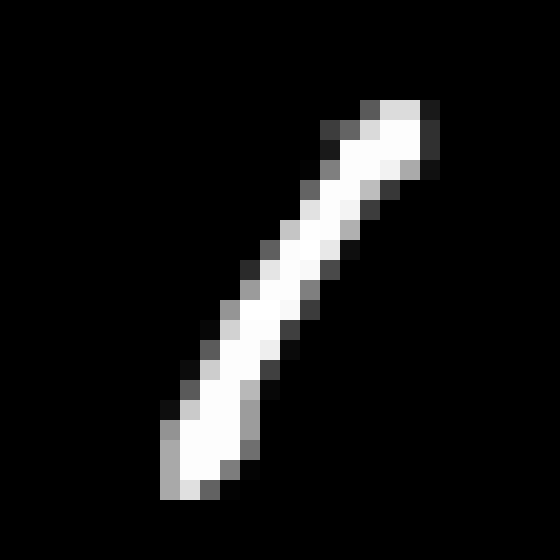}
\end{minipage}\hfill
\begin{minipage}[t]{0.18\linewidth}
\centering
{\footnotesize\strut Noisy}\par
\includegraphics[width=\linewidth]{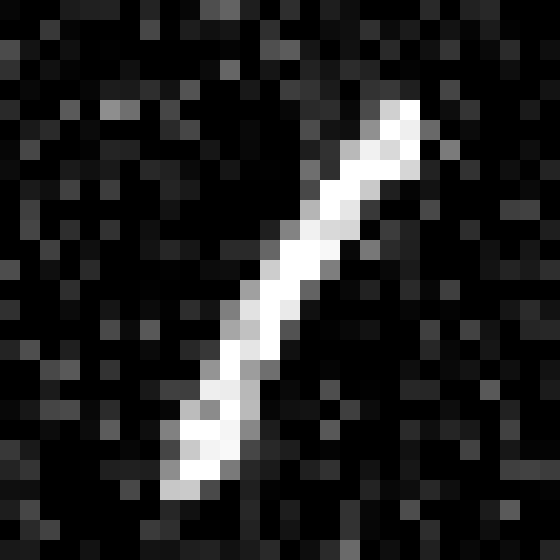}
\end{minipage}\hfill
\begin{minipage}[t]{0.18\linewidth}
\centering
{\footnotesize\strut RD only}\par
\includegraphics[width=\linewidth]{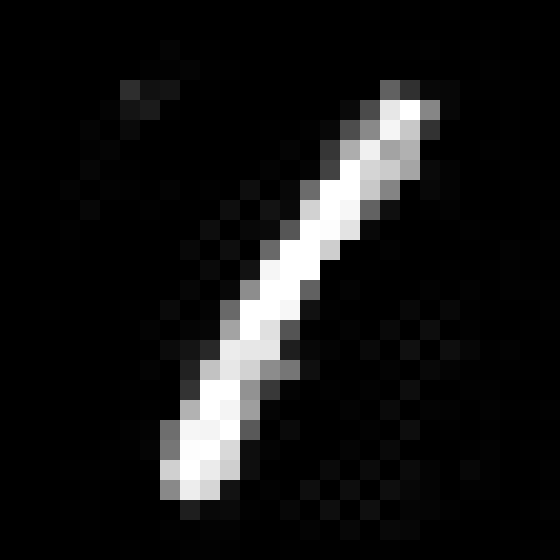}
\end{minipage}\hfill
\begin{minipage}[t]{0.18\linewidth}
\centering
{\footnotesize\strut Iso-Exp IRN}\par
\includegraphics[width=\linewidth]{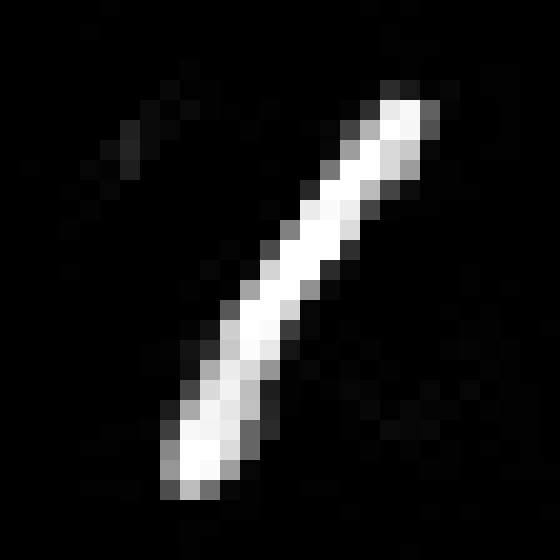}
\end{minipage}\hfill
\begin{minipage}[t]{0.18\linewidth}
\centering
{\footnotesize\strut Exp-IRN}\par
\includegraphics[width=\linewidth]{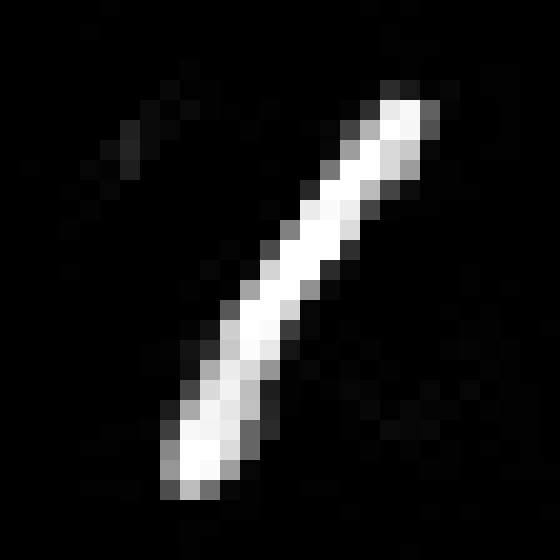}
\end{minipage}
\end{minipage}
\par\smallskip
\begin{minipage}[t]{0.49\linewidth}
\centering
{\small\strut Full iteration history}\par\smallskip
\includegraphics[width=\linewidth]{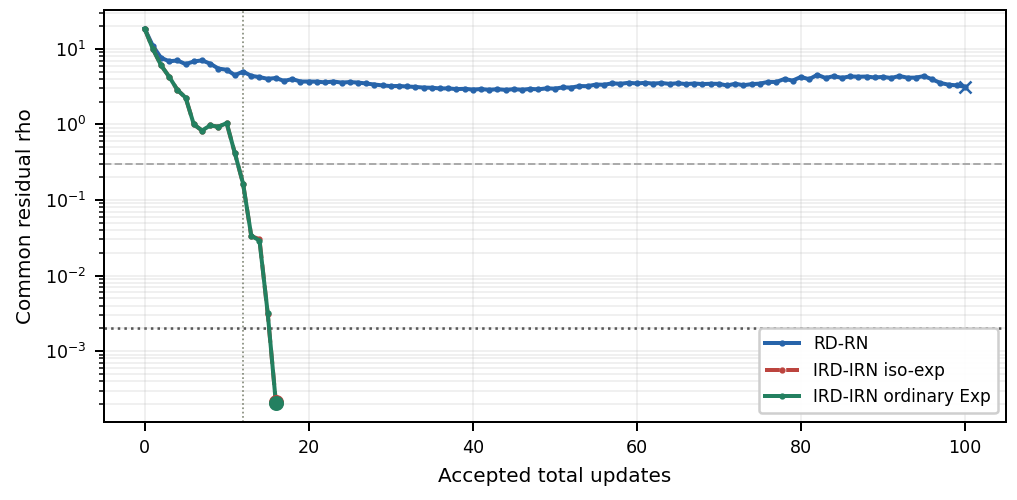}
\end{minipage}\hfill
\begin{minipage}[t]{0.49\linewidth}
\centering
{\small\strut Newton refinement}\par\smallskip
\includegraphics[width=\linewidth]{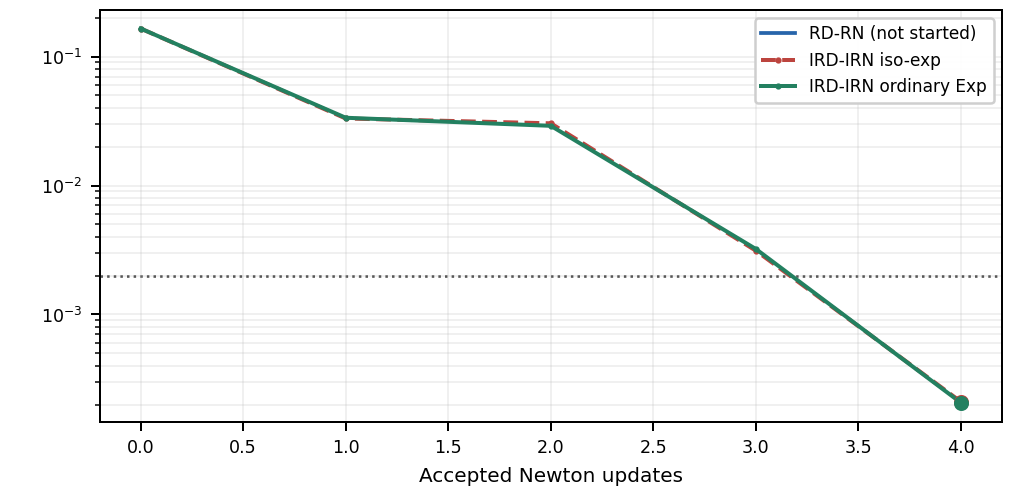}
\end{minipage}
\caption{Digit $1$ ($33433$): RD does not reach the Newton switch; both IRN variants converge in four Newton updates.}
\label{fig:mnist-digit-one}
\end{figure}

\vspace{1pt}
\noindent\textbf{Reliable warm starts.}
The RD--RN pipeline was primarily limited by the descent phase. On $24$ targets, RD exhausted its budget before dropping
the stationarity below the threshold to activate Newton switch (e.g., Figure~\ref{fig:mnist-digit-one}).
IRD supplied a starting point for Newton on every target, allowing both IRN variants to refine the full cohort.

\begin{figure}[htbp]
\centering
\captionsetup{font=small,skip=6pt}
\begin{minipage}{0.74\linewidth}
\begin{minipage}[t]{0.18\linewidth}
\centering
{\footnotesize\strut Clean}\par
\includegraphics[width=\linewidth]{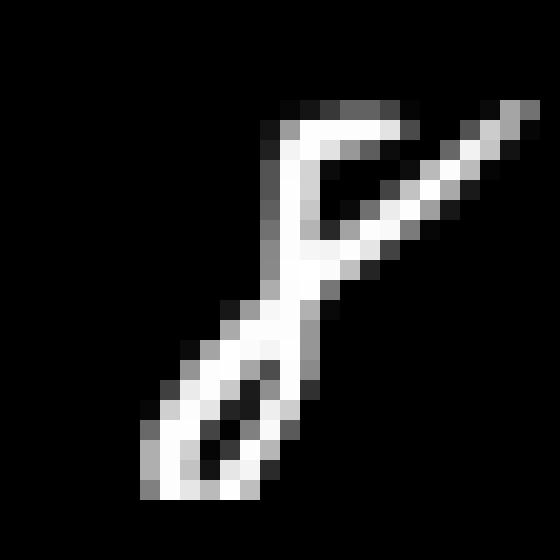}
\end{minipage}\hfill
\begin{minipage}[t]{0.18\linewidth}
\centering
{\footnotesize\strut Noisy}\par
\includegraphics[width=\linewidth]{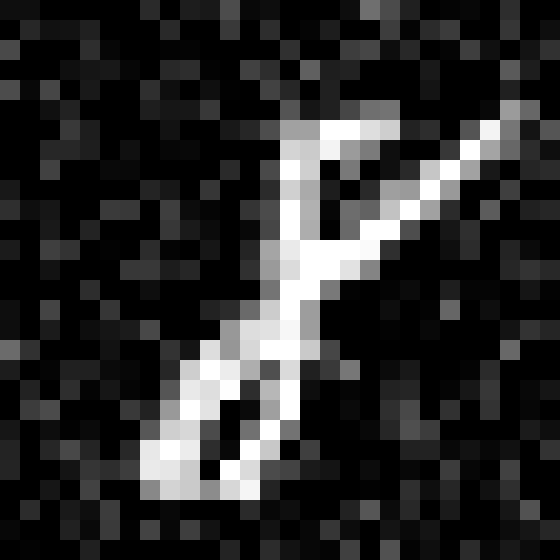}
\end{minipage}\hfill
\begin{minipage}[t]{0.18\linewidth}
\centering
{\footnotesize\strut RD + RN}\par
\includegraphics[width=\linewidth]{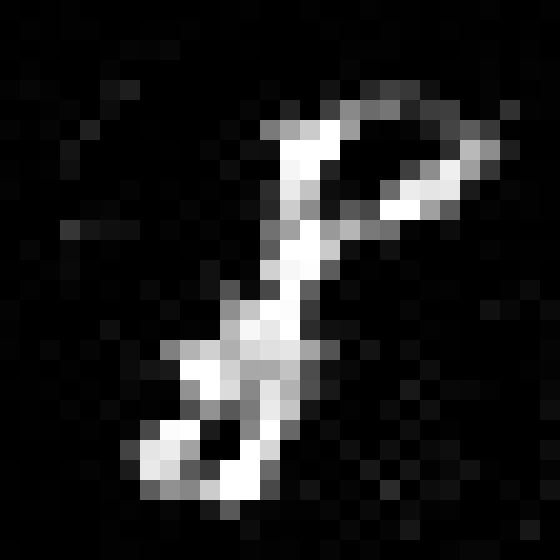}
\end{minipage}\hfill
\begin{minipage}[t]{0.18\linewidth}
\centering
{\footnotesize\strut Iso-Exp IRN}\par
\includegraphics[width=\linewidth]{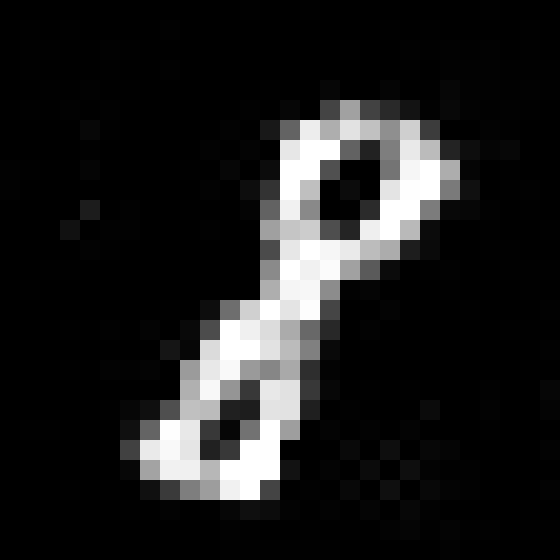}
\end{minipage}\hfill
\begin{minipage}[t]{0.18\linewidth}
\centering
{\footnotesize\strut Exp-IRN}\par
\includegraphics[width=\linewidth]{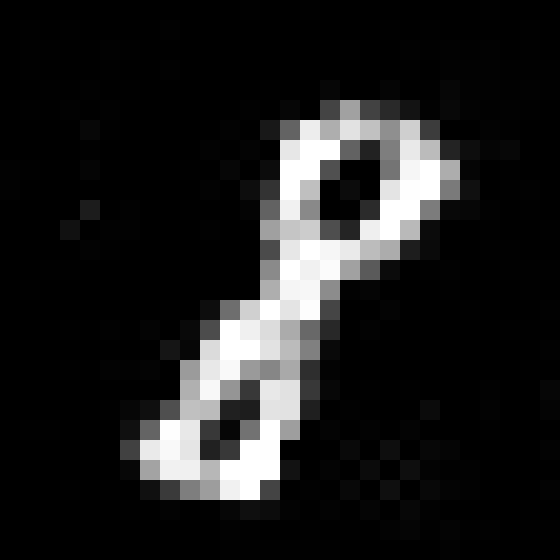}
\end{minipage}
\end{minipage}
\par\smallskip
\begin{minipage}[t]{0.49\linewidth}
\centering
{\small\strut Full iteration history}\par\smallskip
\includegraphics[width=\linewidth]{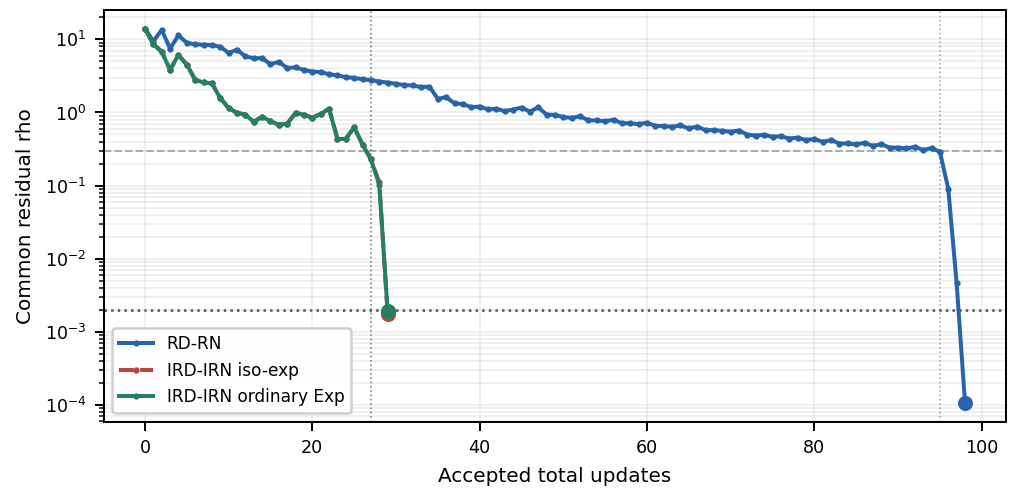}
\end{minipage}\hfill
\begin{minipage}[t]{0.49\linewidth}
\centering
{\small\strut Newton refinement}\par\smallskip
\includegraphics[width=\linewidth]{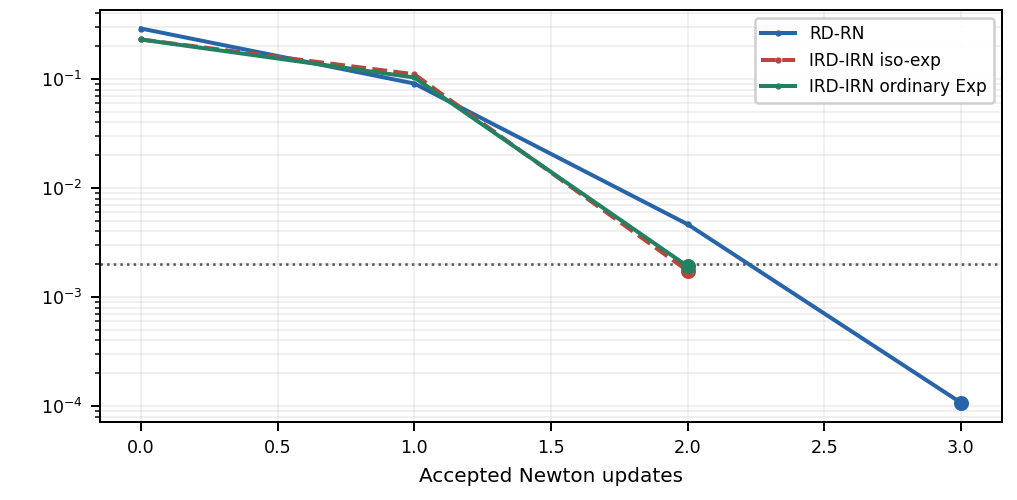}
\end{minipage}
\caption{Digit $8$ ($03517$): IRN gives lower reconstruction RMSE in fewer total updates; RN attains a smaller final residual.}
\label{fig:mnist-digit-eight}
\end{figure}

\vspace{1pt}
\noindent\textbf{Effective stationarity refinement.}
Following the descent phases, all three Newton methods further reduced the stationarity
residual on their converged runs (e.g., Figure~\ref{fig:mnist-digit-eight}). RN has the smallest median residual, but it has relatively
few converged cases. Exp-IRN has a slight edge over Iso-Exp IRN, which potentially
results from the accumulation of numerical errors from the iso-exp scaling over
several steps.

To address denoising question~(\ref{itm:denoising-question-refinement}), we continued Armijo IRD at the IRN switch point.
Within a $20$-minute computational time window on the author's laptop, Iso-Exp IRN
reached $\rho\leq0.002$ on $22/30$ targets ($73.3\%$), whereas continued IRD reached
this tolerance on none. Switching to IRN was therefore more effective at attaining tight stationarity
within this computational budget.

\begin{figure}[htbp]
\centering
\captionsetup{font=small,skip=6pt}
\begin{minipage}{0.74\linewidth}
\begin{minipage}[t]{0.18\linewidth}
\centering
{\footnotesize\strut Clean}\par
\includegraphics[width=\linewidth]{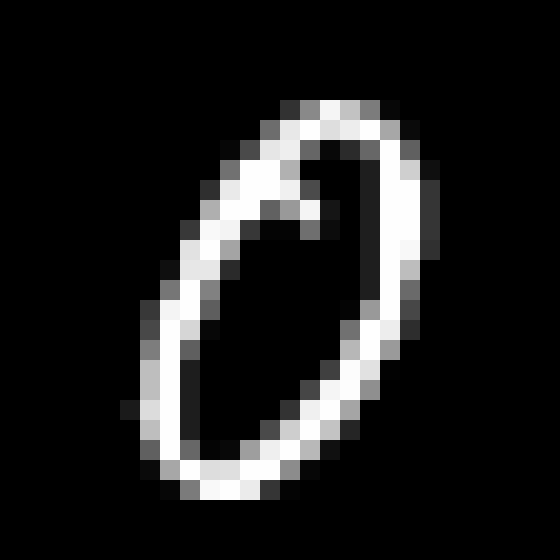}
\end{minipage}\hfill
\begin{minipage}[t]{0.18\linewidth}
\centering
{\footnotesize\strut Noisy}\par
\includegraphics[width=\linewidth]{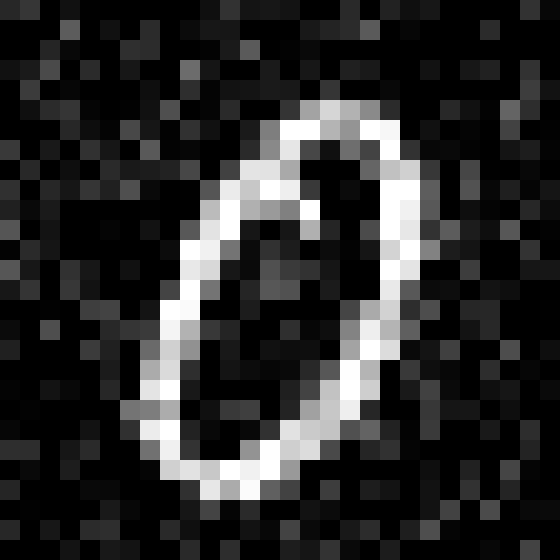}
\end{minipage}\hfill
\begin{minipage}[t]{0.18\linewidth}
\centering
{\footnotesize\strut RD only}\par
\includegraphics[width=\linewidth]{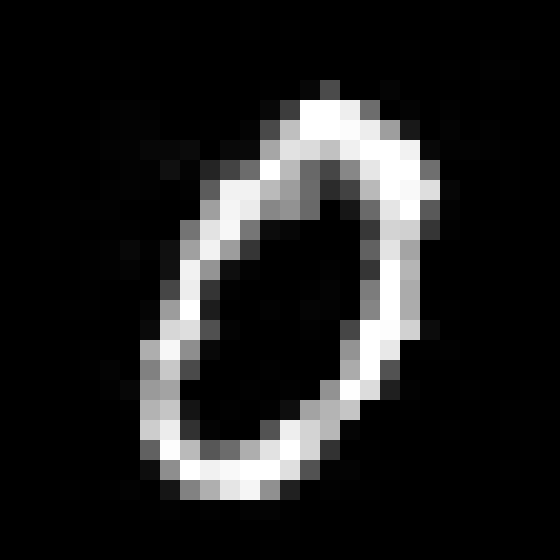}
\end{minipage}\hfill
\begin{minipage}[t]{0.18\linewidth}
\centering
{\footnotesize\strut Iso-Exp IRN}\par
\includegraphics[width=\linewidth]{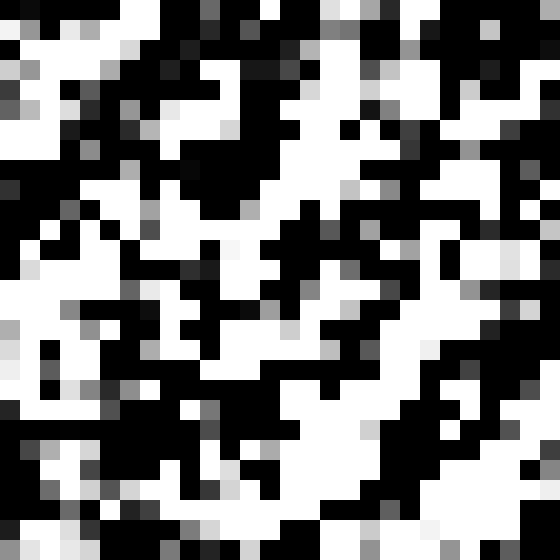}
\end{minipage}\hfill
\begin{minipage}[t]{0.18\linewidth}
\centering
{\footnotesize\strut Exp-IRN}\par
\includegraphics[width=\linewidth]{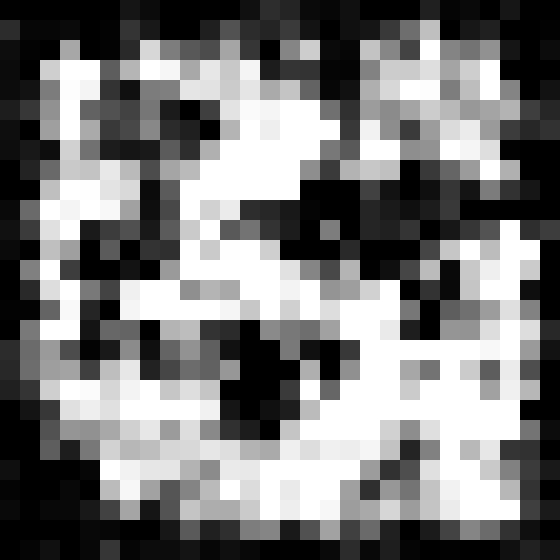}
\end{minipage}
\end{minipage}
\par\smallskip
\begin{minipage}[t]{0.49\linewidth}
\centering
{\small\strut Full iteration history}\par\smallskip
\includegraphics[width=\linewidth]{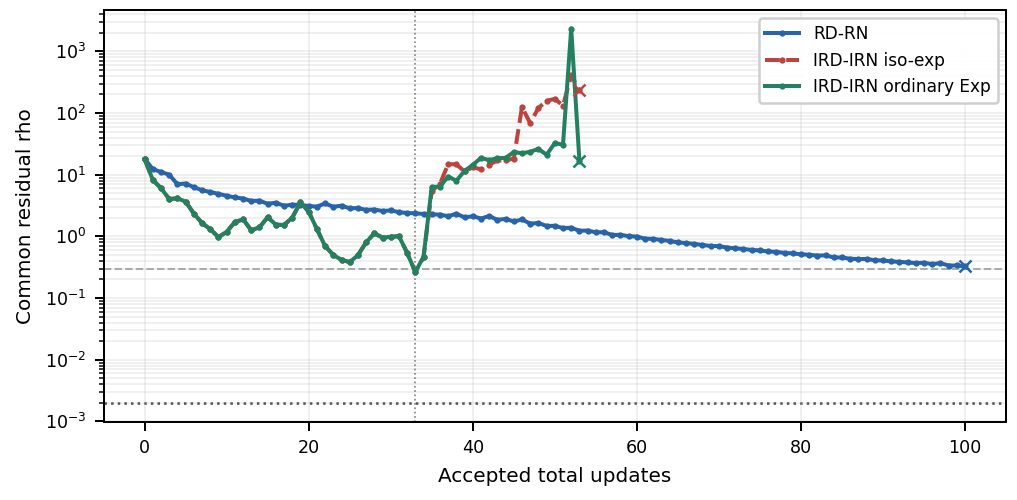}
\end{minipage}\hfill
\begin{minipage}[t]{0.49\linewidth}
\centering
{\small\strut Newton refinement}\par\smallskip
\includegraphics[width=\linewidth]{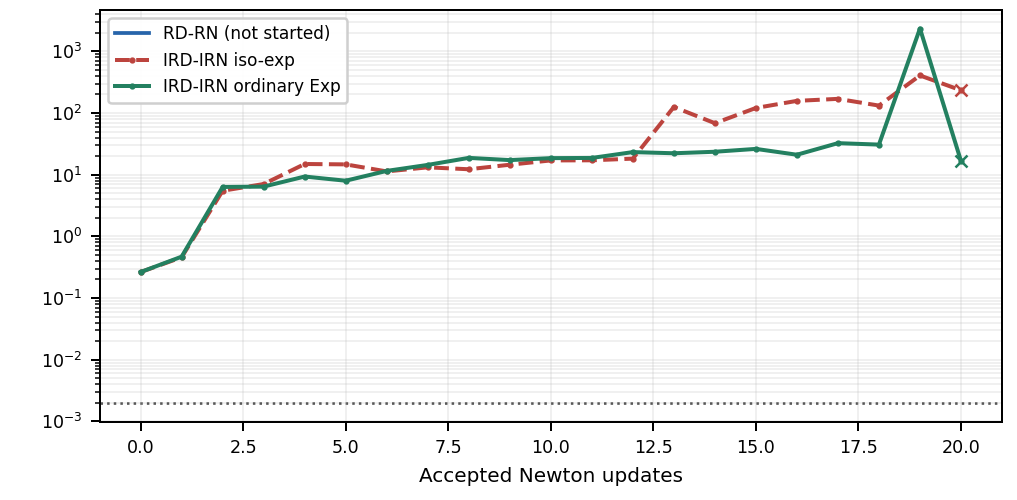}
\end{minipage}
\caption{Digit $0$ ($41126$): both IRN variants miss the tolerance after $20$ Newton updates; RN never starts.}
\label{fig:mnist-capped-digit-zero}
\end{figure}

\vspace{1pt}
\noindent\textbf{Variable reconstruction gains.}
IRN improved stationarity without consistent gains in reconstruction quality, measured by $\operatorname{RMSE}(\x)=\|\x-\x_{\mathrm{clean}}\|_2/\sqrt{784}$.
Most objective decrease occurred during descent; successful Iso-Exp IRN refinements only yielded a median relative objective decrease of $0.020\%$ from the IRD switching point.
On their $22$ shared successes, the two endpoint variants yielded nearly identical RMSE values (maximum difference $3.40\times10^{-6}$).
Some runs capped by the step budgets produced catastrophic objective and reconstruction errors (e.g., Figure~\ref{fig:mnist-capped-digit-zero}).

\begin{remark}
(Limitations)
Firstly, since the local convergence radii are not known a priori, our Newton switch uses an empirically chosen stationarity threshold.
Satisfying this threshold is therefore not a sufficient condition convergence region.
Second, backtracking also permits only finitely many step-size reductions and may stop before an acceptable step is found.
Numerical approximations of the geometric mappings may additionally affect the computed steps.
\end{remark}

\newpage
\section{Discussion and Conclusions}\label{sec:conclusions}

This work develops a second-order optimization framework
for iso-Riemannian geometry, motivated by minimizing Euclidean
objectives over learned Riemannian data manifolds and building on
Weber and Diepeveen’s first-order work. We establish sufficient
conditions for well-posedness and local quadratic convergence of
IRN, and compare it with RN through local error comparison and
reparametrization invariance.

Building on the one-dimensional analysis in
Subsection~\ref{subsec:one-dimensional-comparison}, the higher-dimensional
examples and local expansion in Subsection~\ref{subsec:higher-dimensional-analysis}
suggest three mechanisms for understanding the RN--IRN comparison in
higher dimensions.
\begin{enumerate}
    \item \textbf{Arclength simplification.} The Enneper example reflects
    the motivation for iso-Riemannian geometry. A Euclidean objective can
    have a simpler representation using $\ell^2$ length, even under a
    manifold constraint.
    \item \textbf{Parametrization invariance.} The invariant-line example
    shows how one-dimensional parametrization invariance can guide
    refinement within a higher-dimensional problem.
    \item \textbf{Directional local comparison.} The local expansion
    extends the scalar coefficient comparison to leading error vectors.
    It provides a local comparison whose outcome can depend on the
    direction of approach.
\end{enumerate}

Experiments on synthetic pullback geometries complement our analysis
with nearby and distant initializations, while MNIST denoising combines
IRD from Weber and Diepeveen's first-order work with line search, demonstrating the use
of IRN in off-the-shelf geometries.

\paragraph{\textbf{Limitations}} Although we established regularity assumptions for local convergence,
our MNIST experiments used an empirical stationarity threshold to
switch from IRD to IRN. The question of which conditions ensure that
IRD or its variants supplies a warm start within the local convergence region remains
open.
In our comparison with Riemannian Newton, the synthetic studies (especially the higher-dimensional
examples) were designed to isolate mechanisms that can affect the relative
performance of the two methods.
Finally, although our MNIST study indicates many successful refinements of IRN
from a warm start, the reconstruction quality is marginally improved and varies across targets.

\paragraph{\textbf{Future Work.}} One direction for future work is to develop a computable criterion for
switching from IRD to IRN and establish when IRD produces an iterate that
satisfies it. We would also like to understand how often these mechanisms
occur in learned problems, what conditions lead Newton iterates into
invariant lower-dimensional subsets,\footnote{Here we consider subsets
obtained as inverse images under the data-to-latent map $\varphi$ of
lower-dimensional affine subspaces of the latent plane $L$.}
and how RN and IRN compare when their iterates remain nearby.
Finally, our experimental results represent a first proof of concept.
Larger scale experiments on real data are an important direction for future work.

\subsection{Acknowledgments}

MW was partially supported by the Army Research Office under Grant No. W911NF-26-1-A060, the Air Force Office of Scientific Research under agreement number FA9550261B044, an Alfred P. Sloan Fellowship in Mathematics and the AI2050 program at Schmidt Sciences (Grant G-25-69786).

WD was partially supported by the U.S. Department of Energy, Office of Science, Office of Advanced Scientific Computing Research, USA under award DE-SC0025589.

The views and conclusions contained in this document are those of the authors and should not be interpreted as representing the official policies, either expressed or implied, of the Army Research Office, the Air Force Office of Scientific Research or the U.S. Government. The U.S. Government is authorized to reproduce and distribute reprints for Government purposes notwithstanding any copyright notation herein.

\appendix
\clearpage
\raggedbottom

\section{Supplementary material to the Introduction and Section~\ref{sec:background}}\label{app:motivation-details}

\subsection{Search direction and exact line search}\label{app:search-direction-example}

Can exact line search compensate for the adverse effects of varying Riemannian search direction?
The following example shows that Riemannian descent can reduce the objective
arbitrarily slowly even with exact line search.

\begin{example}\label{ex:ineffective-reduction}
On $\M=\R^2$, take $f(\x)=\tfrac12\|\x\|_2^2$ and the constant metric $G=\operatorname{diag}(\lambda,1)$, $\lambda>1$.
Start at $\x_0=(\sqrt{\lambda},1)$. Along the RD direction $-G^{-1}\x$, exact line search gives $\alpha=2\lambda/(\lambda+1)$ at every iterate, so
\[
(x_1,x_2)\longmapsto(\rho x_1,-\rho x_2),
\qquad \rho=\frac{\lambda-1}{\lambda+1}.
\]
Hence $f(\x_k)/f(\x_0)=\rho^{2k}\to 1$ as $\lambda\to\infty$ for fixed $k$.
For $\lambda=100$, a $99\%$ reduction takes $116$ RD steps.
The projected Euclidean gradient is $\x$, so the unit IRD step reaches the origin.
\end{example}

\phantomsection\label{app:motivation-figure-setup}
\noindent\textbf{Setting for Figures~\ref{fig:motivation-gradient-fields} and~\ref{fig:motivation-geodesic-speeds}.}
For $f(x)=\tfrac12\|x\|_2^2$ on $\R^2$, we use the Euclidean metric and
the pullback metrics $g_i=\varphi_i^*\langle\cdot,\cdot\rangle_2$ given by
\[
\varphi_A(x)=(x_1-\tfrac12x_2^2,x_2)
\quad\text{(Banana)},\qquad
\varphi_B(x)=(x_1,x_2-1.3\sin x_1)
\quad\text{(River)}.
\]
We choose $p\approx(1.146145,-1.106433)$ so that the geodesic launched
along each negative gradient reaches the origin.

\subsection{Geodesic speed, convexity, and conditioning}\label{app:geodesic-speed-details}

We now fix the initial direction and compare how far the ordinary and
iso-exponential steps travel along the same path. On $\M=\R$, take the
pullback metric defined by $\varphi(x)=\operatorname{arsinh}x$. Then
$\gamma(s)=\sinh s$ has unit $g$-speed and Euclidean speed $\cosh s$.

\begin{example}[Overshooting]\label{ex:intro-speed-counterexample}
For $f(x)=\tfrac12(x-4)^2$, both gradients equal $-4$ at $x_0=0$.
The unit RD step overshoots the minimizer, giving
$\exp_0(4)=\sinh 4\approx 27.29$.
The iso-exponential travels Euclidean arclength $4$ along the same
geodesic and reaches $\exp^{\iso}_0(4)=4$.
\end{example}

The same change of parameter also affects objective curvature.

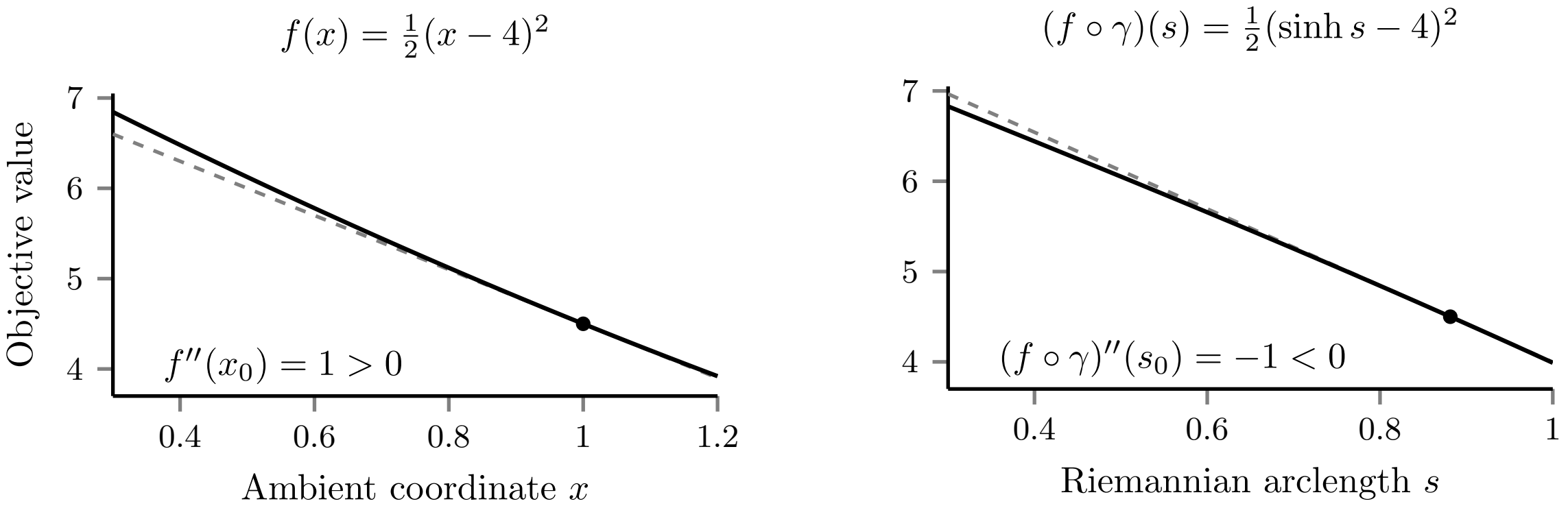
\begin{figure}[htbp]
\captionsetup{font=small}
\captionsetup[subfigure]{font=footnotesize}
\centering
\begin{minipage}{\textwidth}
\captionsetup{type=figure}

\centering
\pgfplotsset{irnobjective/.style={
    width=0.97\linewidth, height=4.5cm,
    axis lines=left, axis line style={-, line width=1pt},
    ymin=3.7, ymax=7.05, samples=201,
    ytick={4,5,6,7}, tick align=outside,
    tick style={line width=1pt},
    tick label style={font=\footnotesize},
    label style={font=\small}, title style={font=\small},
    scaled ticks=false
}}
\begin{subfigure}[t]{0.48\textwidth}
\centering
\begin{tikzpicture}
\begin{axis}[irnobjective, xmin=0.3, xmax=1.2,
    xtick={0.4,0.6,0.8,1,1.2},
    xlabel={Ambient coordinate $x$}, ylabel={Objective value},
    title={$f(x)=\tfrac12(x-4)^2$}]
\addplot[black!50, dashed, line width=1pt,
    domain=0.3:1.2] {4.5-3*(x-1)};
\addplot[black, line width=1.2pt,
    domain=0.3:1.2] {0.5*(x-4)^2};
\addplot[only marks, mark=*, mark size=1.8pt, black]
    coordinates {(1,4.5)};
\node[anchor=west, font=\small] at (rel axis cs:0.06,0.10)
    {$f''(x_0)=1>0$};
\end{axis}
\end{tikzpicture}
\caption{Euclidean objective.}
\end{subfigure}\hfill
\begin{subfigure}[t]{0.48\textwidth}
\centering
\begin{tikzpicture}
\begin{axis}[irnobjective, xmin=0.3, xmax=1,
    xtick={0.4,0.6,0.8,1},
    xlabel={Riemannian arclength $s$},
    title={$(f\circ\gamma)(s)=\tfrac12(\sinh s-4)^2$}]
\addplot[black!50, dashed, line width=1pt,
    domain=0.3:1] {4.5-3*sqrt(2)*(x-ln(1+sqrt(2)))};
\addplot[black, line width=1.2pt,
    domain=0.3:1] {0.5*((exp(x)-exp(-x))/2-4)^2};
\addplot[only marks, mark=*, mark size=1.8pt, black]
    coordinates {(0.8813735870,4.5)};
\node[anchor=west, font=\small] at (rel axis cs:0.06,0.10)
    {$(f\circ\gamma)''(s_0)=-1<0$};
\end{axis}
\end{tikzpicture}
\caption{Objective along a $g$-geodesic.}
\end{subfigure}
\caption{The objectives in Example~\ref{ex:intro-loss-of-convexity}.
The dashed lines are tangents at the evaluation points $x_0=1$ and
$s_0=\operatorname{arsinh}(1)$.}
\label{fig:intro-objective-comparison}
\end{minipage}
\end{figure}

\begin{example}[Loss of convexity]\label{ex:intro-loss-of-convexity}
Along $\gamma(s)=\sinh s$, consider $f(x)=\tfrac12(x-4)^2$. Then
\[
(f\circ\gamma)''(s)=1+2\sinh^2s-4\sinh s.
\]
This is $-1$ at $\sinh s=1$ and is unbounded above, even though $f''(x)=1$.
Figure~\ref{fig:intro-objective-comparison} shows the two objective profiles
near that point.
\end{example}

\begin{example}[Deteriorated conditioning]\label{ex:intro-conditioning}
For $f(x)=\tfrac12x^2$, the same geodesic gives
\[
(f\circ\gamma)''(s)=1+2\sinh^2s.
\]
On $|x|\le R$ with $R>0$, the second derivative ranges from $1$ at the origin to
$1+2R^2$ at the endpoints. The objective remains geodesically convex, with
condition number $\kappa_g=1+2R^2$ compared with $\kappa_{\mathrm E}=1$ in
the Euclidean coordinate.
\end{example}

The path in these examples is straight. For a curved path, the
chain rule separates the effects of varying speed and bending.
Along $\gamma$, we have
\begin{equation}\label{eq:intro-geodesic-reparametrization}
(f\circ\gamma)''(s)
=D^2 f[\dot\gamma(s),\dot\gamma(s)]+Df[\ddot\gamma(s)].
\end{equation}
Write $\ell$ for Euclidean arclength, $v=d\ell/ds$ for the speed,
$\mathbf T=d\gamma/d\ell$ for the unit tangent, and
$\mathbf K=d\mathbf T/d\ell$ for the curvature vector. Then
$\ddot\gamma=v'\mathbf T+v^2\mathbf K$, so
\begin{equation}\label{eq:intro-objective-speed-curvature}
(f\circ\gamma)''(s)
=v^2\bigl(D^2 f[\mathbf T,\mathbf T]+Df[\mathbf K]\bigr)
+v'Df[\mathbf T].
\end{equation}
Reparametrizing at constant Euclidean speed makes $v'=0$, while the
curvature term can remain.
\FloatBarrier

\subsection{Equivalent formulations of the iso-connection}\label{app:iso-connection-formulations}

Equations~\eqref{eq:irg-iso-geodesic}--\eqref{eq:irg-iso-parallel-transport}
express iso-geodesics, the iso-exponential, the iso-logarithm, and
iso-parallel transport in terms of the corresponding Levi--Civita mappings.
Taking these formulas as definitions,\footnote{%
\citet[Section~3.1]{diepeveen2025manifoldlearningnormalizingflows}
motivate these definitions geometrically, starting from a reparametrization
of $g$-geodesics at constant Euclidean speed.}
we can ask which connection generates the resulting geometry.
Proposition~\ref{prop:equiv-defn-iso-connection} answers this in two ways.
First, it identifies the iso-connection with the limit of the difference
quotient formed using iso-parallel transport. Second, it shows that a
curve is a reparametrized $g$-geodesic of constant Euclidean speed if and
only if it satisfies the iso-geodesic equation.

\begin{proposition}[Equivalent formulations of the iso-connection]
\label{prop:equiv-defn-iso-connection}
The following hold.
\begin{enumerate}
\item \textit{Differentiation by iso-parallel transport.}
For $X\in\Gamma(M)$ and a nonconstant, affinely parametrized $g$-geodesic $\gamma:[a,b]\to U$,
\begin{align}
\nabla^{\iso}_{\dot\gamma(t)}X
=\lim_{s\to0}
\frac{
\mathcal P^{\iso}_{\gamma(t+s)\to\gamma(t)}X(\gamma(t+s))
-X(\gamma(t))
}{s}
\label{eq:iso-connection-limit}\\
=\nabla_{\dot\gamma(t)}X
+\frac{\left.\dfrac{d}{ds}\right|_{s=0}\|\dot\gamma(t+s)\|_2}
{\|\dot\gamma(t)\|_2}\,X(\gamma(t))
\end{align}
\item \textit{The iso-geodesic equation.}
A $C^2$ regular curve $\sigma$ in $U$ is a reparametrized $g$-geodesic with constant $\ell^2$ speed if and only if
\begin{equation}
\label{eq:iso-geodesic-equivalence}
\nabla^{\iso}_{\dot\sigma(t)}\dot\sigma(t)=0.
\end{equation}
The initial data $\sigma(0)=p$ and $\dot\sigma(0)=v$ fix the arclength parametrization uniquely, giving $\sigma(t)=\exp_p^{\iso}(tv)$ locally on the chosen branch.
\end{enumerate}
\end{proposition}

\begin{proof}
\textit{(1) Differentiation by iso-parallel transport.}
We compute the limit (\ref{eq:iso-connection-limit})
\begin{align*}
&\frac{\partransport^{\iso}_{\gamma(t+s)\to \gamma(t)}X(\gamma(t+s)) - X(\gamma(t))}{s}\\
&\quad\overset{\eqref{eq:irg-iso-parallel-transport}}{=}
\frac{1}{s}\left[
\frac{\|\log_{\gamma(t+s)}\gamma(t)\|_2}{\|\log_{\gamma(t)}\gamma(t+s)\|_2}
\,\partransport_{\gamma(t+s)\to\gamma(t)}X(\gamma(t+s))
- X(\gamma(t))
\right] = \text{(I)} + \text{(II)}
\end{align*}
where
\begin{align*}
\text{(I)}&:=
\frac{\|\log_{\gamma(t+s)}\gamma(t)\|_2}{\|\log_{\gamma(t)}\gamma(t+s)\|_2}
\left(
\frac{\partransport_{\gamma(t+s)\to\gamma(t)}X(\gamma(t+s)) - X(\gamma(t))}{s}
\right),\\
\text{(II)}&:=
\left(
\frac{
\dfrac{\|\log_{\gamma(t+s)}\gamma(t)\|_2}{\|\log_{\gamma(t)}\gamma(t+s)\|_2} - 1
}{s}
\right)X(\gamma(t))
\end{align*}
Note that by continuity of $\dot{\gamma}(t)$
\begin{align*}
\frac{\|\log_{\gamma(t+s)}\gamma(t)\|_2}{\|\log_{\gamma(t)}\gamma(t+s)\|_2}
&=
\frac{\|\dot{\gamma}(t+s)s\|_2}
{\|\dot{\gamma}(t)\,s\|_2}
\to 1 \text{ as }s\to 0
\qquad \text{if } \|\dot{\gamma}(t)\|_2 \neq 0
\end{align*}
so $\text{(I)} \to \nabla_{\dot{\gamma}(t)}X$. On the other hand,
\begin{align*}
\lim_{s\to 0}\text{(II)}
&=
\lim_{s\to 0}
\left[
\frac{1}{s}
\left(
\frac{
\|\partransport_{\gamma(t)\to\gamma(t+s)}\,\dot{\gamma}(t)\,s\|
}{
\|\partransport_{\gamma(t+s)\to\gamma(t)}\,\dot{\gamma}(t+s)\,s\|
}
- 1
\right)
\right]X(\gamma(t)) \\
&=
\frac{1}{\|\dot{\gamma}(t)\|_2}
\lim_{s\to 0}
\frac{
\|\partransport_{\gamma(t)\to\gamma(t+s)}\,\dot{\gamma}(t)\|_2
-
\|\partransport_{\gamma(t+s)\to\gamma(t)}\,\dot{\gamma}(t+s)\|_2
}{s}\,X(\gamma(t))
\\
&=
\frac{1}{\|\dot{\gamma}(t)\|_2}
\lim_{s\to 0}
\frac{
\|\dot{\gamma}(t+s)\|_2 - \|\dot{\gamma}(t)\|_2
}{s}\,X(\gamma(t))
\\
&=
\frac{1}{\|\dot{\gamma}(t)\|_2}
\left.\frac{d}{ds}\right|_{s=0}\|\dot{\gamma}(t+s)\|_2\,X(\gamma(t))
\end{align*}

Therefore,
\begin{align*}
\lim_{s\to 0}
\frac{
\partransport^{\iso}_{\gamma(t+s)\to \gamma(t)}X(\gamma(t+s)) - X(\gamma(t))
}{s}
&=
\nabla_{\dot{\gamma}(t)}X
+
\frac{1}{\|\dot{\gamma}(t)\|_2}
\left.\frac{d}{ds}\right|_{s=0}\|\dot{\gamma}(t+s)\|_2\,X(\gamma(t))
\end{align*}
Along $\gamma$, parallel transport carries $\dot\gamma(t)$ to
$\dot\gamma(t+s)$. The right-hand side is therefore the product-rule
expansion of \eqref{defn:iso-connection}.

\textit{(2) The iso-geodesic equation.}
A reparametrized $g$-geodesic has $g$-acceleration parallel to its velocity.
Constant Euclidean speed requires its $h$-acceleration to be orthogonal
to the velocity. To relate these two conditions, we split the difference
between the accelerations into components along and perpendicular to the
velocity.

Here $\nabla^h$ is the tangential projection of the ambient Euclidean
connection onto $\M$, and $\nabla^g$ is the Levi--Civita connection of $g$.
Write $C(v,w)=\nabla^h_vw-\nabla^g_vw$ for their difference. At $p$, for
$v\ne0$, decompose
\begin{equation}\label{eq:tangent-normal-decomp}
C(v,v)=c_p(v)v+\Pi_p(v),\qquad \Pi_p(v)\perp_h v.
\end{equation}
Here $c_p(v)$ is the scalar coefficient of $v$. It is exactly the speed
correction from part~(1). Indeed, along the affine $g$-geodesic
$\gamma_v(s)=\exp_p(sv)$, the initial $g$-acceleration is zero, so the
initial $h$-acceleration is $C(v,v)$. Differentiating the speed gives
\[
\left.\frac{d}{ds}\log\|\dot\gamma_v(s)\|_2\right|_{s=0}
=\frac{h_p(C(v,v),v)}{h_p(v,v)}
=c_p(v).
\]

Consequently, along any regular curve $\sigma$, with $p=\sigma(t)$ and
$v=\dot\sigma(t)$, part~(1) gives
\begin{equation}\label{eq:iso-geodesic}
\nabla_v^{\iso}v
=\nabla^g_vv+c_p(v)v
=\nabla^h_vv-\Pi_p(v).
\end{equation}

If $\sigma(t)=\gamma(s(t))$ reparametrizes an affine $g$-geodesic, then
\begin{equation}\label{eq:accelaration-term-extra}
\nabla^g_vv=\frac{s''(t)}{s'(t)}v.
\end{equation}
The first equality in \eqref{eq:iso-geodesic} shows that $\nabla_v^{\iso}v$
is parallel to $v$. If $\sigma$ also has constant Euclidean speed, the
second equality shows that it is orthogonal to $v$, since both
$\nabla^h_vv$ and $\Pi_p(v)$ are orthogonal to $v$.
Hence $\nabla_v^{\iso}v=0$.

Conversely, if $\nabla_v^{\iso}v=0$, then $\nabla^g_vv=-c_p(v)v$ and
$\nabla^h_vv=\Pi_p(v)$. The first identity makes $\sigma$ a reparametrized
$g$-geodesic, and the second gives constant Euclidean speed.
The initial data $\sigma(0)=p$ and $\dot\sigma(0)=u$ fix the geodesic path
and its speed $\|u\|_2$, giving $\sigma(t)=\exp_p^{\iso}(tu)$ locally on the
chosen branch.
\end{proof}

\subsection{Notation}\label{app:notation-abbreviations}

{\small
\setlength{\tabcolsep}{5pt}
\renewcommand{\arraystretch}{1.12}
\begin{longtable}{@{}p{0.29\textwidth}p{0.67\textwidth}@{}}
\caption{Principal notation used in the manuscript. Meanings are distinguished by context.}
\label{tab:notation}\\
\toprule
Notation & Meaning\\
\midrule
\endfirsthead
\multicolumn{2}{l}{\textit{Table~\thetable\ (continued)}}\\
\toprule
Notation & Meaning\\
\midrule
\endhead
\bottomrule
\endfoot
$M$, $\mathcal M$, $T_pM$, $\Gamma(M)$
& Embedded manifold, tangent space at $p$, and smooth tangent vector fields.
  In Theorem~\ref{thm:irn-local-convergence}, $M$ also denotes a constant in
  the quadratic residual bound.\\
$g$, $h$, $\|\cdot\|_g$, $\|\cdot\|_2$
& Riemannian metric, ambient-induced metric $h_p(u,v)=\langle u,v\rangle_2$,
  and their norms. For a continuous degree-one homogeneous map,
  $\|\mathcal H\|_2=\sup_{\|u\|_2=1}\|\mathcal H(u)\|_2$.\\
$\nabla=\nabla^g$, $\nabla^h$, $\nabla^{\iso}$
& Levi--Civita connections of $g$ and $h$, and the iso-connection.\\
$C(v,w)$, $c_p(v)$, $\Pi_p(v)$
& Difference tensor $C(v,w)=\nabla^h_vw-\nabla^g_vw$, scalar speed correction,
  and transverse defect $\Pi_p(v)=C(v,v)-c_p(v)v$, which is $h$-orthogonal
  to $v$ within $T_pM$.\\
$\exp_p$, $\log_p$, $\exp_p^{\iso}$, $\log_p^{\iso}$
& Riemannian and iso-Riemannian exponential and logarithm maps.\\
$\partransport_{q\leftarrow p}$, $\partransport^{\iso}_{q\leftarrow p}$
& Parallel transport and iso-parallel transport from $p$ to $q$, also written
  $\partransport_{p\to q}$ and $\partransport^{\iso}_{p\to q}$.\\
$d$, $d^{\iso}$, $d^{\iso}_{\R^d}$
& Riemannian distance; iso-distance (also written $d^{\iso}_{\R^d}$) is the ambient $\ell^2$
  length of the selected $g$-geodesic.\\
$X$, $p_*$, $N$
& Tangent vector field, its designated zero $X(p_*)=0$, and the IRN iteration map.
  In Algorithm~\ref{alg:mnist-matched-arms}, $N$ denotes the Newton method being run.\\
$T_p$, $T$, $T^{\iso}$, $S_p$, $S$
& In the abstract analysis: $T(v)=T_p(v)=\nabla_vX(p)$ and
  $T^{\iso}(v)=\nabla^{\iso}_vX(p)$; when defined, the inverse satisfies
  $S_p(z)=S(z)=[\nabla^{\iso}X(p)]^{-1}(z)$.\\
$\varphi$, $\psi$, $J_p$
& Data-to-latent diffeomorphism, its inverse $\psi=\varphi^{-1}$, and differential
  $J_p=d\varphi_p$.\\
$n$, $m$, $r$
& Ambient, manifold, and observation dimensions in the pullback inverse-problem setup.
  The symbol $r$ also denotes the fixed IRD step size, a geodesic-ball radius,
  or the radial coordinate $\|z\|_2$ in the Enneper example.\\
$y_0$, $B$, $L$
& Latent offset, orthonormal latent basis ($B^TB=I_m$), and affine latent plane
  $L=y_0+\operatorname{range}(B)$. In the solvability analysis, $L$ also
  denotes a Lipschitz constant of $c_p$.\\
$z$, $y(z)$, $x(z)$
& Manifold coordinates, latent point $y(z)=y_0+Bz$, and data point $x(z)=\psi(y(z))$.\\
$U(z)$, $G(z)$, $P_x$
& Pullback tangent frame $U(z)=Dx(z)$, Gram matrix $G(z)=U(z)^TU(z)$, and
  Euclidean orthogonal projection $P_{x(z)}=U(z)G(z)^{-1}U(z)^T$ onto $T_{x(z)}\mathcal M$.
  In the convergence analysis, $U$ denotes the common convex neighborhood.
  The letter $G$ also denotes the metric matrix in Example~\ref{ex:ineffective-reduction}
  and the auxiliary map $G(v)=v+c(v)a$ in the pointwise solvability proof.\\
$A$, $b$, $f$
& Observation matrix, observed data, and least-squares objective $f(x)=\frac12\|Ax-b\|_2^2$.
  In pullback coordinates, $f(z)$ denotes $f(x(z))$. In the convergence proof,
  $b=[\nabla^{\iso}X(p)]\log^{\iso}_p p_*$.\\
$X_{\mathrm{RN}}$, $X_{\mathrm{IRN}}$
& Riemannian gradient field $\nabla_{\mathcal M}f$ and projected Euclidean gradient field
  $P_x\nabla_{\R^n}f$.\\
$q(z)$, $\xi(z)$
& Tangent-frame gradient coefficients $q=\nabla_zf$ and $\xi=G^{-1}q$.
  In Figure~\ref{fig:learned-map-newton-example}, $q$ denotes the quadratic
  Newton model of the latent objective.\\
$J_q(z)$, $J_\xi(z)$, $c_z(a)$
& Coefficient Jacobians $Dq$, $D\xi$, and iso-connection correction $c_z(a)=c_{x(z)}(U(z)a)$.\\
$a_{\mathrm{RN}}$, $a_{\mathrm{IRN}}$, $\lambda_z(a)$
& Newton directions in tangent-frame coordinates ($v=U(z)a$), and iso-exponential
  scaling factor. The corresponding base-point notation is $\lambda_p(v)$.
  The MNIST implementation uses the numerical scale $\widehat\lambda_z(a)$.\\
$F(z)$, $S(z)$, $T(z)$, $u(z)$
& In one dimension: $F=f'$, squared ambient speed $S=\|x'\|_2^2$, squared observed speed
  $T=\|Ax'\|_2^2$, and unit tangent $u=x'/\|x'\|_2$.
  In Figure~\ref{fig:learned-map-newton-example}, $F=f\circ x$ denotes the
  latent objective itself.\\
$\rho(z)$, $Y(\rho(z))$, $\epsilon$
& Signed Euclidean arclength coordinate, objective derivative $Y=df/d\rho=F/\sqrt S$, and
  coordinate error $\epsilon=z-z_*$. In the convergence analysis,
  $\rho$ denotes a neighborhood radius or a uniform bound on the smallness
  factor $\rho(p)$. In Example~\ref{ex:ineffective-reduction}, it is the
  contraction factor for the coordinate magnitudes.\\
$C_{\mathrm{RN}}$, $C_{\mathrm{IRN}}$
& Local quadratic error coefficients of RN and IRN in one dimension.\\
$e$, $\mathcal R(e)$, $\mathcal I(e)$
& Coordinate error $e=z-z_*$ and homogeneous degree-two RN/IRN error maps in the
  higher-dimensional local expansion. In the River experiments, $\mathcal R$
  is the set of representative observation weights.\\
$a$
& Banana bending strength. In tangent-frame coordinates, $a$ gives the
  coefficients of a step $v=U(z)a$. In the convergence residual $a+b$,
  $a=X(p)$.\\
$\beta$, $\eta$, $\lambda$, $A_\lambda$
& River amplitude, latent stretch, observation weight, and observation matrix.
  The symbol $\beta$ also denotes the Armijo reduction factor or the scalar
  in $J_\xi u=\beta\xi$ for the projected-nullspace solve. The symbol
  $\lambda$ also denotes an eigenvalue of a metric matrix or of $A^TA$,
  or the iso-exponential scale.\\
$t(z)$, $R(t)$
& River physical coordinate $t(z)=x_2(z)=\operatorname{arsinh}(z)/\eta$ and
  signed Euclidean arclength from $t_\star$. In the proof of the quadratic Taylor estimate,
  $R(t)$ denotes the transported remainder.\\
$\rho(\x)$, $\operatorname{RMSE}(\x)$
& MNIST projected-gradient residual $\rho(\x)=\|P_\x\nabla_{\R^n}f(\x)\|_2$, and
  root-mean-square reconstruction error
  $\operatorname{RMSE}(\x)=\|\x-\x_{\mathrm{clean}}\|_2/\sqrt{784}$
  on unclipped normalized pixels.\\
\end{longtable}
}

\section{Supplementary material to Sections~\ref{sec:irn} and~\ref{sec:pullback-geometry}}\label{app:pullback-geometry}

\subsection{Proof of Lemma~\ref{lem:iso-exp-inj-local}}\label{app:uniform-iso-injectivity}
Can we choose one iso-exponential radius for all base points near $p_*$?

\begin{proof}
We first choose a normal ball for the ordinary exponential.
By Proposition 4.2 from Chapter 3 of \cite{docarmo1992riemannian},
choose $r_{p_*}>0$ sufficiently small that
\[
K=\overline{\exp_{p_*}(B_{r_{p_*}}(0))}^{\manifold}
\]
is compact and strongly $g$-geodesically convex, and set $U=\exp_{p_*}(B_{r_{p_*}}(0))$. Here the tangent ball is measured in $g_{p_*}$. Any two points in $U$ are joined by a unique minimizing $g$-geodesic contained in $U$.

We next compare the Riemannian and Euclidean norms uniformly on $K$. For \(p\in K\), define
\begin{equation}\label{eq:def-Cp}
C(p):=\max\{(\inf_{\substack{v\in T_pM\\ g_p(v,v)=1}}\|v\|_2)^{-1},\ \sup_{\substack{v\in T_pM\\ g_p(v,v)=1}}\|v\|_2\}
\end{equation}
For fixed \(p\), the ambient norm is continuous and strictly positive on the compact \(g_p\)-unit sphere, so it attains a positive minimum and a finite maximum there.
Then \(0<C(p)<\infty\) and, for every \(v\in T_pM\),
\begin{equation}\label{eq:norm-compare-Cp}
\frac{1}{C(p)}\|v\|_2 \le \|v\|_{g_p} \le C(p)\|v\|_2
\end{equation}

Now we prove that $C(p)$ is continuous on $K$, so that the norm-comparison constant can be chosen independently of $p$. Fix $p\in K$ and let $q\in K$ tend to $p$. Since $\partransport_{p\to q}$ maps the $g_p$-unit sphere bijectively onto the $g_q$-unit sphere, the infimum at $q$ can be computed using transported $g_p$-unit vectors, and likewise for the supremum. By the reverse triangle inequality,
\begin{align}
\big|\inf_{\substack{v\in T_p\mathcal{M}\\g_p(v,v)=1}}\|v\|_2
-\inf_{\substack{w\in T_q\mathcal{M}\\g_q(w,w)=1}}\|w\|_2\big|
&\leq\sup_{\substack{v\in T_p\mathcal{M}\\g_p(v,v)=1}}
\|\partransport_{p\to q}v-v\|_2,\nonumber\\
\big|\sup_{\substack{v\in T_p\mathcal{M}\\g_p(v,v)=1}}\|v\|_2
-\sup_{\substack{w\in T_q\mathcal{M}\\g_q(w,w)=1}}\|w\|_2\big|
&\leq\sup_{\substack{v\in T_p\mathcal{M}\\g_p(v,v)=1}}
\|\partransport_{p\to q}v-v\|_2.\label{eq:Cp_cty}
\end{align}
By continuity of ordinary parallel transport \cite{FernandesFerreiraYuan2017} and linearity on the finite-dimensional space $T_p\mathcal{M}$, the RHS tends to zero as $q\to p$. Therefore the infimum and supremum in \eqref{eq:def-Cp} are continuous in $p$. The infimum is positive, so its reciprocal is also continuous, and hence $C(p)$ is continuous. By compactness of $K$, we can now choose one constant
\begin{equation}\label{eq:uniform-C}
C:=\max_{p\in K}C(p)<\infty.
\end{equation}
This gives the uniform norm comparison
\begin{equation}
\label{eq:bilipschitz}
\frac{1}{C}||v||_2\leq \|v\|_{g_p} \le C\|v\|_2
\qquad (\forall p\in K)
\end{equation}

Next, we use this constant to compare the Riemannian and Euclidean lengths of the selected geodesics. For $x,y\in U$, the selected geodesic $\gamma_{x,y}$ lies in $U\subset K$. Integrating \eqref{eq:bilipschitz} along this geodesic gives
\begin{equation}
\label{eq:bilipschitz_d}
\begin{aligned}
d(x,y)&=\int_0^1 \|\dot\gamma_{x,y}(t)\|_{g_{\gamma_{x,y}(t)}}\,dt
\le C\int_0^1 \|\dot\gamma_{x,y}(t)\|_2\,dt
= C\, d^{\iso}_{\R^d}(x,y),\\
d^{\iso}_{\R^d}(x,y)&=\int_0^1 \|\dot\gamma_{x,y}(t)\|_2\,dt
\le C\int_0^1 \|\dot\gamma_{x,y}(t)\|_{g_{\gamma_{x,y}(t)}}\,dt
= C\,d(x,y).
\end{aligned}
\end{equation}

We now choose $\hat r_{p_*}$. Choose $0<R<r_{p_*}/4$ (within the injectivity radius of $\exp_p$ for every $p\in\overline{B_{r_{p_*}/4}(p_*)}$), and set $\hat r_{p_*}=R/(2C)$.

First note that $B^{\iso}_{\hat r_{p_*}/2}(p_*)\subset B_{r_{p_*}/4}(p_*)$. Indeed, by \eqref{eq:bilipschitz}, the Euclidean length of a selected geodesic from $p_*$ to $\partial B_{r_{p_*}/4}(p_*)$ is at least $r_{p_*}/(4C)$. For $p\in B^{\iso}_{\hat r_{p_*}/2}(p_*)$, we have $d^{\iso}(p,p_*)<\hat r_{p_*}/2=R/(4C)<r_{p_*}/(4C)$, so $p$ cannot lie outside $B_{r_{p_*}/4}(p_*)$.

For $p\in B^{\iso}_{\hat r_{p_*}/2}(p_*)$ and $v\in T_p\mathcal{M}$ with $0<\|v\|_2<\hat r_{p_*}$, the geodesic segment $\gamma_v(t)=\exp_p(tv)$, $0\le t\le R/\|v\|_g$, lies in $B_{r_{p_*}/2}(p_*)$ by the triangle inequality:
\begin{equation}\label{eq:iso-domain-triangle}
d(p_*,\gamma_v(t))\le d(p_*,p)+t\|v\|_g<r_{p_*}/4+R<r_{p_*}/2.
\end{equation}
Applying \eqref{eq:bilipschitz_d} to $p$ and $\gamma_v(R/\|v\|_g)$, whose Riemannian distance is $R$, shows that this segment has Euclidean length at least $R/C$.

Since $\|v\|_2<\hat r_{p_*}<R/C$, this Euclidean length is attained uniquely along $\gamma_v(t)$ for some $0<\lambda_p(v)<R/\|v\|_g$. By \eqref{eq:irg-iso-exp}, $\exp_p^{\iso}(v)=\gamma_v(\lambda_p(v))$ is well defined, and \eqref{eq:iso-domain-triangle} gives
\[
\begin{aligned}
d\bigl(p_*,\exp^{\iso}_p(v)\bigr)
&\le d(p_*,p)+\lambda_p(v)\|v\|_g\\
&<r_{p_*}/4+R<r_{p_*}/2.
\end{aligned}
\]
Hence $\exp_p^{\iso}(v)\in B_{r_{p_*}/2}(p_*)\subset U$, proving the required containment. For $v=0$, the endpoint is $p\in U$.

Injectivity follows from injectivity of $\exp_p$ on the $g_p$-ball of radius $R$: equal iso-exponential endpoints give $\lambda_p(v)v=\lambda_p(w)w$. For nonzero $v,w$, this puts them on the same positive ray, and the Euclidean length to their common endpoint equals both $\|v\|_2$ and $\|w\|_2$, so $v=w$. A nonzero vector cannot have endpoint $p$ in this normal domain.

Finally, strong geodesic convexity of $U$ gives a unique minimizing $g$-geodesic between any two of these endpoints. Reparametrizing it by Euclidean arclength defines the corresponding iso-logarithms and iso-parallel transports unambiguously. Taking the base point to be $p_*$ gives the final assertion of the lemma.
\end{proof}

\subsection{Proof of Proposition~\ref{prop:iso_connection_for_pullback}}
\begin{proof}
Since $\varphi$ is invertible, let $\psi = \varphi^{-1}$. Then
\[
\gamma_v(s)=\psi(\varphi(p)+s\,d\varphi_p(v))
\]
\[
\dot\gamma_v(s)
=
d\psi_{\varphi(p)+s\,d\varphi_p(v)}d\varphi_p(v)
=
(d\varphi_{\gamma_v(s)})^{-1}d\varphi_p(v) 
\]
We want to use (\ref{eq:purt_decomp}). Since
\[
\left.\frac{d}{ds}\|\dot\gamma_v(s)\|_2\right|_{s=0}
=
\left.
\frac{1}{2\|\dot\gamma_v(s)\|_2}
\frac{d}{ds}\|\dot\gamma_v(s)\|_2^2
\right|_{s=0}
=
\frac{\langle \ddot\gamma_v(0),\dot{\gamma}_v(0)\rangle_2}{\|\dot\gamma_v(0)\|_2}
\]
and $\dot\gamma_v(0)=v$, it remains to compute $\ddot\gamma_v(0)$. Differentiating the expression for $\dot\gamma_v(s)$ gives
\[
\ddot\gamma_v(0)
=
\left(\partial_{\dot\gamma_v(0)}(d\varphi_x)^{-1}\right)_p d\varphi_p(v)
=
\big(\partial_v J^{-1}_x\big)_p J_p[v]
\]
Hence
\[
\left.\frac{d}{ds}\|\dot\gamma_v(s)\|_2\right|_{s=0}
=
\frac{
\big\langle \big(\partial_v J^{-1}_x\big)_p J_p[v],v\big\rangle_2
}{
\|v\|_2
}
\]
Substituting this into \eqref{eq:purt_decomp} yields
\[
\nabla^{\iso}_v X
=
\nabla_v X
+
\frac{
\big\langle \big(\partial_v J^{-1}\big)_p J_p[v],v\big\rangle_2
}{
\|v\|_2^2
}
X(p) \qedhere
\]
\end{proof}

\subsection{Proofs and calculations for Subsection~\ref{subsec:pullback-newton-updates}}

Recall that $y(z)=y_0+Bz$ and $x(z)=\psi(y(z))$, where $\psi=\varphi^{-1}$ and $B^TB=I_m$.
The tangent frame and its Euclidean Gram matrix are
\[
U(z)=Dx(z)=D\psi_{y(z)}B,
\qquad
G(z)=U(z)^TU(z).
\]
Since $D\varphi_{x(z)}U(z)=B$, the pullback metric $g=\varphi^*h$ and the Euclidean metric $h$
satisfy, for all $a,c\in\R^m$,
\[
g_{x(z)}\big(U(z)a,U(z)c\big)=(Ba)^T(Bc)=a^Tc,
\qquad
h_{x(z)}\big(U(z)a,U(z)c\big)=a^TG(z)c.
\]

\subsubsection{Gradient field calculations}\label{app:pullback-gradient-fields}
We derive the RN and IRN gradient fields and their norms. Fix $z$ and
write $p=x(z)$, $U=U(z)$, and $G=G(z)$. For
$f(x)=\tfrac12\|Ax-b\|_2^2$, we have
$df_p[v]=v^Tw$, where $w=A^T(Ap-b)$.

Write $X_{\mathrm{RN}}(p)=Uq$ and $X_{\mathrm{IRN}}(p)=U\xi$.
The Riemannian gradient represents $df_p$ in the metric $g$, and the
projected gradient satisfies $w-U\xi\perp T_p\M$ in the Euclidean
metric. Pairing with $Ua$ for every $a\in\R^m$ gives
\begin{align*}
a^Tq &= g_p(Uq,Ua)=df_p[Ua]=a^TU^Tw,\\
a^TG\xi &= \langle Ua,U\xi\rangle_2
         =\langle Ua,w\rangle_2=a^TU^Tw.
\end{align*}
Thus $q=U^Tw=\nabla_z(f\circ x)(z)$ and $\xi=G^{-1}q$,
since $U$ has full column rank. The same calculation for any ambient
vector gives $P_p=UG^{-1}U^T$.

The metric identities also give
\[
\|X_{\mathrm{RN}}(p)\|_g=\|q\|_2,
\qquad
\|X_{\mathrm{IRN}}(p)\|_2=\|U\xi\|_2=\sqrt{\xi^TG\xi}.
\]
This proves \eqref{X_RN}, \eqref{X_IRN}, and
\eqref{eq:rn-irn-field-norms}.\qed

\subsubsection{Newton direction calculations}\label{app:pullback-newton-directions}
We derive the coordinate Newton equations, compute the speed
correction, and use the decoded ray to obtain both updates.

In the parallel pullback frame $U$, the ordinary covariant derivative
of $X(x(z))=U(z)\eta(z)$ along $U(z)a$ has coefficients $D\eta(z)[a]$.
For IRN, the iso-connection adds $c_z(a)\xi(z)$, where
$c_z(a)=c_{x(z)}(U(z)a)$. Equating the derivative coefficients to those
of the negative field gives
\begin{align*}
J_q(z)a_{\mathrm{RN}}&=-q(z),\\
J_\xi(z)a_{\mathrm{IRN}}+c_z(a_{\mathrm{IRN}})\xi(z)&=-\xi(z).
\end{align*}
This proves \eqref{eq:RN-coordinate-equation} and
\eqref{eq:IRN_newton_equation}. Appendix~\ref{app:coordinate-jacobians}
gives the two Jacobians.

For the speed correction, the $g$-geodesic with initial velocity
$U(z)a$ is $\gamma_a(s)=x(z+sa)$. Its Euclidean speed is
$\nu(s)=\|U(z+sa)a\|_2$. For $a\ne0$, the logarithmic derivative of
this speed gives
\[
c_z(a)=\frac{\nu'(0)}{\nu(0)}
=\frac{\langle\gamma_a''(0),U(z)a\rangle_2}{\|U(z)a\|_2^2}.
\]
With $c_z(0)=0$, this proves \eqref{eq:cz-coordinate}.

For the updates, RN evaluates its ray at $s=1$, giving
$z_{k+1}=z_k+a_{\mathrm{RN}}$. IRN evaluates its ray at the rescaled
time $\lambda_{z_k}(a_{\mathrm{IRN}})$, giving
$z_{k+1}=z_k+\lambda_{z_k}(a_{\mathrm{IRN}})a_{\mathrm{IRN}}$.
These are \eqref{eq:RN-z-update} and \eqref{eq:IRN-z-update}.
By definition of the iso-exponential,
\[
\int_0^{\lambda_z(a)}\|U(z+sa)a\|_2\,ds=\|U(z)a\|_2.
\]
We set $\lambda_z(0)=1$ for the zero step. This proves
\eqref{eq:iso-exp-coordinate-scaling}.\qed

\subsubsection{Coefficient Jacobians}\label{app:coordinate-jacobians}

We compute both Newton Jacobians by differentiating $q=U^Tw$, $G=U^TU$,
and $G\xi=q$, where $w=A^T(Ax(z)-b)$. Suppressing the argument $z$, we obtain
\begin{align}
\label{eq:Dq-directional}
J_q[a]&=(DU[a])^Tw+U^TA^TAUa,\\
\label{eq:DG-directional}
DG[a]&=(DU[a])^TU+U^TDU[a],\\
\label{eq:Dxi-directional}
GJ_\xi[a]&=J_q[a]-DG[a]\,\xi,
\end{align}
where the frame derivative is
\begin{equation}\label{eq:DU-directional}
DU(z)[a]=\left.\frac{d}{ds}\bigl(D\psi_{y(z)+sBa}B\bigr)\right|_{s=0}.
\end{equation}
Taking $a$ to be the $j$-th coordinate vector gives the $j$-th columns
of $J_q$ and $J_\xi$.

\subsubsection{Split implementation and projected-nullspace solve}\label{app:pullback-split-implementation}
How can we solve the iso-Newton equation using an ordinary Newton
solve, and what can we do if its Jacobian is singular? Fix $z$ and
write $J_\xi=J_\xi(z)$ and $\xi=\xi(z)$. The iso-Newton equation is
\begin{equation}\label{eq:iso-newton-solver-equation}
\mathcal T_z(a):=J_\xi a+c_z(a)\xi=-\xi.
\end{equation}
Both methods use signed homogeneity, $c_z(ta)=t\,c_z(a)$ for $t\in\R$.
The split method first solves an ordinary Newton equation and then
rescales the solution.

\begin{proposition}[Split implementation]
\label{prop:split-implementation}
Suppose $J_\xi$ is invertible and set $a_0=-J_\xi^{-1}\xi$.
If $1-c_z(a_0)\ne0$, the unique iso-Newton direction is
\begin{equation}\label{eq:split-direction}
a_{\mathrm{IRN}}=\frac{a_0}{1-c_z(a_0)}.
\end{equation}
\end{proposition}

\begin{proof}
Multiplying the iso-Newton equation by $J_\xi^{-1}$ gives
$a=(1+c_z(a))a_0$. If $a_0=0$, this gives $a=0$. Otherwise $a=ta_0$,
and homogeneity gives $t(1-c_z(a_0))=1$. This yields
\eqref{eq:split-direction}.
\end{proof}

The iso-Newton equation can have a unique solution even when $J_\xi$
is singular, as Example~\ref{ex:singular-split} shows. Both MNIST IRN
variants use the following solver, which first finds the direction by
projection and then determines its scale.

\begin{proposition}[Projected-nullspace solve]
\label{prop:projected-nullspace}
Suppose $\xi\ne0$ and the columns of $Q_\perp$ form an orthonormal
basis of $\xi^\perp$. Assume $\operatorname{rank}(Q_\perp^T J_\xi)=m-1$.
Let $u\ne0$ span the kernel of $Q_\perp^T J_\xi$ and write
$J_\xi u=\beta\xi$. If $\beta+c_z(u)\ne0$, the unique solution of
\eqref{eq:iso-newton-solver-equation} is
\[
a_{\mathrm{IRN}}=-\frac{u}{\beta+c_z(u)}.
\]
If the denominator vanishes, the equation has no solution.
\end{proposition}

\begin{proof}
Multiplying the equation by $Q_\perp^T$ removes both terms along $\xi$,
leaving $Q_\perp^T J_\xi a=0$. Thus $a=tu$. Substituting into the
full equation and using homogeneity gives
\[
t\bigl(\beta+c_z(u)\bigr)\xi=-\xi.
\]
Since $\xi\ne0$, this determines $t$ when the denominator is nonzero
and gives a contradiction otherwise.
\end{proof}

At $\xi=0$, the equation reduces to $J_\xi a=0$. The zero step is unique
exactly when $J_\xi$ is invertible.

For $\xi\ne0$, the assumptions of Proposition~\ref{prop:split-implementation}
imply those of Proposition~\ref{prop:projected-nullspace}. Invertibility of
$J_\xi$ gives $\operatorname{rank}(Q_\perp^T J_\xi)=m-1$, and taking
$u=a_0$ gives $\beta=-1$. The projected denominator is then
$-(1-c_z(a_0))\ne0$, and the projected formula reduces to the split
formula. More generally, under the projected rank condition,
$\ker J_\xi\subseteq\operatorname{span}\{u\}$, so $J_\xi$ is singular
exactly when $\beta=0$. In that case, the correction $c_z(u)\xi$
supplies the component along $\xi$, and $c_z(u)\ne0$ still gives a
unique step.

\begin{example}[A singular split system]
\label{ex:singular-split}
Take $A=B=I_2$, $y_0=0$, $b=(-1,-1)^T$, and
\[
\psi(s,t)=\left(s+\tfrac12s^2+\tfrac13s^3,\ e^{s/2}t\right).
\]
The first coordinate is strictly increasing and onto, with derivative $1+s+s^2>0$.
Once $s$ is fixed, the second coordinate determines $t$, so $\psi$ is a global diffeomorphism.

At $z=0$, $U(0)=I_2$ and $\xi(0)=(1,1)^T$.
Differentiating $U(ra)\xi(ra)=x(ra)-b$ at $r=0$ gives
\[
\begin{aligned}
J_\xi(0)a
&=a-\left.\frac{d}{dr}\bigl(U(ra)\xi(0)\bigr)\right|_{r=0}\\
&=a-\bigl(a_1,(a_1+a_2)/2\bigr)^T
=\bigl(0,(a_2-a_1)/2\bigr)^T.
\end{aligned}
\]
For the curve $\gamma_a(r)=\psi(ra)$, differentiating its two coordinates gives
$\gamma_a'(0)=a$ and $\gamma_a''(0)=(a_1^2,a_1a_2)^T$.
The speed correction is therefore $c_0(a)=a_1$.
The split equation is inconsistent because $J_\xi(0)a$ has zero first component.
The projected equation gives $a_1=a_2$, so we may take $u=(1,1)^T$.
Then $\beta=0$ and $c_0(u)=1$, giving $a_{\mathrm{IRN}}=(-1,-1)^T$.
The full operator is $\mathcal T_0(a)=\bigl(a_1,(a_1+a_2)/2\bigr)^T$, which is bijective.
\end{example}

\subsection{Proofs of the results in Subsection~\ref{subsec:one-dimensional-comparison}}

\subsubsection{One-dimensional Newton direction calculations}\label{app:one-dimensional-newton-direction}
We compute the scalar directions used in Proposition~\ref{prop:one-dimensional-rn-irn-newton}.
In one dimension, $q=F$ and $\xi=F/S$. Differentiating the objective gives
\[
\begin{aligned}
F(z)&=\langle Ax'(z),Ax(z)-b\rangle_2,\\
F'(z)&=\|Ax'(z)\|_2^2+\langle Ax''(z),Ax(z)-b\rangle_2.
\end{aligned}
\]
The RN equation gives, whenever $F'(z)\ne0$,
\begin{equation}\label{eq:exact-1d-rn-direction}
a_{\mathrm{RN}}=-\frac{F(z)}{F'(z)}.
\end{equation}

For IRN, the speed along $x(z+sa)$ is $|a|\sqrt{S(z+sa)}$. Its
logarithmic derivative at $s=0$ gives $c_z(a)=aS'(z)/(2S(z))$,
where $S'(z)=2\langle x'(z),x''(z)\rangle_2$. Differentiating
$\xi=F/S$ and adding the correction gives
\[
S(z)\bigl(\xi'(z)a+c_z(a)\xi(z)\bigr)
=\left(F'(z)-\frac{F(z)S'(z)}{2S(z)}\right)a.
\]
Equating this to $-F(z)$ yields, whenever the denominator is nonzero,
\begin{equation}\label{eq:exact-1d-irn-direction}
a_{\mathrm{IRN}}=-\frac{F(z)}{F'(z)-F(z)S'(z)/(2S(z))}.
\end{equation}
The one-dimensional experiments use this scalar solve directly.

\subsubsection{One-dimensional interpretation of RN and IRN}\label{app:one-dimensional-interpretation}
\begin{proof}[Proof of Proposition~\ref{prop:one-dimensional-rn-irn-newton}]
By definition of the iso-exponential, the signed arclength step is
\begin{equation}\label{eq:iso-exp-arclength-displacement}
\rho(z^{\mathrm{IRN}})-\rho(z)=\sqrt{S(z)}\,a_{\mathrm{IRN}}.
\end{equation}
Its length is $\sqrt{S(z)}\,|a_{\mathrm{IRN}}|$, and its sign is the
sign of $a_{\mathrm{IRN}}$ because $\rho'(z)=\sqrt{S(z)}>0$.

To identify this step, differentiate $Y(\rho(z))=F(z)/\sqrt{S(z)}$
using $d/d\rho=S^{-1/2}d/dz$. This gives
\begin{equation}\label{eq:Y-rho-derivative}
Y'(\rho(z))
=\frac{1}{S(z)}\left(F'(z)-\frac{F(z)S'(z)}{2S(z)}\right).
\end{equation}
The scalar direction \eqref{eq:exact-1d-irn-direction} therefore gives
\[
\sqrt{S(z)}\,a_{\mathrm{IRN}}=-\frac{Y(\rho(z))}{Y'(\rho(z))}.
\]
The nonzero-denominator condition ensures $Y'(\rho(z))\ne0$.
If the resulting arclength lies in $\rho(I)$, the strictly increasing
map $\rho$ gives a unique endpoint in $I$. RN adds $a_{\mathrm{RN}}$
directly in $z$, giving $z^{\mathrm{RN}}=z-F(z)/F'(z)$ whenever
$F'(z)\ne0$ and the endpoint lies in $I$.
\end{proof}

\subsubsection{One-dimensional quadratic error comparison}\label{app:one-dimensional-quadratic-error}
\begin{proof}[Proof of Proposition~\ref{prop:quadratic-error-comparison}]
We use the same scalar Newton expansion for both methods, then
convert the IRN endpoint from arclength back to $z$. For a $C^3$
scalar field $\mathcal F$ with a simple zero $t_*$, Taylor expansion
at $t_*$ gives
\[
t^+-t_*=\frac{(t-t_*)\mathcal F'(t)-\mathcal F(t)}{\mathcal F'(t)}
=\frac{\mathcal F''(t_*)}{2\mathcal F'(t_*)}(t-t_*)^2+O(|t-t_*|^3).
\]
For RN, take $\mathcal F=F$ and $t=z$. With $\epsilon=z-z_*$, this gives
\[
z^{\mathrm{RN}}-z_*=
\frac{F''(z_*)}{2F'(z_*)}\epsilon^2+O(|\epsilon|^3),
\]
which proves \eqref{eq:rn-quadratic-error}.

For IRN, take $\mathcal F=Y$ and $t=\rho$. At the root $\rho(z_*)=0$,
evaluate \eqref{eq:Y-rho-derivative} and differentiate once more using
$d/d\rho=S^{-1/2}d/dz$. Since $F(z_*)=0$,
\begin{align*}
Y'(0)&=\frac{F'(z_*)}{S(z_*)},\\
Y''(0)&=\frac{1}{S(z_*)^{3/2}}
\left(F''(z_*)-\frac{3F'(z_*)S'(z_*)}{2S(z_*)}\right).
\end{align*}
Now $\rho(z)=\sqrt{S(z_*)}\,\epsilon+O(\epsilon^2)$, so the Newton
endpoint in arclength is
\[
\rho(z^{\mathrm{IRN}})
=\frac{Y''(0)}{2Y'(0)}S(z_*)\,\epsilon^2+O(|\epsilon|^3).
\]
To return to $z$, substitute this endpoint for $r$ in the expansion
$\rho^{-1}(r)=z_*+r/\sqrt{S(z_*)}+O(r^2)$. The inverse-map remainder is
$O(\epsilon^4)$ because the arclength endpoint is $O(\epsilon^2)$.
Inserting the root derivatives then gives
\[
z^{\mathrm{IRN}}-z_*
=\left(\frac{F''(z_*)}{2F'(z_*)}
-\frac{3S'(z_*)}{4S(z_*)}\right)\epsilon^2+O(|\epsilon|^3).
\]
This proves \eqref{eq:irn-quadratic-error}. Comparing the magnitudes of
the two coefficients gives the stated criterion.
\end{proof}

\subsection{Proofs and example verifications for Subsection~\ref{subsec:higher-dimensional-analysis}}

\subsubsection{Enneper calculations}\label{app:enneper-calculations}
\begin{proof}[Proof of Proposition~\ref{prop:enneper-one-step}]
We show that both Newton directions are radial, then compute the two
endpoints using the one-dimensional formulas in
Subsubsection~\ref{subsec:one-dim-interpretation}.

For $r=\|z\|_2>0$, the field formulas \eqref{X_RN} and \eqref{X_IRN}
in Subsubsection~\ref{subsubsec:rn-irn-gradient-fields} give
\begin{align*}
q(z)&=\nabla_z f(z)=k(r)z,
&k(r)&=(1+r^2/3)(1+r^2),\\
\xi(z)&=G(z)^{-1}q(z)=\frac{k(r)}{(1+r^2)^2}z.
\end{align*}

We now check that both Newton steps align with $z$. For a field of the
form $h(r)z$, both factors vary along $z+ta$. The product rule gives
\[
\left.\frac{d}{dt}\bigl[h(\|z+ta\|_2)(z+ta)\bigr]\right|_{t=0}
=\underbrace{h'(r)\frac{z^\top a}{r}\,z}_{\text{along }z}
+\underbrace{h(r)a}_{\text{along }a}.
\]
For IRN, take $h(r)=k(r)/(1+r^2)^2$. Substituting this derivative into
$D\xi(z)[a]+c_z(a)\xi(z)=-\xi(z)$ gives
\[
h'(r)\frac{z^\top a}{r}\,z+h(r)a+c_z(a)h(r)z=-h(r)z.
\]
Projecting onto $z^\perp$
leaves $h(r)a_\perp=0$, where $a_\perp$ is the component of $a$
orthogonal to $z$. Since $h(r)>0$, we have $a_\perp=0$. The same
reasoning holds for RN.

Since $g=I$ in the $z$-coordinates, the geodesic from $x(z)$ to $x(0)$
is $s\mapsto x(sz/r)$, from $s=r$ to $s=0$.
The speed of this curve is $1+s^2$, so signed arclength from the origin
is $\rho(s)=s+s^3/3$ and the restricted objective is $f=\rho^2/2$.

For IRN, the scalar field is $Y(\rho)=\rho$, so the arclength update
$\rho-Y(\rho)/Y'(\rho)$ gives zero. For RN, the scalar field is
$F(s)=\rho(s)\rho'(s)=s\,k(s)$. Since $k(s)$ and $k'(s)$ are positive
for $s>0$, we have $F'(s)>F(s)/s>0$. Hence the RN endpoint
$s-F(s)/F'(s)$ lies strictly between $0$ and the starting coordinate
$s=r$.
\end{proof}

\subsubsection{Common invariant line calculations}\label{app:common-line-calculations}
We show that both methods first reach $v=0$, then compute their updates
along that line.

For $R>0$, the surface is parametrized by
\[
x_R(u,v)=\bigl(\sinh u,\ R(1-\cos v),\ R\sin v,\ v\bigr).
\]
We extend it to a global diffeomorphism by adding two coordinates,
\[
\begin{aligned}
\psi_R(u,v,w_1,w_2)
&=\bigl(\sinh u,\ w_1+R(1-\cos v),\ w_2+R\sin v,\ v\bigr),\\
\psi_R^{-1}(x)
&=\bigl(\operatorname{arsinh}x_1,\ x_4,\
x_2-R(1-\cos x_4),\ x_3-R\sin x_4\bigr).
\end{aligned}
\]
Restricting to $w_1=w_2=0$ gives $x_R$, with pullback metric $g=I_2$
in $(u,v)$. The Gram matrix is $G=\diag(\cosh^2u,R^2+1)$.

The ambient objective is
$f(x)=\tfrac12[(x_1+x_2)^2+x_2^2+2x_3^2+x_4^2]$.
Substituting $x_R$ simplifies the restricted objective to
\[
f(u,v)=\tfrac12\sinh^2u+R(\sinh u+2R)(1-\cos v)+\tfrac12v^2.
\]

\vspace{1pt}
\noindent\textbf{Common first step.}
We want the first step to change only $v$. Since $q_u=f_u$ and
$\xi_u=f_u/\cosh^2u$, the $u$-components of the Newton equations are
\[
\begin{aligned}
\mathrm{RN}\qquad &Df_u[a]=-f_u,\\
\mathrm{IRN}\qquad
&D\!\left(\frac{f_u}{\cosh^2u}\right)[a]
+c_z(a)\frac{f_u}{\cosh^2u}=-\frac{f_u}{\cosh^2u}.
\end{aligned}
\]
At a point where $f_u=0$, the iso correction and the term from
differentiating $1/\cosh^2u$ both vanish. The IRN equation then reduces
to the same condition as RN,
\[
Df_u[a]=f_{uu}a_u+f_{uv}a_v=0.
\]
So we seek a start where $f_u=f_{uv}=0$ and $f_{uu}>0$.
These conditions force $a_u=0$.

Choose $u_0=-\operatorname{arsinh}(2R)$. This makes
$f(u_0,v)=2R^2+\tfrac12v^2$ quadratic in $v$. Now choose $v=\pi$.
From
\[
f_u=\cosh u\,[\sinh u+R(1-\cos v)],
\qquad f_{uv}=R\cosh u\sin v,
\]
we see why $\pi$ works. The bracket is $-2R+2R=0$ and $\sin\pi=0$.
At the same point, $f_{uu}=\cosh^2u_0>0$.

Thus both first steps keep $u=u_0$. On this slice, $f_v=v$ and the
decoded speed in $v$ is constant. The two directions are therefore
$a_v=-\pi$, and both updates reach $(u_0,0)$. The physical distance
from this common endpoint to the origin is $2R$, which is how $R$
controls the starting error for the refinement.

\vspace{1pt}
\noindent\textbf{Refinement on $v=0$.}
On $v=0$, we have $f_v=f_{vu}=0$ and $f_{vv}=1+R(\sinh u+2R)\ge1$
for $u\in[u_0,0]$. Applying the same component argument in $v$ gives
$a_v=0$ for both methods.

Having confined the steps to $v=0$, we apply the one-dimensional
formulas from Subsubsection~\ref{subsec:one-dim-interpretation}.
On this line, the signed arclength from the origin is $\rho=\sinh u$,
and the restricted objective is $f=\tfrac12\rho^2$.

IRN applies Newton's method to $Y(\rho)=\rho$, giving
$\rho^+=\rho-Y(\rho)/Y'(\rho)=0$. One refinement reaches the origin.
RN applies Newton's method to $F(u)=\sinh u\cosh u$, giving
\[
u^+=u-\frac{F(u)}{F'(u)}=u-\tfrac12\tanh(2u).
\]
This proves \eqref{eq:common-line-newton-updates}. For $u<0$, the RN
increment is positive and smaller than both $|u|$ and $1/2$. It falls
short of the origin and keeps the iterates in $[u_0,0)$. Their limit
is a fixed point of the update, so it is zero.

\vspace{1pt}
\noindent\textbf{RN step bound.}
Finally, we show that RN can require arbitrarily many refinements for
a fixed tolerance. Indeed, to reach $|\sinh u_n|\le\tau<2R$, RN must
advance at least $\operatorname{arsinh}(2R)-\operatorname{arsinh}(\tau)$
in $u$. Since each increment is less than $1/2$, this requires
\begin{equation}\label{eq:common-line-rn-step-bound}
n>2\bigl[\operatorname{arsinh}(2R)-\operatorname{arsinh}(\tau)\bigr]
\end{equation}
refinements after the common first step. For fixed $\tau>0$, the lower
bound grows without bound as $R$ increases.

\subsubsection{Higher-dimensional local error expansion}\label{app:higher-dimensional-local-error-proof}
\begin{proof}[Proof of Proposition~\ref{prop:higher-dimensional-local-error}]
As in the one-dimensional case, we expand the error after one Newton
update. We compute the RN error first. For IRN, we use the ordinary
Newton step for $\xi$ as a reference and compute the correction to
its endpoint.

\vspace{1pt}
\noindent\textbf{The RN error.}
Write $e=z-z_*$. Differentiating $G\xi=q$ at $z_*$ gives
$D\xi(z_*)=G_*^{-1}Dq(z_*)$. The RN equation and Taylor expansion of
$q(z-e)=0$ give
\[
Dq(z)[e+a_{\mathrm{RN}}]
=Dq(z)[e]-q(z)
=\tfrac12 D^2q(z_*)[e,e]+O(\|e\|_2^3).
\]
Applying the inverse Jacobian gives
$e+a_{\mathrm{RN}}=\mathcal R(e)+O(\|e\|_2^3)$, which proves
\eqref{eq:RN-higher-dimensional-error} with
\eqref{eq:RN-higher-dimensional-coefficient}.

\vspace{1pt}
\noindent\textbf{The ordinary step for $\xi$.}
Let $a_0$ solve $D\xi(z)[a_0]=-\xi(z)$. We expand $e+a_0$ by comparing
the two Newton equations. Differentiating $G\xi=q$ along $a_0$ and using
$G(z)D\xi(z)[a_0]=-q(z)$ gives
\[
Dq(z)[a_0-a_{\mathrm{RN}}]=DG(z)[a_0]\xi(z).
\]
Both factors on the right are $O(\|e\|_2)$, so
$a_0-a_{\mathrm{RN}}=O(\|e\|_2^2)$ and $a_0=-e+O(\|e\|_2^2)$.
Substituting this and $\xi(z)=G_*^{-1}Dq(z_*)[e]+O(\|e\|_2^2)$ gives
\[
e+a_0
=\mathcal R(e)
-(Dq(z_*))^{-1}DG_*[e]G_*^{-1}Dq(z_*)[e]
+O(\|e\|_2^3).
\]

\vspace{1pt}
\noindent\textbf{The IRN endpoint correction.}
The split formula \eqref{eq:split-direction} gives
\[
a_{\mathrm{IRN}}=\frac{a_0}{1-c_z(a_0)}.
\]
By homogeneity, $c_z(a_0)=O(\|e\|_2)$, so the denominator is positive
near $z_*$. The IRN endpoint is therefore
\[
z+\lambda_z(a_{\mathrm{IRN}})a_{\mathrm{IRN}}=z+\mu a_0,
\qquad
\mu=\frac{\lambda_z(a_{\mathrm{IRN}})}{1-c_z(a_0)}.
\]
We claim that
\[
(\mu-1)a_0=\tfrac12c_*(e)e+O(\|e\|_2^3).
\]
Adding this correction to the expansion of $e+a_0$ gives
\[
z^{\mathrm{IRN}}-z_*=(e+a_0)+(\mu-1)a_0
=\mathcal I(e)+O(\|e\|_2^3),
\]
which proves \eqref{eq:IRN-higher-dimensional-error} with
\eqref{eq:IRN-higher-dimensional-coefficient}. The leading terms
are homogeneous of degree two. It remains to prove the correction
estimate.

\vspace{1pt}
\noindent\textbf{Proof of the correction estimate.}
For small $e\ne0$, set $\nu(s)=\|U(z+sa_0)a_0\|_2$.
In the defining arclength integral \eqref{eq:iso-exp-coordinate-scaling}
for $\lambda_z(a_{\mathrm{IRN}})$, substitute $s=t/(1-c_z(a_0))$.
Then $z+t a_{\mathrm{IRN}}=z+sa_0$, the upper bound becomes $\mu$,
and the factor in $dt=(1-c_z(a_0))\,ds$ cancels the rescaling of
$a_{\mathrm{IRN}}$. Thus
\[
\int_0^\mu \nu(s)\,ds
=\|U(z)a_{\mathrm{IRN}}\|_2
=\frac{\nu(0)}{1-c_z(a_0)}.
\]

Divide by $\nu(0)$. The ratio $\nu(s)/\nu(0)$ has value $1$ and
derivative $c_z(a_0)$ at $s=0$. To bound its second derivative, factor
out $\|a_0\|_2$ from both speeds. Full rank bounds the resulting
denominator away from zero, and differentiating twice along
$z+sa_0$ gives two factors of $a_0$. Hence
\[
\frac{\nu(s)}{\nu(0)}
=1+s\,c_z(a_0)+O(\|e\|_2^2),\qquad 0\le s\le2.
\]
The ratio is uniformly close to $1$, so $\mu\in(0,2)$ for small $e$.
Integrating to $s=1$ and subtracting from the integral to $\mu$ gives
\[
\int_1^\mu\frac{\nu(s)}{\nu(0)}\,ds
=\frac{1}{1-c_z(a_0)}
-\bigl(1+\tfrac12c_z(a_0)+O(\|e\|_2^2)\bigr)
=\tfrac12c_z(a_0)+O(\|e\|_2^2).
\]
The left side equals $(\mu-1)(1+O(\|e\|_2))$, so
$\mu-1=\tfrac12c_z(a_0)+O(\|e\|_2^2)$. Finally, compare
$a_0/\|e\|_2$ with $-e/\|e\|_2$ at the nearby base points $z$ and
$z_*$. Smoothness near unit directions and signed homogeneity give
$c_z(a_0)=-c_*(e)+O(\|e\|_2^2)$. Multiplying the expansion of $\mu-1$
by $a_0=-e+O(\|e\|_2^2)$ proves the claim.
\end{proof}

\section{Details of the numerical experiments in Section~\ref{sec:numerical-experiments}}\label{app:numerical-experiment-details}

In this appendix, we give the calculations behind the comparisons on the
Banana and River curves, followed by the numerical settings and detailed
results for each experiment. For MNIST, we describe the shared inputs and
solver checks, explain how we timed refinement from the same starting
points, and compare the outcomes of the two IRN variants on the same images.

\subsection{Banana pullback geometry}\label{app:banana-experiments}

\subsubsection{Local comparison}\label{app:banana-local-details}
\begin{proof}[Proof of Proposition~\ref{prop:banana-local-comparison}]
The two observation matrices give different quadratic error coefficients
because they measure different parts of the tangent. For $x(z)=(az^2,z)$,
write $S(z)=1+4a^2z^2$ and $T(z)=\|Ax'(z)\|_2^2$. At the zero-residual
target, the RN and IRN coefficients are
\[
C_{\mathrm{RN}}=\tfrac34(\log T)'(z_*),
\qquad
C_{\mathrm{IRN}}=\tfrac34(\log(T/S))'(z_*).
\]
For $A=I_2$, we have $T=S$, so $C_{\mathrm{IRN}}=0$ and
$C_{\mathrm{RN}}=3S'(z_*)/(4S(z_*))$. For $A=\operatorname{diag}(0,1)$,
we have $T=1$, so $C_{\mathrm{RN}}=0$ and
$C_{\mathrm{IRN}}=-3S'(z_*)/(4S(z_*))$. The common term is
\[
\frac{3S'(z_*)}{4S(z_*)}=\frac{6a^2z_*}{1+4a^2z_*^2}.
\]
With vertical-only observation, $F(z)=z-z_*$, so RN reaches the target
in one step.
\end{proof}

\subsubsection{Distant-start comparison}\label{app:banana-distant-details}
\begin{proof}[Proof of Proposition~\ref{prop:banana-distant-start-comparison}]
We estimate one step from $z\to+\infty$. With $A=I_2$, the objective
derivative factors as
\begin{equation}\label{eq:banana-positive-F}
F(z)=(z-z_*)\bigl(1+2a^2z(z+z_*)\bigr).
\end{equation}
Thus $F(z)=2a^2z^3+O(z)$ and $F'(z)=6a^2z^2+O(1)$. The RN endpoint is
\begin{equation}\label{eq:banana-positive-rn-far-update}
z^{\mathrm{RN}}=z-\frac{F(z)}{F'(z)}\sim\frac23z.
\end{equation}

For IRN, we expand the two terms in the signed arclength update
\[
\rho(z^{\mathrm{IRN}})=\rho(z)-\frac{Y(\rho(z))}{Y'(\rho(z))}.
\]
Integrating the speed expansion
$\sqrt{S(z)}=2az+(4az)^{-1}+O(z^{-3})$ gives
\begin{equation}\label{eq:banana-positive-rho-asymptotic}
\rho(z)=az^2+\frac{\log z}{4a}+O(1).
\end{equation}
Meanwhile, $Y(\rho(z))=F(z)/\sqrt{S(z)}=az^2+O(1)$, and the chain rule gives
\[
Y'(\rho(z))=\frac{F'(z)}{S(z)}-\frac{F(z)S'(z)}{2S(z)^2}
=1+O(z^{-2}).
\]
Hence
\begin{equation}\label{eq:banana-positive-irn-displacement-asymptotic}
\frac{Y(\rho(z))}{Y'(\rho(z))}=az^2+O(1).
\end{equation}
The $az^2$ terms cancel, leaving
$\rho(z^{\mathrm{IRN}})=(4a)^{-1}\log z+O(1)$. This tends to $+\infty$.
Since $\rho(w)\sim aw^2$ as $w\to+\infty$, the endpoint satisfies
$z^{\mathrm{IRN}}=O(\sqrt{\log z})$.
\end{proof}

\noindent\textbf{Vertical-only overshoot.}
For $A=\operatorname{diag}(0,1)$, substitute $F(z)=z-z_*$ into the same
arclength Newton step. The signed displacement is
\begin{equation}\label{eq:banana-negative-irn-rho-step}
\rho(z^{\mathrm{IRN}})-\rho(z)
=-\frac{(z-z_*)S(z)^{3/2}}{1+4a^2zz_*}
\sim-\frac{2a}{z_*}z^3.
\end{equation}
For $a,z_*>0$, the magnitude of this negative displacement eventually
exceeds the distance $\rho(z)\sim az^2$ to the target, so the step passes it.

\subsubsection{Geometry and solver settings}\label{app:banana-experiment-settings}

The Banana map and its inverse are
\begin{equation}\label{eq:banana-full-diffeomorphism}
\varphi(x_1,x_2)=(x_1-ax_2^2,x_2),
\qquad
\psi(y_1,y_2)=(y_1+ay_2^2,y_2).
\end{equation}

\vspace{1pt}
\noindent\textbf{Settings.}
We use the Banana curve in \eqref{eq:banana-vertical-x-S} with $a=0.5$,
target $z_*=1$, and data $b=Ax(z_*)$.
Both methods take full Newton steps in float64.

\vspace{1pt}
\noindent\textbf{Stopping rules.}
We allow 40 steps for $A=I_2$ with $z_0=10$ or $100$, and 30 for the other
cases. At each finite current iterate, we check target recovery first, then
stationarity, and then the step budget. Either of the first two tests ends the run.
\begin{center}
\captionsetup{type=table}
\(\begin{array}{c|c|c}
 & \mathrm{RN} & \mathrm{IRN}\\ \hline
\text{Target} & |z-z_*|\le10^{-8} & |z-z_*|\le10^{-8}\\
\text{Stationarity} & |F(z)|/\sqrt{S(z)}\le10^{-10} & |F(z)|/\sqrt{S(z)}\le10^{-10}\\
\text{Small proposed step} & |z_{k+1}-z_k|\le10^{-13}
 & |z_{k+1}-z_k|\le10^{-13}.
\end{array}\)
\caption{Stopping thresholds for the Banana runs.}
\label{tab:banana-stopping-tests}
\end{center}
Here $z_{k+1}$ in the small-step row denotes the proposed endpoint.
The figures show the same target-error and projected-gradient diagnostics
used in these stopping tests.
The Newton step divides by $F'(z)$ for RN and by $Y'(\rho(z))$ for IRN in
signed arclength (Appendix~\ref{app:banana-distant-details}). To avoid dividing
by a near-zero derivative, we stop if its magnitude is at most $10^{-14}$.
After the finite-value checks, we apply the small-step test in
Table~\ref{tab:banana-stopping-tests} before the escape check and acceptance;
a small-step stop is recorded as stagnation. The escape guard stops the run
if either the latent or ambient norm of the proposal exceeds $10^{10}$.

\vspace{1pt}
\noindent\textbf{Iso-exponential solver.}
To compute the IRN endpoint, we bracket and bisect the scale $\lambda$ until
the arclength from $x(z)$ to $x(z+\lambda a_{\mathrm{IRN}})$ matches the
requested length $\sqrt{S(z)}|a_{\mathrm{IRN}}|$ to relative tolerance $10^{-8}$.

\subsubsection{Saved outcomes}

Table~\ref{tab:banana-saved-outcomes} lists all eight Banana cases shown in
Subsection~\ref{subsec:synthetic-data}.

\begin{table}[htbp]
\centering
\small
\begin{tabular}{@{}llrrl@{}}
\toprule
$A$ & $z_0$ & RN steps & IRN steps & IRN stopping reason \\
\midrule
$I_2$ & $10$ & $9$ & $3$ & Target \\
$I_2$ & $100$ & $15$ & $4$ & Target \\
$I_2$ & $10^3$ & $21$ & $4$ & Target \\
$I_2$ & $10^4$ & $26$ & $4$ & Target \\
$\operatorname{diag}(0,1)$ & $-1.0101010101010104$ & $1$ & $3$ & Escape guard \\
$\operatorname{diag}(0,1)$ & $1.8181818181818166$ & $1$ & $5$ & Target \\
$\operatorname{diag}(0,1)$ & $2.2222222222222214$ & $1$ & $5$ & Escape guard \\
$\operatorname{diag}(0,1)$ & $20$ & $1$ & $3$ & Scalar Jacobian guard \\
\bottomrule
\end{tabular}
\caption{Newton steps taken before stopping in the Banana cases.
RN reached the target in every case.}
\label{tab:banana-saved-outcomes}
\end{table}
\FloatBarrier

\subsection{River pullback geometry}\label{app:river-experiments}

\subsubsection{Local coefficient calculations}\label{app:river-local-coefficients}
We derive the River coefficients by separating the common speed factor.
Write $t=t_\eta(z)=\operatorname{arsinh}(z)/\eta$,
$H_\lambda(t)=1+\lambda\beta^2\cos^2t$, and $H=H_1$.
For $A=A_\lambda$, the tangent $x'(z)=t_\eta'(z)(\beta\cos t,1)$ gives
\begin{align}
\label{eq:river-ST}
S(z)&=t_\eta'(z)^2H(t),&
T(z)&=\frac{t_\eta'(z)^2H_\lambda(t)}{1+\lambda},\\
\label{eq:river-T-over-S}
\frac{T(z)}{S(z)}&=\frac{H_\lambda(t)}{(1+\lambda)H(t)}.
\end{align}
The common factor $t_\eta'(z)^2$ cancels from $T/S$.
Taking logarithmic derivatives of $T$ and $T/S$ at the zero-residual
target gives
\[
\begin{aligned}
C_{\mathrm{RN}}
&=\frac34\left[-\frac{2z}{1+z^2}
+t_\eta'(z)\frac{H_\lambda'(t)}{H_\lambda(t)}
\right]_{z=z_\star},\\
C_{\mathrm{IRN}}
&=\frac34\left[t_\eta'(z)
\left(\frac{H_\lambda'(t)}{H_\lambda(t)}
-\frac{H'(t)}{H(t)}\right)\right]_{z=z_\star},
\end{aligned}
\]
where $t_\eta'(z)=1/(\eta\sqrt{1+z^2})$ and
$H_\lambda'(t)=-\lambda\beta^2\sin(2t)$.

For $A=I_2$ and $A_1=I_2/\sqrt2$, the ratio $T/S$ is constant, so
$C_{\mathrm{IRN}}=0$. The two matrices give the same exact steps
because one objective is a constant multiple of the other.
In R2 with $\lambda=0$, the IRN coefficient also vanishes at
$t_\star=\pi/2$, where $H'(t_\star)=0$. In R3, the equations
$C_{\mathrm{RN}}=0$ and $C_{\mathrm{RN}}=-C_{\mathrm{IRN}}$ give the
weights $\lambda\approx0.5068052371$ and $\lambda\approx0.7454248975$,
respectively.

Table~\ref{tab:river-local-coefficients-full} gives the full set of local
coefficients and mean update counts used in the main-text comparison.

\begin{table}[H]
\centering
\begingroup
\small
\setlength{\tabcolsep}{3pt}
\begin{tabular}{c|l|rr|c|rr}
\hline
Case & Parameters & $C_{\mathrm{RN}}$ & $C_{\mathrm{IRN}}$ & $|C_{\mathrm{RN}}|\text{ vs }|C_{\mathrm{IRN}}|$ & \multicolumn{2}{c}{Mean updates}\\
 & & & & & RN & IRN\\
\hline
R1 & $A=I,\ z_\star=1$ & $0.637109$ & $0$ & IRN & $2.750$ & $2.125$\\
R2 & $\lambda=0,\ z_\star=\sinh(\pi/4)$ & $-0.742628$ & $0$ & IRN & $2.750$ & $2.500$\\
R2 & $\lambda=0,\ z_\star=0.5$ & $-0.600000$ & $2.182307$ & RN & $2.750$ & $3.375$\\
\hline
R3 & $\lambda=0$ & $-0.750000$ & $-1.387109$ & RN & $2.750$ & $3.125$\\
R3 & $\lambda=0.506805$ & $0$ & $-0.637109$ & RN & $2.250$ & $2.750$\\
R3 & $\lambda=0.745425$ & $0.318554$ & $-0.318554$ & equal & $2.500$ & $2.500$\\
R3 & $\lambda=0.8$ & $0.388626$ & $-0.248483$ & IRN & $2.625$ & $2.500$\\
R3 & $\lambda=1$ & $0.637109$ & $0$ & IRN & $2.750$ & $2.125$\\
\hline
\end{tabular}
\endgroup

\caption{Full River local comparison. The R3 rows show how the relative
magnitudes of the quadratic error coefficients change with the observation weight.}
\label{tab:river-local-coefficients-full}
\end{table}

\subsubsection{Physical updates and reparametrization}\label{app:river-physical-updates}
We show why the exact IRN iterates in R5 are independent of $\eta$.
With the physical target and observation weight fixed, the signed arclength
and its field are
\begin{equation}\label{eq:river-revised-arclength-field}
\begin{aligned}
R(t)&=\int_{t_\star}^{t}\sqrt{1+\beta^2\cos^2s}\,ds,\\
Y(R(t))&=\frac{t-t_\star+\lambda\beta^2(\sin t-\sin t_\star)\cos t}
{(1+\lambda)\sqrt{1+\beta^2\cos^2t}}.
\end{aligned}
\end{equation}
Both are independent of \(\eta\). To derive the field, write
$G_\lambda(t)=t-t_\star+\lambda\beta^2(\sin t-\sin t_\star)\cos t$.
Differentiating the loss and the curve gives
\[
F_\eta(z)=t_\eta'(z)\frac{G_\lambda(t)}{1+\lambda},
\qquad
\sqrt{S(z)}=t_\eta'(z)\sqrt{H(t)}.
\]
Since $t_\eta'(z)>0$, the factor cancels in the arclength field,
\begin{equation}\label{eq:river-fields}
Y(R(t))=\frac{F_\eta(z)}{\sqrt{S(z)}}
=\frac{G_\lambda(t)}{(1+\lambda)\sqrt{H(t)}}.
\end{equation}
IRN takes a scalar Newton step for this same field in the same coordinate
$R$ for every $\eta$. Since $R$ is strictly increasing, equal physical
starts give equal exact physical iterates wherever the steps are defined.

For RN, differentiating $F_\eta$ gives the latent displacement
\[
a_{\mathrm{RN}}
=-\frac{\eta\cosh(\eta t)\,G_\lambda(t)}
{G_\lambda'(t)-\eta\tanh(\eta t)\,G_\lambda(t)}.
\]
The next physical coordinate is $t_\eta(z+a_{\mathrm{RN}})$.
For example, with $\lambda=0$ and $t=0$, it is
$\operatorname{arsinh}(\eta t_\star)/\eta$, which varies with $\eta$.

\subsubsection{Grids and solver protocol}\label{app:river-protocol}
We give the grids, stopping rules, and endpoint settings for the River
experiments in Subsubsection~\ref{subsec:river-revised}. Both methods take full
steps in float64. A proposed step of size at most $10^{-13}$ stops the run,
using latent distance for RN and ambient chord distance for IRN.

\vspace{1pt}
\noindent\textbf{Experimental setup.}
We fix \(\beta=2\) throughout. For R1--R4, the settings are
\begin{equation}\label{eq:river-revised-settings}
A_\lambda=\frac{\operatorname{diag}(\sqrt\lambda,1)}{\sqrt{1+\lambda}},
\qquad b=Ax(z_\star),\qquad \beta=2,\qquad \eta=\tfrac12.
\end{equation}
R1 uses \(A=I_2\), while R2--R4 use \(A_\lambda\). In R5 we use \(A_0\)
and \(A_1\), and vary \(\eta\) while holding \(\beta\) fixed.

\vspace{1pt}
\noindent\textbf{Outline of the experiments.}
The near-target and distant initialization sets are
\[
\begin{aligned}
\mathcal{N}&=\{z_\star\pm\delta:\delta\in\{0.1,0.05,0.02,0.01\}\},\\
\mathcal F&=\{-2,-1,-0.5,0,0.5,1.5,2,3,5\}.
\end{aligned}
\]
The set \(\mathcal{N}\) tests the local coefficient comparison, while
\(\mathcal F\) tests recovery from distant initializations.
\begin{enumerate}
\item \textbf{R1.} We fix \(A=I_2\) and \(z_\star=1\), and vary \(z_0\)
over \(\mathcal{N}\) and \(\mathcal F\). Here \(T=S\), so
\(C_{\mathrm{IRN}}=0\).
\item \textbf{R2.} We fix \(A=A_0\) and vary the target and the near-target
initialization \(z_0\in\mathcal{N}\). The first target is
\(z_\star=\sinh(\pi/4)\) and the second is \(z_\star=0.5\).
\item \textbf{R3.} We fix \(z_\star=1\) and use
\(z_0\in\mathcal{N}\cup\mathcal F\). From the observation-weight sweep, we
select six representative weights,
\[
\lambda\in\mathcal R=\{0,\lambda_{\mathrm{RN}},\lambda_{\mathrm{eq}},0.8,1,1.5\},
\]
where \(\lambda_{\mathrm{RN}}\approx0.5068052371\) cancels
\(C_{\mathrm{RN}}\) and \(\lambda_{\mathrm{eq}}\approx0.7454248975\)
equalizes the coefficient magnitudes. These weights span cases favoring RN
and cases favoring IRN in the local comparison.
\item \textbf{R4.} We sample \(z_0\in[-2,5]\) at
\(\lambda\in\{0,\lambda_{\mathrm{RN}},\lambda_{\mathrm{eq}},1\}\), using a
mesh of spacing \(0.05\) and excluding \(z_\star=1\). This gives \(140\)
starts per weight. We record target recovery, convergence to another
stationary point, and failure.
\item \textbf{R5.} In each case, we fix the target and starting points on
the curve and vary \(\eta\). R5a uses \(A_0\), giving a unique stationary
point, and R5b uses \(A_1\), giving multiple stationary points.
\end{enumerate}

\vspace{1pt}
\noindent\textbf{R5 grid.}
For each $\eta\in\{0.25,0.5,0.75,1,1.25,1.5,2\}$, we use the same 441
physical starts on $[-4,7]$ with spacing $0.025$ and the same target
$t_\star=2\operatorname{arsinh}(1)$. For each stretch, we map these points
to the latent coordinate by $z=\sinh(\eta t)$. In particular, the latent
target and start are \(z_\star(\eta)=\sinh(\eta t_\star)\) and
\(z_0(\eta)=\sinh(\eta t_0)\).

\begin{center}
\small
\begin{tabular}{@{}p{0.25\linewidth}p{0.43\linewidth}p{0.24\linewidth}@{}}
\toprule
Setting & R1--R4 & R5 \\
\midrule
Step cap & $60$ & $80$ \\
Target tolerance & $|z-z_\star|\le10^{-8}$ for both methods & $0$ for both methods \\
Stationarity tolerance & $|F|/\sqrt{S}\le10^{-10}$ for both methods & $0$ for both methods \\
Scalar Jacobian cutoff & $10^{-14}$ & $10^{-18}$ \\
Escape bound & $100$ & $\sinh(20\eta)$ \\
\bottomrule
\end{tabular}
\end{center}
A run stops when either the latent or ambient norm exceeds the escape
bound. In R5, this corresponds to $|t|>20$. The absolute Jacobian cutoff
can stop RN early when the latent derivative is small.

For R5, we apply the same tests to the final point of both methods.
A run recovers the target if $|t-t_\star|\le10^{-8}$. If this test fails,
we record convergence to another stationary point when
$|G_\lambda(t)/(1+\lambda)|\le10^{-10}$, and failure otherwise.

The central intervals use consecutive successful samples around the target,
with additional samples near the boundaries where available. The observed
boundary brackets are $0.025$ wide for RN and $0.0025$ for IRN.

\vspace{1pt}
\noindent\textbf{Iso-exponential solver.}
We compute arclength by error-controlled composite Simpson quadrature and
solve for the physical displacement by bracketed Newton with bisection.
The relative arclength tolerance is $10^{-8}$, including quadrature error.
If adjacent representable latent endpoints bracket the requested length,
a roundoff fallback may accept the endpoint with the smaller error bound,
subject to a roundoff limit.

\noindent\begin{minipage}{\linewidth}
\subsubsection{Supplementary recovery results}\leavevmode\par
\begin{table}[H]
\centering\small
\begin{tabular}{l r cc rrrr}
\hline
 & & & & \multicolumn{4}{c}{Paired target recovery}\\
Case & Starts & Target & Stationary & Both & RN only & IRN only & Neither\\
\hline
R1 distant & 9 & $(4,6)$ & $(8,9)$ & 4 & 0 & 2 & 3\\
R2 local & 16 & $(16,16)$ & $(16,16)$ & 16 & 0 & 0 & 0\\
R3 distant, all & 54 & $(26,42)$ & $(36,50)$ & 26 & 0 & 16 & 12\\
\quad $\lambda=0$ & 9 & $(3,8)$ & $(3,8)$ & 3 & 0 & 5 & 1\\
\quad $\lambda\approx0.506805$ & 9 & $(5,9)$ & $(5,9)$ & 5 & 0 & 4 & 0\\
\quad $\lambda\approx0.745425$ & 9 & $(5,7)$ & $(5,7)$ & 5 & 0 & 2 & 2\\
\quad $\lambda=0.8$ & 9 & $(5,7)$ & $(7,8)$ & 5 & 0 & 2 & 2\\
\quad $\lambda=1$ & 9 & $(4,6)$ & $(8,9)$ & 4 & 0 & 2 & 3\\
\quad $\lambda=1.5$ & 9 & $(4,5)$ & $(8,9)$ & 4 & 0 & 1 & 4\\
R4, all & 560 & $(241,471)$ & $(321,513)$ & 234 & 7 & 237 & 82\\
\quad $\lambda=0$ & 140 & $(46,123)$ & $(46,123)$ & 45 & 1 & 78 & 16\\
\quad $\lambda\approx0.506805$ & 140 & $(78,130)$ & $(78,130)$ & 74 & 4 & 56 & 6\\
\quad $\lambda\approx0.745425$ & 140 & $(67,125)$ & $(67,125)$ & 65 & 2 & 60 & 13\\
\quad $\lambda=1$ & 140 & $(50,93)$ & $(130,135)$ & 50 & 0 & 43 & 47\\
R5a, main grid & 3087 & $(873,2668)$ & $(873,2668)$ & 866 & 7 & 1802 & 412\\
R5b, main grid & 3087 & $(884,1547)$ & $(2813,3031)$ & 857 & 27 & 690 & 1513\\
\hline
\end{tabular}
\caption{Paired target recovery in the River experiments. Each pair in
the Target and Stationary columns lists the RN count first. Stationary counts
include target recoveries. R5 counts use only the common main grid.}
\label{tab:river-supplementary-recovery}
\end{table}
\end{minipage}

\begin{figure}[!htbp]
\centering
\begin{subfigure}[t]{0.96\linewidth}
    \centering
    \includegraphics[width=\linewidth]{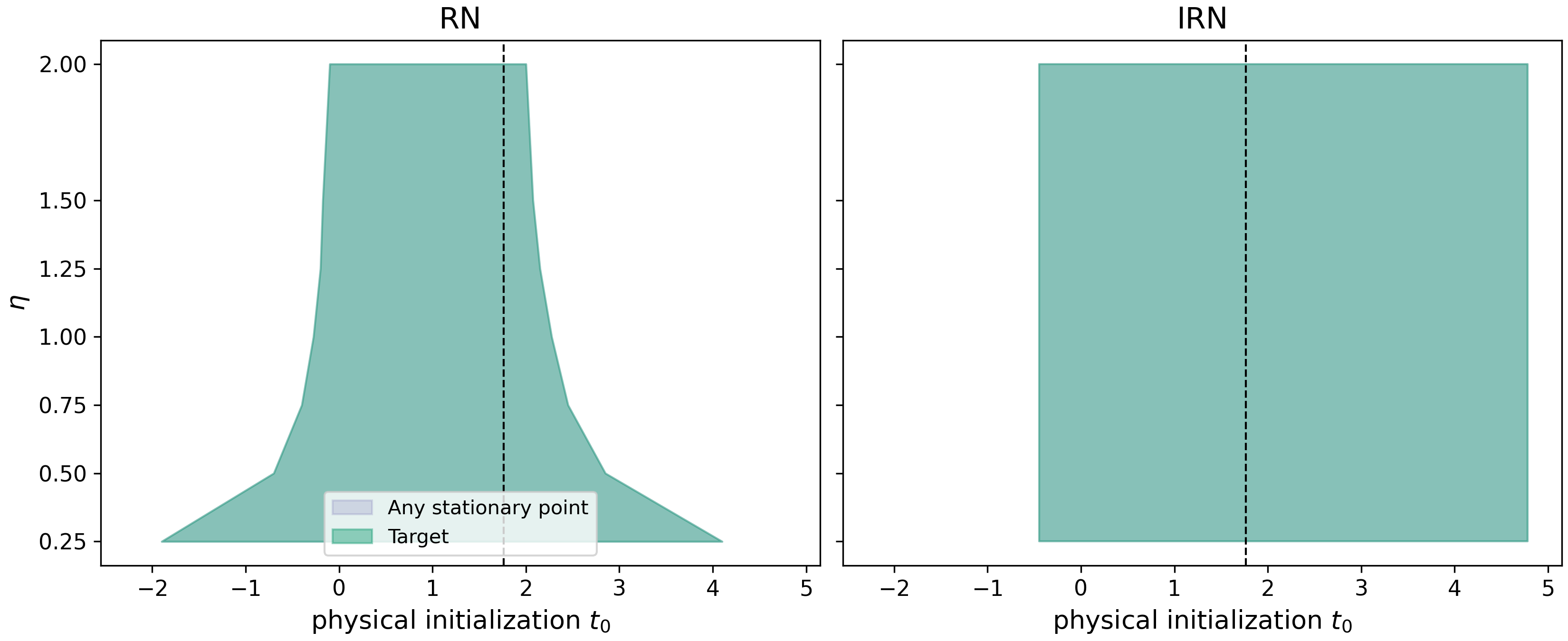}
    \caption{R5a. The target and stationary intervals coincide.}
    \label{fig:river-r5a-intervals}
\end{subfigure}

\medskip
\begin{subfigure}[t]{0.96\linewidth}
    \centering
    \includegraphics[width=\linewidth]{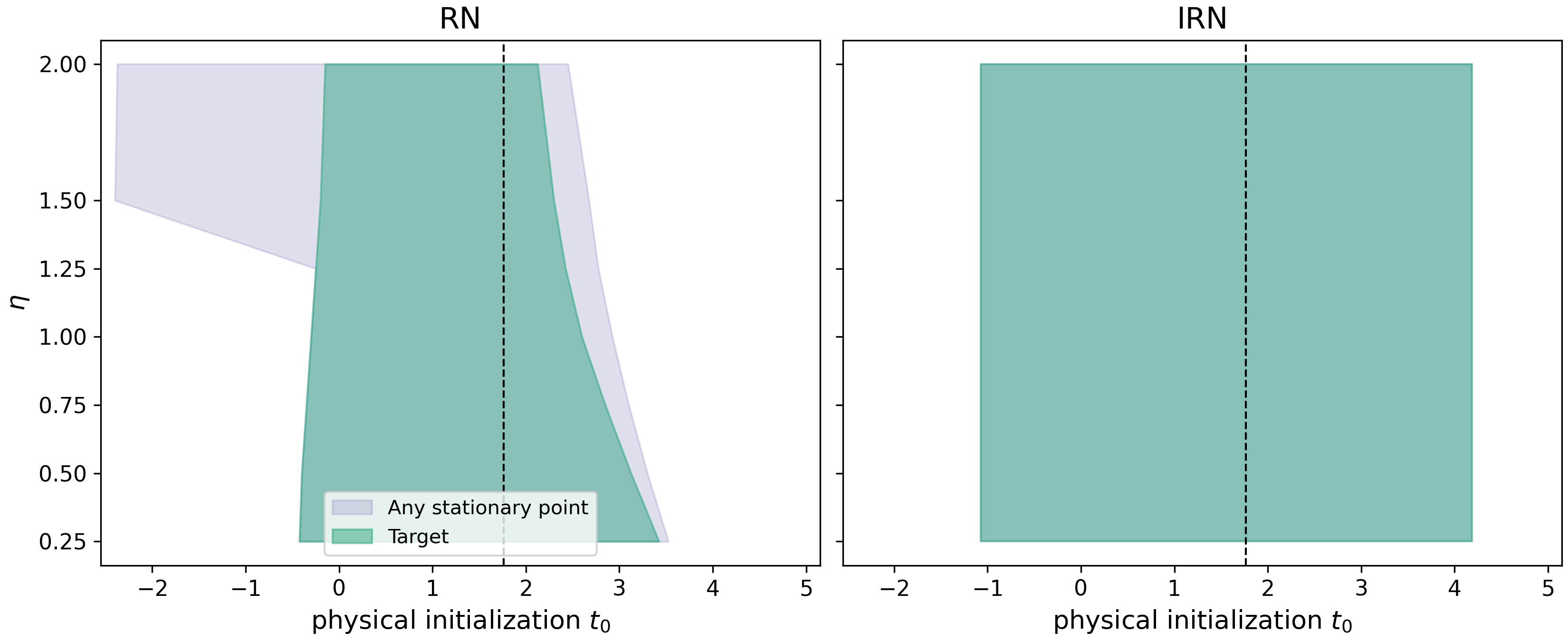}
    \caption{R5b. Central sampled intervals for the target and for any stationary point.}
    \label{fig:river-r5b-intervals}
\end{subfigure}
\caption{Central sampled intervals around the River target across the tested
values of \(\eta\).}
\label{fig:river-central-intervals}
\end{figure}

Table~\ref{tab:river-r5-summary} gives the pooled R5 outcomes reported
in the main text. Figure~\ref{fig:river-central-intervals} gives the
contiguous intervals of successful sampled starts around the target.
In R5a, RN has a wider central interval at \(\eta=0.25\), while IRN
recovers the target from more starts over the full grid. In R5b, IRN's
central target and stationary intervals stay fixed in the sampled
comparison, while RN's central target interval narrows.

\begin{table}[H]
\centering
\begin{tabular}{c|c|cc}
\hline
Case & Outcome & RN & IRN\\
\hline
R5a & target/stationary
& $873/3087$ $(28.3\%)$ & $2668/3087$ $(86.4\%)$\\
R5b & target
& $884/3087$ $(28.6\%)$ & $1547/3087$ $(50.1\%)$\\
R5b & any stationary point
& $2813/3087$ $(91.1\%)$ & $3031/3087$ $(98.2\%)$\\
\hline
\end{tabular}
\caption{Aggregate R5 outcomes over seven parametrizations and $441$
initial points on the curve per parametrization.}
\label{tab:river-r5-summary}
\end{table}

\FloatBarrier

\subsection{MNIST: implementation and solver settings}\label{app:mnist-settings}

\subsubsection{Cohort and pipeline protocol}
To compare warm starts, refinement, and reconstruction on the same images,
we use the first three images of each digit in the seed-$31$ validation batch.
The pretrained flow is from \texttt{Iso-Riem-Opt} at revision
\texttt{1aea1b16}. The 30 images belong to the batch of 128 clean images used
to compute the iso-Riemannian barycentre and fit the rank-$20$ chart.
All pipelines use the same stored Gaussian corruption of each image, with
standard deviation $0.5$ in normalized pixels.

\vspace{1pt}
\noindent\textbf{Measures.}
We measure stationarity by $\rho(\x)=\|P_\x(\x-b)\|_2$ and reconstruction error
by the RMSE $\|\x-\x_{\mathrm{clean}}\|_2/\sqrt{784}$. We compute RMSE on
unclipped pixels normalized with mean $0.1307$ and standard deviation $0.3081$.

\vspace{1pt}
\noindent\textbf{Pipelines.}
Both IRN variants start from the same saved IRD iterate and use the
projected-nullspace direction solver in
Proposition~\ref{prop:projected-nullspace}. For the matched-start timing
comparison, continued IRD resumes Armijo descent from that same iterate.
Table~\ref{tab:mnist-algorithm-settings} gives the common budgets and numerical
settings for Algorithm~\ref{alg:mnist-matched-arms}.

\subsubsection{Direction and endpoint checks}

For a nonzero chart direction $a$, the numerical iso-exponential maps $z$ to
$z+\widehat\lambda_z(a)a$. We approximate the travelled arclength by summing
$50$ decoded chords and accept an evaluated scale only if
\begin{equation}\label{eq:mnist-discrete-iso-exp}
\begin{aligned}
 L_{50}(\lambda;z,a)
 &=\sum_{j=1}^{50}\left\|x\!\left(z+\frac{j\lambda}{50}a\right)
             -x\!\left(z+\frac{(j-1)\lambda}{50}a\right)\right\|_2,\\
 \frac{\big|L_{50}(\widehat\lambda_z(a);z,a)-\|U(z)a\|_2\big|}{\|U(z)a\|_2}
 &\le 10^{-4}.
\end{aligned}
\end{equation}
For $a=0$ the update is $z$. This criterion certifies the chord sum.

\begin{table}[htbp]
\centering
\caption{MNIST algorithm settings used in the completed study.}
\label{tab:mnist-algorithm-settings}
\small
\begin{tabular}{@{}p{0.22\linewidth}p{0.23\linewidth}p{0.45\linewidth}@{}}
\toprule
Parameter & Value & Role \\
\midrule
Update budgets & $100$, $20$ & Accepted descent and Newton updates, respectively. \\
Armijo settings & $c_1=10^{-4}$ & Try $1,2^{-1},\ldots,2^{-16}$ in order. \\
Newton step size & $1$ & Full updates without a line search. \\
IRN direction solver & Projected nullspace & Solve the iso-Newton equation. \\
Safety bounds & $10^{10}$, $10^6$, $10^6$ & Maximum Gram condition number, IRN direction norm, and escape radius. \\
Arithmetic & CPU, float32 & Eligible IRN retries and subsequent updates use float64. \\
\bottomrule
\end{tabular}
\end{table}

\vspace{1pt}
\noindent\textbf{Termination and precision.}
Each phase retains its last accepted point when a budget expires or no valid
update is found. Descent stops on an invalid direction or exhausted Armijo
search. Newton stops on an unrecovered direction, backward-residual, endpoint,
or escape-check failure. If the projected null direction fails the numerical
orientation check, IRN recomputes the direction in float64. If the Iso-Exp
search stalls at native scalar precision, it lifts the certified float32
direction exactly and repeats the chord search and certificate in the lifted
chart. Successful retries continue in float64 with
the float32 machine epsilon $\epsilon_{32}$ retained in the relative and rank
checks. In the completed study, $9/30$ Iso-Exp runs switched precision
($7$ endpoint and $2$ direction retries), as did $3/30$ ordinary-Exp runs
($3$ direction retries).

\subsubsection{Matched-start timing}
Continued Armijo IRD and full-step Iso-Exp IRN use the iso-exponential,
resume from the same $30$ saved IRD switch points, and use the same
stationarity criterion. We ran continued IRD on an Apple M5 laptop with
16~GiB of memory. The CPU runs used one Torch intra-operation and one
inter-operation thread. Continued IRD uses float32, the remaining descent
step budget, and a $20$-minute timer. All $30$ runs reached the timer before
the step cap. For Iso-Exp IRN, we use previously recorded return times
on the same laptop under the original $20$-step cap.

Both clocks start after the shared descent phase. The continued IRD clock
includes trial steps and checks, and excludes setup, warm-up, and saving
results. The archived IRN times measure the Newton phase to return, including
solves and retries. The archive has no per-iterate timestamps, so eight IRN
runs have no recorded residual at the $20$-minute cutoff.

\subsubsection{Paired outcomes}
Under the original budgets, RD supplied $6/30$ starts and all six RN runs
reached tolerance. The other $24$ cases spent their budget in RD. IRD supplied
$30/30$ starts, and Iso-Exp and ordinary-Exp IRN reached tolerance on $23/30$
and $25/30$, with $7$ and $5$ Newton update caps, respectively. Both maps
succeeded on $22$ images, only ordinary Exp on $3$, only Iso-Exp on $1$, and
neither on $4$. The maximum paired RMSE difference on the $22$ shared
successes was $3.40\times10^{-6}$. The $22$ shared successes and the $22$ timely
Iso-Exp returns are different subsets. Among the $23$ original-budget Iso-Exp
successes, the median objective decrease from the saved IRD switch was $0.020\%$.
The medians in Table~\ref{tab:mnist-overview} use each pipeline's own successful cases.

\bibliographystyle{unsrtnat}
\bibliography{bibliography}

\end{document}